\documentclass[12pt,a4paper]{amsart}
\usepackage[T1]{fontenc}
\usepackage{lmodern}
\usepackage[a4paper,margin=28mm]{geometry}
\usepackage{amsmath,amssymb,amsthm,mathtools,mathrsfs}
\usepackage{enumitem}
\usepackage{microtype}
\usepackage{aliascnt}
\usepackage{tikz}
\usepackage{tikz-cd}
\usepackage{xcolor}
\usepackage[colorlinks,linkcolor=blue,anchorcolor=green,citecolor=red]{hyperref}
\usepackage[nameinlink,noabbrev]{cleveref}
\numberwithin{equation}{section}
\newtheorem{theorem}{Theorem}[section]
\newaliascnt{proposition}{theorem}
\newtheorem{proposition}[proposition]{Proposition}
\aliascntresetthe{proposition}
\newaliascnt{lemma}{theorem}
\newtheorem{lemma}[lemma]{Lemma}
\aliascntresetthe{lemma}
\newaliascnt{conjecture}{theorem}
\newtheorem{conjecture}[conjecture]{Conjecture}
\aliascntresetthe{conjecture}
\newaliascnt{corollary}{theorem}
\newtheorem{corollary}[corollary]{Corollary}
\aliascntresetthe{corollary}
\theoremstyle{definition}
\newaliascnt{definition}{theorem}
\newtheorem{definition}[definition]{Definition}
\aliascntresetthe{definition}
\theoremstyle{remark}
\newaliascnt{remark}{theorem}
\newtheorem{remark}[remark]{Remark}
\aliascntresetthe{remark}
\crefname{theorem}{Theorem}{Theorems}
\crefname{proposition}{Proposition}{Propositions}
\crefname{lemma}{Lemma}{Lemmas}
\crefname{corollary}{Corollary}{Corollaries}
\crefname{definition}{Definition}{Definitions}
\crefname{remark}{Remark}{Remarks}

\newcommand{\B}{\widetilde B}

\newcommand{\ii}{\sqrt{-1}}
\newcommand{\RR}{\mathbb R}
\newcommand{\CC}{\mathbb C}
\newcommand{\ZZ}{\mathbb Z}
\newcommand{\OO}{\mathcal O}
\newcommand{\dd}{\partial}
\newcommand{\db}{\bar\partial}
\newcommand{\Id}{\operatorname{Id}}
\newcommand{\tr}{\operatorname{tr}}
\newcommand{\Hom}{\operatorname{Hom}}
\newcommand{\End}{\operatorname{End}}

\newcommand{\supp}{\operatorname{supp}}

\newcommand{\vol}{\operatorname{Vol}}
\newcommand{\coker}{\operatorname{coker}}

\newcommand{\yk}{\widehat Y_K}
\newcommand{\ev}{\mathrm{even}}
\newcommand{\odd}{\mathrm{odd}}

\DeclareMathOperator{\re}{Re}
\DeclareMathOperator{\im}{Im}
\DeclareMathOperator{\ind}{ind}
\DeclareMathOperator{\inter}{int}
\DeclareMathOperator{\area}{Area}
\DeclareMathOperator{\Res}{Res}

\setlist[enumerate]{label=\textup{(\roman*)},leftmargin=2.2em,itemsep=3pt}
\title{On classification of Class VII surfaces}

\author{Xilun Li}
\address{The Abdus Salam International Centre for Theoretical Physics\\Trieste\\ Italy}
\email{xli@ictp.it}

\date{}
\begin{document}
\maketitle
\begin{abstract}
	A proof was proposed by OpenAI in \cite{OpenAI} for the Global Spherical Shell conjecture for Class VII surfaces. In this paper, we provide a more accessible proof by supplying the technical details and reorganizing arguments in \cite{OpenAI}. We also give alternative proofs for several propositions involved.
\end{abstract}
\tableofcontents

\section{Introduction}
OpenAI released 722 math manuscripts on October 6th 2026, and one of them (No. 60) was claimed to solve the Global Spherical Shell conjecture for Class VII surfaces \cite{OpenAI}. However, the AI paper is sketchy and hard to read, so this note is written to supply the technical details and try to explore the insights behind the paper. Since the motivation of the idea is implicit and some arguments of the original paper are not natural to the author, we describe our understanding of the motivation and give different arguments in several propositions.

Class VII surfaces are compact complex surfaces satisfying $\mathrm{kod}(X)=-\infty$ and $b_1=1$. Enriques--Kodaira's classification on compact complex surfaces remained a gap on this type of surfaces, so classifying such surfaces is difficult and important. Bogomolov, Li--Yau--Zheng, Teleman proved any Class VII surface with $b_2=0$ must be Hopf surface or Inoue surface (\cite{Bogomolov,LYZ1,LYZ2,Teleman0}). For case $b_2>0$, Nakamura proposed the GSS conjecture:
\begin{conjecture}[GSS Conjecture]
    Any minimal Class VII surface $X$ with $b_2>0$ contains a global spherical shell, which is an open subset $\Sigma\subseteq X$ biholomorphic to
    \begin{align*}
        U_\varepsilon:=\{z\in \CC^2:1-\varepsilon<|z|<1+\varepsilon\},
    \end{align*}
    such that $X\setminus\Sigma$ is connected.
\end{conjecture}
The conjecture is motivated by Kato's theorem \cite{Kato} that any Class VII surface with GSS must be a Kato surface, which is obtained from a gluing construction analogous to that of Hopf surfaces. Thus a proof of GSS conjecture gives a classification of Class VII surfaces.

Let $X$ be a minimal Class VII surface with $b_2>0$. Dloussky--Oeljeklaus--Toma \cite{DOT} proved that $X$ contains GSS if and only if $X$ has $b_2$ rational curves. Thus the problem reduces to obtain sufficiently many curves. Teleman proved $X$ always contains a curve if $b_2=1$ \cite{Teleman1}, and $X$ contains a cycle of curves if $b_2=2$ \cite{Teleman2}. Hence Teleman proved the GSS conjecture for $b_2=1$, and in deformation equivalence sense for $b_2=2$. Teleman's proof considered the moduli space $\mathcal{M}^{\mathrm{pst}}$ of rank $2$ polystable bundles on $X$, and show the lack of curves leads to a contradiction. However, the moduli space satisfies $\dim_\CC\mathcal{M}^{\mathrm{st}}=b_2$, and its structure becomes very complicated as $b_2$ increases. Brunella \cite{Brunella} proved that $X$ contains GSS if $b_2=2$ and $X$ has a singular holomorphic foliation. Kurnosov--Spicer \cite{kurnosov} proved $X$ contains GSS if $b_2=3$ and $X$ has two distinct singular holomorphic foliations.
 
The approach of AI paper is more straightforward. The most natural way to obtain curves is to consider the holomorphic line bundles, since line bundles on $X$ with nontrivial global sections are corresponding to effective divisors of $X$. In addition, it's easy to show $\mathrm{Pic}(X)\xrightarrow{c_1}H^2(X,\ZZ)$ is surjective for Class VII surfaces. So as long as we can show most of line bundles have nontrivial global sections, we can get $b_2=\mathrm{rank} H^2(X,\ZZ)$ curves. A natural way to show $H^0(X,\mathcal L)\neq 0$ is applying Hirzebruch--Riemann--Roch theorem:
\begin{align*}
    h^0(\mathcal{L})-h^1(\mathcal{L})+h^2(\mathcal{L})=\chi(\OO_X)+\frac12 c_1(\mathcal{L})\cdot (c_1(X)+c_1(\mathcal L)).
\end{align*}
However, for any Class VII surfaces, we have
\begin{align*}
    \chi(\OO_X)=h^0-h^{0,1}+h^{0,2}=1-1+0=0,\quad c_1(\mathcal{L})\cdot (c_1(X)+c_1(\mathcal{L}))\le 0, \forall \mathcal{L}\in \mathrm{Pic}(X).
\end{align*}
So this method doesn't work. We think the key point of AI method is to modify the $\chi(\OO_X)$ term, although it's not pointed out in the AI paper. 

Since $b_1=1$, we consider the infinite covering $\pi:Y\to X$ with $\mathrm{Deck}(Y/X)=\langle T\rangle\simeq \ZZ$. In fact, it's also the universal covering for Kato surfaces. We can construct a height function $h\in C^\infty(Y,\RR)$ satisfying $h\circ T=h+1$. Then $\db h$ is $T$-invariant, and descends to a $(0,1)$-form of $X$, which exactly belongs to a nontrivial class of $H^{0,1}_{\db}(X)$. So roughly speaking, after lifting to the covering $Y$, the nontrivial class $[\db h]$ becomes to be exact on $Y$. Thus if we can establish a cohomology theory and index theory on the noncompact manifold $Y$, then
\begin{align*}
    \widetilde \chi(\OO_Y)=h^0-h^{0,1}+h^{0,2}=1-0+0=1>0.
\end{align*}
After choosing suitable line bundles such that $c_1(\mathcal{L})\cdot(c_1(X)+c_1(\mathcal{L}))=0$, then
\begin{align*}
    \widetilde h^0(\mathcal{L})-\widetilde h^1(\mathcal{L})+\widetilde h^2(\mathcal{L})=1>0.
\end{align*}

However, we don't have a general index theory on the noncompact manifold, so we must be very careful. We only deal with compact supported line bundles $\widetilde{\mathcal{L}}$ on $Y$ which arise from line bundles $\mathcal{L}$ on $X$ and asymptotically trivial at infinity. Such a weighted index theory is established in \Cref{sec:weighted-index-theory}. The theory depends on the geometry of Class VII surfaces, and the weighted complex $(W^k_{a,b}(\Lambda^{p,\bullet}Y\otimes \mathcal L),\db_L)$ is Fredholm \textbf{only} for $p=0,2$ (See \Cref{prop:not-fredholm} for the counterexample in case $p=1$). Fortunately, it is enough for our use. The Fredholm estimate uses the Fourier--Laplace transform method, first developed by Taubes \cite{Taubes}.

The arguments above and the weighted index theory gives a nontrivial global section $s\in \widetilde H^0(Y,\widetilde{\mathcal{L}})$, hence induces a noncompact divisor $D:=(s=0)\subset Y$. If $D$ has a noncompact irreducible component, then we cannot apply Remmert's proper mapping theorem to get divisors on $X$. We will show that $D$ is an infinite sum of the irreducible components and each component $D_i$ is a compact rational curve, then projects to a rational curve of $X$. This needs several difficult analysis. We first prove there does not exist any nontrivial $L^2$ holomorphic $1$-form on the normalization $\widetilde D_i\to D_i$, which implies the topological genus of $\widetilde D_i$ must be zero. Next we show $\widetilde D_i$ is simply-connected, then apply the uniformization theorem to conclude $\widetilde D_i$ is compact rational or noncompact $\CC$. Finally we rule out the possibility of $\CC$, so each $D_i$ is a rational curve. Each step of this part highly depends on the weighted index theory developed in \Cref{sec:weighted-index-theory}. For each step, we will construct a $\db$-closed $(2,1)$-current on $Y$ which belongs to the weighted Sobolev space $W^{-4}_{-\beta,\beta}(\Lambda^{2,1}Y)$ and show it contradicts with vanishing or finite dimension of weighted cohomology $H^{2,1}_{-\beta,\beta}$.

Intuitively, these contradictions follow from the standard residue sequence \cite[II.1 (6)]{BHPV} for curves on complex surfaces $D\subseteq Y$:
\begin{align*}
	0\to \mathcal K_Y\to \mathcal K_Y(D)\xrightarrow{\Res} \mathcal K_D\to 0.
\end{align*}
We can expect it induces a long exact sequence of weighted cohomology in some sense:
\begin{align*}
	H^0_{-\beta,\beta}(Y,\mathcal{K}_Y(D))&\xrightarrow{\Res} \widetilde H^0(D,\mathcal K_D)\xrightarrow{\ \delta\ } H^1_{-\beta,\beta}(Y,\mathcal K_Y)=H^{2,1}_{-\beta,\beta}(Y,\mathcal O_Y)=0\\
	\Psi\;&\longmapsto \;\eta=\Res\Psi\;\longmapsto [i^D_*\eta]=0,
\end{align*}
where $\widetilde H^0(D,\mathcal K_D)$ is the space of `good' holomorphic $1$-forms of $D$ (intuitively), e.g. $L^2$ holomorphic $1$-forms. Maximum principle gives a rigidity lemma (\Cref{lem:rigidity-positive-end}), which roughly says any holomorphic section of line bundles with sufficiently exponential decay on the positive end must vanish, hence $H^0_{-\beta,\beta}(Y,\mathcal K_Y(D))=0$ (see proof of \Cref{prop:H21beta-linear-independent} for rigorous arguments). Then we have $\widetilde H^0(D,\mathcal K_D)=0$, which gives contradictions.

We will finally prove the main theorem: 
\begin{theorem}
    Any minimal Class VII surface $X$ with $b_2>0$ is Kato surface, i.e. GSS conjecture is true.
\end{theorem}

\textbf{Differences from the original AI paper.} 
\begin{enumerate}
    \item (Weighted index theory.) The arguments in this section are mainly based on \cite[Proposition 4.1, Lemma 4.2 and Proposition 4.10]{OpenAI}. However, those arguments in \cite{OpenAI} are sketchy. We supply technical details to give a self-contained proof. We also discuss the non-Fredholm property for case $p=1$ in \Cref{prop:not-fredholm}, which is not discussed in the AI paper. 
    \item (Asymptotically trivial line bundles.) We give an alternative proof the combinational lemma \cite[Lemma 3.1]{OpenAI} in \Cref{prop:combination-trick}; 
    
    \cite[Lemma 4.4]{OpenAI} considers the analytic continuation of Fourier--Laurent transform as a complex family of operators, we give a simple proof in \Cref{lem:H20=0} by consider the eigenvectors of deck transformation;
    
    \cite[Proposition 4.6, Proposition 4.8]{OpenAI} prove stronger statements due to the analytic continuation method, we give a simple proof in \Cref{prop:h02=0} for $a\ge a_0$, which is sufficient for our application since we can choose suitable weights;

    \cite[Proposition 4.11]{OpenAI} shows the homology class of the divisor coincides with the relative Chern class by assuming $c_-\neq0$, we remove the homotopy condition in \Cref{prop:compact-support-projection}. Consequently we can prove a stronger result that the divisor $D$ must be noncompact in \Cref{prop:c-=0}.
    \item (Topology of the divisor.) \cite[Theorem 5.2]{OpenAI} considers the mixed-weight Sobolev complex $W^{-3-q}_{-\varepsilon,b}(\Lambda^{2,q}Y\otimes F)$, we consider the single-linear-weight $W^{-3-q}_{-\beta,\beta}$ in \Cref{lem:mass-weighted-w-4} and \Cref{cor:L2-weighted}, while the latter has trivial cohomology for $F=\OO_Y$;

    \cite[Proposition 5.3]{OpenAI} considers the local finite normal-jet expansion of a distribution to give a contradiction, while we use a test function in \Cref{prop:H21beta-linear-independent};

    \cite[Proposition 5.4, 6.1-6.4]{OpenAI} prove the only noncompact possibility must be $\CC$ by Koebe general uniformazition theorem, M\"{o}bius transformation and a complicated cylinder estimates. We use harmonic functions and Montel compactness to prove $\B$ must be simply connected and without $L^2$ holomorphic $1$-form (\Cref{cor:simple-connected}), hence must be $\mathbb P^1$ or $\CC$. Our arguments are all based on well-known techniques;

    \cite[Proposition 6.5, Theorem 6.6]{OpenAI} exclude $\B=\CC$ by cylinder estimate, Fourier transform and considering $\eta_k:=(f_k^*s) dz$, while we solve $\db$-equation on the disc (\Cref{prop:re-g}) and consider $\eta_k:=(f_k^*s)^{\otimes2}dz$ in \Cref{prop:etak-L2}.
    \item (Final proof.) \cite[Lemma 7.2]{OpenAI} counts curves by considering Laurent polynomial $P(a,b):=\sum_{k\in \ZZ}\langle a,S^k_!b\rangle t^k\in \mathbb Q[t,t^{-1}]$, while we count curves on the compact slab $h^{-1}([0,n])$ in \Cref{prop:qn} and \Cref{prop:nb2-dn-qn-nr} by linear algebra;

    \cite[Lemma 7.4]{OpenAI} proves $X$ has at most $b_2$ curves for non-Enoki surfaces, while we cite Nakamura's lemma \Cref{prop:enoki} (iii) instead since it is a known result.
\end{enumerate}

\vspace{1em}

The note is organized as follows:

In \Cref{sec:pre}, we collect several known results on the Class VII surfaces, and prove some results on the infinite covering $\pi:Y\to X$;

In \Cref{sec:weighted-index-theory}, we establish the weighted index theory on the noncompact $Y$, including Fredholm property, weighted Serre duality and weighted index theorem;

In \Cref{sec:compact-supported}, we construct sufficiently many compact supported line bundles on $Y$ satisfying the setting in \Cref{sec:weighted-index-theory}, and show the existence of nontrivial global sections;

In \Cref{sec:topology}, we show each irreducible component of $D$ is a rational curve;

In \Cref{sec:proof}, we finish the proof of the main theorem.

\vspace{1em}
\textbf{Acknowledgements.} The author would like to thank his advisor Professor Gang Tian for patient guidance and revision of the earlier version.

\section{Preliminaries on Class VII surfaces}\label{sec:pre}

From now on, we \textbf{always assume $X$ to be a minimal Class VII surface with $b_2>0$.}

\textbf{Notation.} 

$d^c:=\ii(\db-\dd)$,  $\Delta:=\Lambda_\omega dd^c=2\ii\Lambda_\omega\dd\db$. 

We use a Gauduchon metric $\omega$ on $X$ \cite{Gauduchon}, i.e. $\dd\db\omega=0$, and use lifting metric $\pi^*\omega$ for any covering of $X$.

We denote the Sobolev spaces $W^{k,2}$ by $W^k$ for simplicity since we never use exponents $p$ other than $2$ in this note.

\begin{definition}
    A \textbf{curve} on a complex surface is a nontrivial effective divisor. A curve is called \textbf{rational curve} if it is  reduced, irreducible, and its normalization is $\mathbb P^1$.
\end{definition}

We collect several known results which we will use later.
\begin{proposition}[\cite{BHPV}]\label{prop:class-vii-numbers}
    The numerical invariants of $X$ are:
    \begin{align}\label{eqn:hodge-number}
        h^{0,1}=1,\quad h^{1,0}=h^{2,0}=h^{0,2}=0,\quad h^{1,1}=b_2>0,\quad b_2^+=0,\quad c_1^2=-b_2.
    \end{align}
    There exists a basis $e_1,\cdots,e_{b_2}$ of $H^2(X,\ZZ)/\mathrm{Tors}$ satisfying
    \begin{align*}
        e_i\cdot e_j=-\delta_{ij},\qquad c_1^{\RR}(K_X)=e_1+\cdots+e_{b_2}.
    \end{align*}
\end{proposition}

\begin{proposition}\label{prop:enoki}
    The followings hold:
    \begin{enumerate}
        \item If $X$ has a nontrivial effective divisor $D$ satisfying $D^2=0$, then $X$ is an Enoki surface, which always has GSS.
        \item If $X$ has $b_2$ rational curves, then $X$ has GSS.
        \item $X$ has at most $b_2$ rational curves.
    \end{enumerate}
\end{proposition}
\begin{proof}
    (i) follows from \cite{Enoki}. (ii) follows from \cite{DOT}. (iii) follows from \cite[Theorem 3.5]{NakamuraInvent}.
\end{proof}

Since Enoki surfaces always have GSS, \textbf{we assume $X$ is not an Enoki surface from now on}. Consequently, any nontrivial effective divisor has $D^2<0$.

\begin{lemma}
    For any effective divisor $D\subset X$,
    \begin{align}\label{eqn:curve-intersection}
        K_X\cdot D\ge 0,\qquad (K_X+D)\cdot D\le 0.
    \end{align}
\end{lemma}
\begin{proof}
    Assume $c_1^\RR(D)=\sum_i a_ie_i$ for some $a_i\in\ZZ$, then
    \begin{align*}
        (K_X+D)\cdot D=-\sum_i(a_i+1)a_i\le 0,
    \end{align*}
    where the equality holds if and only if each $a_i\in \{0,-1\}$.

    Assume $D=\sum_j n_jD_j$, where $n_j\in\ZZ_+$ and $D_j$'s are reduced and irreducible divisor. The formula of the arithmetic genus gives:
    \begin{align*}
        K_X\cdot D_j=2p_a(D_j)-2-D_j^2.
    \end{align*}
    If $K_X\cdot D_j<0$, then $p_a(D_j)=0$ and $D_j^2\in\{0,-1\}$. If $D_j^2=0$, then $[D_j]=0$, hence $K_X\cdot D_j=0$. If $p_a(D_j)=0$ and $D_j^2=-1$, then $D_j$ is a $(-1)$-curve, contradicts with the minimality of $X$. So $K_X\cdot D_j\ge 0$. Moreover, $K_X\cdot D=\sum_j n_j K_X\cdot D_j\ge 0$.
\end{proof}

As we explained in the introduction, we consider the infinite cover of $X$.

\begin{lemma}\label{lem:infinite-cover}
$H^1(X,\mathbb Z)\cong\mathbb Z$.
Let $a$ be its generator, then $a$ induces an
infinite normal covering $\pi:Y\to X$ satisfying
$\operatorname{Deck}(Y/X)\cong\mathbb Z$.
\end{lemma}

\begin{proof}
We have
\begin{align*}
H^1(X,\mathbb Z)
&\cong
\operatorname{Hom}(H_1(X,\mathbb Z),\mathbb Z)
\oplus
\operatorname{Ext}^1_{\mathbb Z}
(H_0(X,\mathbb Z),\mathbb Z),
\end{align*}
where
\begin{align*}
\operatorname{Ext}^1_{\mathbb Z}
(H_0(X,\mathbb Z),\mathbb Z)
&\cong
\operatorname{Ext}^1_{\mathbb Z}
(\mathbb Z,\mathbb Z)
=0.
\end{align*}
Therefore,
\begin{align*}
H^1(X,\mathbb Z)\cong
\operatorname{Hom}(H_1(X,\mathbb Z),\mathbb Z)\cong
\operatorname{Hom}(\pi_1(X),\mathbb Z).
\end{align*}

Since $b_1=1$, $H^1(X,\mathbb Z)\cong\mathbb Z$.
$a\in H^1(X,\mathbb Z)
\cong\operatorname{Hom}(\pi_1(X),\mathbb Z)$
gives a homomorphism
\begin{align*}
\phi_a:\pi_1(X)\longrightarrow\mathbb Z.
\end{align*}
Since $a$ is a generator, $\phi_a$ is surjective.

Fix $x_0\in X$. There is a one-to-one correspondence between the connected normal covering spaces of $X$ and normal subgroups of $\pi_1(X,x_0)$. Thus there exists a connected normal covering space $\pi:Y\to X$ such that
\begin{align*}
\pi_*\pi_1(Y,y_0)
=\ker\phi_a
\triangleleft\pi_1(X,x_0).
\end{align*}
By the Deck transformation theorem,
\begin{align*}
\operatorname{Deck}(Y/X)
&\cong
\pi_1(X,x_0)/\ker\phi_a\cong
\operatorname{Im}\phi_a
\cong\mathbb Z.
\end{align*}
\end{proof}

\begin{proposition}
Let $\alpha\in A^1(X,\mathbb R)$ satisfying
$[\alpha]=a^{\mathbb R}\in H^1(X,\mathbb R)$.
There exists $h_0\in C^\infty(Y,\mathbb R)$
such that
\begin{align*}
\pi^*\alpha=dh_0,\qquad h_0\circ T=h_0+1,
\end{align*}
where $T$ is a generator of $\operatorname{Deck}(Y/X)$.
\end{proposition}

\begin{proof}
For any loop $\widetilde{\gamma}\subseteq Y$
based on $y_0$, since $\pi_*\pi_1(Y,y_0)=\ker\phi_a$,
\begin{align*}
\int_{\widetilde{\gamma}}\pi^*\alpha=
\int_{\pi\circ\widetilde{\gamma}}\alpha=
\phi_a([\pi\circ\widetilde{\gamma}])=
\phi_a(\pi_*[\widetilde{\gamma}])=0.
\end{align*}

Thus the integration $\int_{y_0}^{y}\pi^*\alpha$
is independent of the choice of the path,
i.e., there exists $h_0\in C^\infty(Y,\mathbb R)$
such that $dh_0=\pi^*\alpha$.

Since $\phi_a:\pi_1(X,x_0)\to\mathbb Z$
is surjective, there exists a loop $\gamma_1\subseteq X$ such that
$\phi_a([\gamma_1])=1$.
Let $\widetilde{\gamma}_1$ be the lifting
of $\gamma_1$ starting at $y_0$ and
ending at $y_1\in Y$.
Since $\operatorname{Deck}(Y/X)
\cong \pi_1(X,x_0)/\ker\phi_a$, there exists
$T_1\in\operatorname{Deck}(Y/X)$ corresponding to $[\gamma_1]$ satisfying
$T_1y_0=y_1$.$\phi_a([\gamma_1])=1$
implies $T_1$ is a generator.
\begin{align*}
d(h_0\circ T-h_0)
&=\pi^*\alpha\circ T-\pi^*\alpha=0
\end{align*}
implies $h_0\circ T-h_0$ is a constant. The constant can be computed by
\begin{align*}
    h_0(Ty_0)-h_0(y_0)=\int_{\widetilde{\gamma}_1}\pi^*\alpha=\int_{\gamma_1}\alpha=\phi_a([\gamma_1])=1.
\end{align*}
\end{proof}

Actually, we still have freedom to choose the ``height''
function $h$, since the representative $1$-form $\alpha\in a$ is not unique:
\begin{align*}
\pi^*(\alpha+df)
&=\pi^*\alpha+d\pi^*f
=d(h_0+\pi^*f).
\end{align*}
So we can modify $h_0$ by $\pi^*f$, where $f\in C^\infty(X,\mathbb R)$.

\begin{proposition}
There exists a proper function
$h\in C^\infty(Y,\mathbb R)$ such that
$h\circ T=h+1$ and $\Delta h=c_h>0$, $c_h\in\mathbb R$. Moreover, $0$ is a regular value of $h$.
\end{proposition}

\begin{proof}
$h_0\circ T=h_0+1$ implies
$\Delta h_0\circ T=\Delta h_0$.
Hence $\Delta h_0\in C^\infty(Y,\mathbb R)$
is a $T$-invariant function, then we can say
$\Delta h_0\in C^\infty(X,\mathbb R)$.
Let $c\in\mathbb R$ be the integral average of
$\Delta h_0$ on $X$, then by elliptic theory,
there exists $\nu\in C^\infty(X,\mathbb R)$
such that
\begin{align*}
\Delta\nu=c-\Delta h_0.
\end{align*}
Let $h:=h_0+\pi^*\nu$, then we have
$h\circ T=h+1$ and
$\Delta h=\Delta h_0+\pi^*\Delta\nu=c$.
Since we can modify $(T,h)$ by $(T^{-1},-h)$,
it suffices to show $c\neq0$.

Assume $c=0$, i.e. $\Delta h=0$.
Let $\eta:=dd^ch\in A^{1,1}_{\mathbb R}(X)$,
then $\Lambda_\omega\eta=0$.
For any Hermitian surface, primitive $(1,1)$ forms
are exactly anti-self-dual forms, i.e. $*\eta=-\eta$.
Thus
\begin{align*}
\int_X |\eta|^2\,dV
&=\int_X\eta\wedge*\eta
=-\int_X\eta\wedge\eta
=-\int_X dd^ch\wedge \eta
=\int_X d^ch\wedge d\eta=0.
\end{align*}
So we have $\partial\bar\partial h=0$,
i.e. $\partial h$ is a holomorphic $1$-form on $X$.
$h^{1,0}(X)=0$ implies $\partial h=0$.
Thus $h$ is constant, which contradicts with
$h\circ T=h+1$.

For properness, we first construct a compact subset
$K\subseteq Y$ such that
$Y=\bigcup_{n\in\mathbb Z}T^nK$.
By the compactness of $X$, there exist finitely many
open subsets $U_1,\ldots,U_N$ covering $X$ such that
each $\overline{U_i}$ is contained in an open set
$V_i\subseteq X$, which is diffeomorphic to
$\widetilde V_i\subseteq Y$.
Let $s_i:V_i\to\widetilde V_i\subseteq Y$ be the
local lifting satisfying $\pi\circ s_i=\operatorname{id}_{V_i}$.
Let
\begin{align*}
K:=\bigcup_{i=1}^N s_i(\overline{U_i}).
\end{align*}
Since $\overline{U_i}$ are compact, $K$ is also compact.
Since $\pi(K)\supseteq\bigcup_{i=1}^N\overline{U_i}=X$,
$Y=\bigcup_{n\in\mathbb Z}T^nK$.
Since $K$ is compact and $h$ is continuous,
$h(K)=[m,M]$.
For any $a<b$, and $y\in h^{-1}([a,b])$,
there exists $z\in K$ and $n\in\mathbb Z$ such that
$y=T^nz$. We have
\begin{align*}
a\le h(y)=h(z)+n\le b.
\end{align*}
Since $m\le h(z)\le M$, $a-M\le n\le b-m$.
Thus
\begin{align*}
h^{-1}([a,b])
\subseteq\bigcup_{a-M\le n\le b-m}T^nK.
\end{align*}
So $h^{-1}([a,b])$ is compact, $h$ is proper.

Finally, by Sard's Theorem and shifting $h$ to $h+c$, we can always assume $0$ is a regular value of $h$.
\end{proof}

\section{Weighted index theory}\label{sec:weighted-index-theory}

To do analysis on noncompact manifolds, it is natural
to consider weighted objects, e.g.\ weighted Sobolev
norms, to control the behaviour at infinity.

A toy model of this issue is the following:
the elliptic operator
\begin{align*}
D:=\frac{d}{dx}:W^1(\mathbb R)\longrightarrow L^2(\mathbb R)
\end{align*}
is not Fredholm, since we can construct
$u_i\in W^1(\mathbb R)$ by scaling such that
$\|u_i\|_{L^2}=1$ and $\|Du_i\|_{L^2}\to 0$,
which violates the Bounded Inverse Theorem.
However, if we consider the weighted Sobolev spaces
\begin{align*}
D:=\frac{d}{dx}:
W^1_\delta(\mathbb R)\longrightarrow L^2_\delta(\mathbb R),
\end{align*}
where $\delta\neq0\in\mathbb R$ and $u\in L^2_\delta$ ($W^1_\delta$ resp.) means
$e^{\delta x}u\in L^2$ ($W^1$ resp.),
then we can show
\begin{align*}
\|u\|_{L^2_\delta}
\leq |\delta|^{-1}\|Du\|_{L^2_\delta}
\end{align*}
by Fourier transform.

In the viewpoint of spectrum, the weighted
transformation $u\mapsto e^{\delta x}u$ shifts
the spectrum
$\sigma(D)=\sqrt{-1}\mathbb R$
to $-\delta+\sqrt{-1}\mathbb R$,
such that $0$ is away from the spectrum
to recover the Fredholm property.

Actually, our case is more complicated than
the above toy model but in a similar spirit.
The Fourier--Laplace transform reduces
the analysis of elliptic complex on $Y$ to $X$,
and further reduced to the cohomology of line
bundles in $\operatorname{Pic}^0(X)$.
The weighted transformation shifts the cohomology
of trivial bundle
$\mathcal O_X\in\operatorname{Pic}^0(X)$
to $P_\lambda\in\operatorname{Pic}^0(X)$,
$\lambda\neq 1$. The periodic case of this method is due to Taubes \cite{Taubes}.

Note that the weighted Fredholm property is nontrivial and highly depends on the geometry of Class VII surfaces, since in our case we will only prove the Fredholm property between weighted $W^k(\Lambda^{p,q}Y\otimes L)$ for $p=0,2$, while the case $p=1$ is in general \textbf{NOT} Fredholm (see \Cref{prop:not-fredholm}).

\medskip

\noindent\textbf{Setting.}
In this section, we always consider holomorphic
line bundles $(\mathcal L,\tau)$ on $Y$ asymptotically trivial
at infinity. More precisely:
\begin{definition}\label{def:asymp-trivial}
    $(\mathcal L,\tau)$ is called an \textbf{asymptotically trivial holomorphic line bundle } on $Y$ if the followings hold:
    \begin{itemize}
    \item $\mathcal L=(L,\bar\partial_L)$ is a holomorphic line bundle on $Y$;
    \item $\tau=(\tau_+,\tau_-)$ are frames outside a compact set:\begin{align*}
\tau_+\in C^\infty(\{h>H_0\},L\setminus\{0\}),\qquad\tau_-\in C^\infty(\{h<-H_0\},L\setminus\{0\})
\end{align*}
for some $H_0>0$;
    \item There exists $\gamma>0$ such that for any
$f\in C^\infty(\{|h|>H_0\},\Lambda^{p,q}Y)$,
\begin{align*}
\bar\partial_L(f\otimes\tau_\pm)=(\bar\partial f+A_L\wedge f)
\otimes\tau_\pm,\qquad |\nabla^j A_L|\leq C_j e^{-\gamma|h|},
\quad \forall j\geq 0.
\end{align*}
\end{itemize}
\end{definition}
\begin{remark}
    For example, the trivial line bundle $\mathcal O_X$ and compact supported line bundles constructed in \Cref{sec:compact-supported} are all asymptotically trivial.
\end{remark}

For any $a,b\neq 0$, take a weight function
$\phi_{a,b}\in C^\infty(Y,\mathbb R)$ such that
\begin{align*}
\phi_{a,b}
=
\begin{cases}
ah, & h>H_0,\\
b|h|, & h<-H_0.
\end{cases}
\end{align*}
The behavior of $\phi_{a,b}$ in the compact set $h^{-1}([-H_0,H_0])$ does not affect the arguments, since their induced norms are equivalent.
A special case is $(a,b)=(\rho,-\rho)$
for $\rho\neq 0$, which is called single linear weight. In this case, we take
$\phi_{\rho,-\rho}:=\rho h$.

Lifting the Gauduchon metric and Chern connection
$(\omega,\nabla_X)$ on $X$ gives a $T$-invariant metric and connection $(\pi^*\omega,\nabla)$ on $Y$.
Fix a smooth Hermitian metric $h_L$ and a
unitary connection $\nabla_L$ on $L$ such that
$|\tau_\pm|_{h_L}\equiv 1$ and $\nabla_L\tau_\pm\equiv 0$. Then we can define the classical Sobolev spaces $W^k(Y,\Lambda^{p,q}\otimes L)$ by $(\pi^*\omega,\nabla,h_L,\nabla_L)$. For \textbf{negative} integers $k=-m<0$, define $W^{-m}(\Lambda^{p,q}Y\otimes L)$ to be the continuous anti-linear dual space of $W^{m}(\Lambda^{p,q}Y\otimes L)$. Here the anti-linear convention is to give a natural continuous embedding
\begin{align*}
    L^2(Y,\Lambda^{p,q}\otimes L)&\hookrightarrow W^{-m}(Y,\Lambda^{p,q}\otimes L)\\
    u&\longmapsto \int_Y \langle u,-\rangle_{\pi^*\omega,h_L}dV.
\end{align*}
Considering negative orders is \textbf{essential} for the applications in \Cref{sec:topology}, since we need to deal with currents there.
\begin{definition}
    Define the \textbf{weighted Sobolev spaces}
\begin{align*}
W^k_{a,b}(Y,\Lambda^{p,q}\otimes L)
:=
\left\{
u : e^{-\phi_{a,b}}u
\in W^k(Y,\Lambda^{p,q}\otimes L)
\right\},
\end{align*}
and the \textbf{weighted norms}
\begin{align*}
\|u\|_{k;a,b}
:=
\|e^{-\phi_{a,b}}u\|_{W^k}.
\end{align*}
\end{definition}
\begin{remark}
    $a,b>0$ means that we admit at most exponential growth; while $a,b<0$ means that we require the section has an exponential decay.
\end{remark}

Since $h\circ T=h+1$,
$|\nabla^j h|\leq C_j$ for all $j\geq 1$.
Thus $|\nabla^j\phi|\leq C_{j,a,b}$
for all $j\geq 1$.
We have
\begin{align*}
\bar\partial_L:
W^k_{a,b}(\Lambda^{p,q}Y\otimes L)
\longrightarrow
W^{k-1}_{a,b}(\Lambda^{p,q+1}Y\otimes L).
\end{align*}
Thus for any integer $k\in\mathbb Z$, we can define
the \textbf{weighted Sobolev complex}
\begin{align*}
0\to
W^k_{a,b}(\Lambda^{p,0}Y\otimes L)
\xrightarrow{\bar\partial_L}
W^{k-1}_{a,b}(\Lambda^{p,1}Y\otimes L)\xrightarrow{\bar\partial_L}
W^{k-2}_{a,b}(\Lambda^{p,2}Y\otimes L)
\to 0.
\end{align*}

Our goal is to prove the Hodge operators $\db_L+\db_L^{*\phi}$ related this complex are Fredholm, hence we can define finite dimensional cohomology of the weighted complex. Recall that:

\begin{definition}
    Let $H_1,H_2$ be Banach spaces, $T:H_1\to H_2$ be a bounded linear operator. $T$ is called \textbf{Fredholm} if
    \begin{align*}
        \dim\ker T<\infty,\quad\dim\coker T<\infty,\quad \im T\subseteq Y \text{ is closed}.
    \end{align*}
    The \textbf{Fredholm index} is defined by
    \begin{align*}
        \ind T:=\dim\ker T-\dim\coker T.
    \end{align*}
\end{definition}
\begin{remark}
    If $H_1$ and $H_2$ are also Hilbert spaces and $\im T$ is closed, then $H_2=\im T\oplus (\im T)^\perp$ and $(\im T)^\perp=\ker T^*$, hence $\coker T\simeq \ker T^*$.
\end{remark}

A standard criterion to the Fredholm property is the following Atkinson's theorem:
\begin{proposition}[Atkinson's Theorem]\label{prop:Atkinson}
    A bounded linear operator $T:H_1\to H_2$ between Hilbert spaces is Fredholm if and only if there exists a bounded linear operator $S:H_2\to H_1$ and compact operators $K_1:H_1\to H_1$, $K_2:H_2\to H_2$ such that
    \begin{align*}
        ST=I+K_1,\qquad TS=I+K_2.
    \end{align*}
\end{proposition}
\begin{proof}
    See \cite[Chapter XI, Definition 2.1, Theorem 2.3 and Corollary 2.4]{Conway}.
\end{proof}

\subsection{Periodic Case (I)}

In this subsection, we consider
$\mathcal L=\mathcal O_Y$ and single linear weight
$(a,b)=(\rho,-\rho)$, $\phi_{a,b}=\rho h$.
By definition, the multiplication
\begin{align*}
   e^{-\rho h}\cdot: W^k_{\rho,-\rho}(\Lambda^{p,q}Y)&\longrightarrow
W^k(\Lambda^{p,q}Y)\\
u\quad&\longmapsto w:=e^{-\rho h}u
\end{align*}
is an isometry.

Through this isometry, we can transform the operator
$\bar\partial$ between the weighted spaces
to a new operator $\bar\partial_\rho$
between classical spaces:
\begin{align*}
\begin{tikzcd}[
    ampersand replacement=\&,
    column sep=2.5em,
    row sep=3em
]
W^k_{\rho,-\rho}(\Lambda^{p,q}Y)
    \arrow[r, "e^{-\rho h}\cdot"]
    \arrow[d, "\bar\partial"']
\&
W^k(\Lambda^{p,q}Y)
    \arrow[d, "\bar\partial_\rho"]
\\
W^{k-1}_{\rho,-\rho}(\Lambda^{p,q+1}Y)
    \arrow[r, "e^{-\rho h}\cdot"']
\&
W^{k-1}(\Lambda^{p,q+1}Y)
\end{tikzcd}
\qquad
\begin{tikzcd}[
    ampersand replacement=\&,
    column sep=1.5em,
    row sep=3em
]
u
    \arrow[r, mapsto]
    \arrow[d, mapsto]
\&
w
    \arrow[d, mapsto]
\\
\bar\partial u
    \arrow[r, mapsto]
\&
\bar\partial_\rho w
\end{tikzcd}
\end{align*}
where
\begin{align*}
\bar\partial_\rho w=e^{-\rho h}\bar\partial(e^{\rho h}w)=(\bar\partial+\rho\bar\partial h\wedge)w.
\end{align*}

To analyze the operator $\db_\rho$, we introduce the tool called Fourier--Laplace transform. 

\subsection{Fourier--Laplace transform}

Let $V:=h^{-1}([0,1])\subseteq Y$ be a
fundamental domain of $X$.
For any $w\in W^k(\Lambda^{p,q}Y)$,
we have
\begin{align*}
\left\{
w_n:=(T^n)^*w|_V
\right\}_{n\in\mathbb Z}
\in\ell^2(W^k(\Lambda^{p,q}V)),
\end{align*}
since
\begin{align*}
\|\{w_n\}\|_{\ell^2}^2=\sum_n
\|(T^n)^*w\|_{W^k(\Lambda^{p,q}V)}^2=\sum_n
\|w\|_{W^k(\Lambda^{p,q}T^nV)}^2=\|w\|_{W^k(\Lambda^{p,q}Y)}^2.
\end{align*}

For the sequence $\{w_n\}$,
we can define its ``Fourier series''.
For rigorousness, we first consider
$w\in C_c^\infty(\Lambda^{p,q}Y)$.
Define
\begin{align*}
\widetilde{w}(\theta)(y)
:=\sum_{n\in\mathbb Z}
e^{-\sqrt{-1}\theta(n+h(y))}
(T^n)^*w(y),
\qquad
\theta\in[0,2\pi],\quad y\in Y.
\end{align*}

Since $w\in C_c^\infty$, the summation
is locally finite, thus
$\widetilde{w}(\theta)
\in C^\infty(\Lambda^{p,q}Y)$.
Moreover,
\begin{align*}
\widetilde{w}(\theta)(Ty)
&=\sum_n
e^{-\sqrt{-1}\theta(n+h(y)+1)}
(T^{n+1})^*w(y)=\widetilde{w}(\theta)(y).
\end{align*}
Hence $\widetilde{w}(\theta)$ is
$T$-invariant. It therefore descends to a form on $X$, denoted by $\mathcal Fw(\theta)\in C^\infty(\Lambda^{p,q}X)$ and called the \textbf{Fourier transform} of $w$.

\begin{proposition}\label{prop:Fourier-bounded}
For any $k\geq 0$, there exists $C_k\geq 1$
such that for any
$w\in C_c^\infty(\Lambda^{p,q}Y)$,
\begin{align}\label{eqn:Fourier-equivalent}
C_k^{-1}\|w\|_{W^k(Y)}
\leq
\|\mathcal Fw\|_{L_\theta^2W^k(X)}\leq
C_k\|w\|_{W^k(Y)},
\end{align}
where
\begin{align*}
\|u\|_{L_\theta^2W^k(X)}
:=
\left(
\int_0^{2\pi}
\|u(\theta)\|_{W^k(X)}^2
\frac{d\theta}{2\pi}
\right)^{1/2}.
\end{align*}
Moreover, for $k=0$, we have the isometry
\begin{align}\label{eqn:Fourier-isometry}
\|\mathcal Fw\|_{L_\theta^2L^2(X)}
=
\|w\|_{L^2(Y)}.
\end{align}
\end{proposition}

\begin{proof}
\textbf{Case $k=0$.}
For any $\theta\in[0,2\pi]$,
\begin{align*}
\|\mathcal Fw(\theta)\|_{L^2(X)}^2
&=
\int_V
\left|
\sum_n
e^{-\sqrt{-1}\theta(n+h(y))}
(T^n)^*w(y)
\right|^2\,dV_y\\
&=
\int_V
\left|
\sum_n
e^{-\sqrt{-1}n\theta}
(T^n)^*w(y)
\right|^2\,dV_y\\
&=
\int_V
\left|
\sum_n
e^{-\sqrt{-1}n\theta}
w_n(y)
\right|^2\,dV_y,
\end{align*}
where the second equality follows from
$|e^{-\sqrt{-1}\theta h}|\equiv 1$.
Then
\begin{align*}
\|\mathcal Fw\|_{L_\theta^2L^2(X)}^2
&=
\int_0^{2\pi}
\int_V
\left|
\sum_n e^{-\sqrt{-1}n\theta}
w_n(y)
\right|^2
\,dV_y\,\frac{d\theta}{2\pi}\\
&=
\int_V
\int_0^{2\pi}
\left|
\sum_n e^{-\sqrt{-1}n\theta}
w_n(y)
\right|^2
\frac{d\theta}{2\pi}\,dV_y\\
&=
\int_V
\sum_n|w_n(y)|^2\,dV_y=
\sum_n
\|w_n\|_{L^2(\Lambda^{p,q}V)}^2=
\|w\|_{L^2(\Lambda^{p,q}Y)}^2.
\end{align*}

\noindent\textbf{Case $k\geq 1$.}
\begin{align*}
\|\omega\|_{W^k(\Lambda^{p,q}Y)}^2
=\sum_{j=0}^k
\|\nabla^j\omega\|_{L^2(\Lambda^{p,q}Y)}^2=
\sum_{j=0}^k
\|\mathcal F(\nabla^j\omega)\|_{L_\theta^2L^2(X)}^2,
\end{align*}
where
\begin{align*}
\mathcal{F}(\nabla^j w)&=\sum_n e^{-\sqrt{-1}\theta(n+h)}
(T^n)^*\nabla^j\omega\\
&=e^{-\sqrt{-1}\theta h}
\nabla^j\left(
\sum_n e^{-\sqrt{-1}n\theta}(T^n)^*\omega
\right)\\
&=e^{-\sqrt{-1}\theta h}\nabla^j(e^{\sqrt{-1}\theta h}\mathcal F\omega)\\
&=e^{-\ii\theta h}\sum_{r=0}^j
\nabla^r(e^{\sqrt{-1}\theta h})
*
\nabla^{j-r}(\mathcal F\omega).
\end{align*}
Thus
\begin{align*}
\|\omega\|_{W^k(\Lambda^{p,q}Y)}^2=
\sum_{j=0}^k
\|\mathcal F(\nabla^j\omega)\|_{L_\theta^2L^2(X)}^2
&\leq
C\sum_{j=0}^k
\|\nabla^j(\mathcal F\omega)\|_{L_\theta^2L^2(X)}^2=
C\|\mathcal F\omega\|_{L_\theta^2W^k(X)}^2.
\end{align*}

On the other hand,
\begin{align*}
\nabla^j(\mathcal F\omega)
&=
\nabla^j\left(
e^{-\sqrt{-1}\theta h}
\sum_n e^{-\sqrt{-1}n\theta}(T^n)^*\omega
\right)\\
&=
\sum_{r=0}^j
\nabla^{j-r}(e^{-\sqrt{-1}\theta h})
*
\left(
\sum_n e^{-\sqrt{-1}n\theta}
(T^n)^*\nabla^r\omega
\right)\\
&=
\sum_{r=0}^j
\nabla^{j-r}(e^{-\sqrt{-1}\theta h})
*
e^{\sqrt{-1}\theta h}
\mathcal F(\nabla^r\omega).
\end{align*}
Therefore,
\begin{align*}
\|\mathcal F\omega\|_{L_\theta^2W^k(X)}^2
&=
\sum_{j=0}^k
\|\nabla^j(\mathcal F\omega)\|_{L_\theta^2L^2(X)}^2\\
&\leq
C\sum_{j=0}^k
\|\mathcal F(\nabla^j\omega)\|_{L_\theta^2L^2(X)}^2=
C\sum_{j=0}^k
\|\nabla^j\omega\|_{L^2(Y)}^2=
C\|\omega\|_{W^k(Y)}^2.
\end{align*}
\end{proof}

\begin{corollary}
    The linear transformation $\mathcal{F}$ can be extended to
\begin{align*}
\mathcal F:
W^k(\Lambda^{p,q}Y)
\longrightarrow
L^2([0,2\pi];W^k(\Lambda^{p,q}X)),
\qquad k\geq 0,
\end{align*}
satisfying \eqref{eqn:Fourier-equivalent} and \eqref{eqn:Fourier-isometry}.
\end{corollary}

\begin{proof}
It follows from the fact that
$C_c^\infty(\Lambda^{p,q}Y)$ is dense in
$W^k(\Lambda^{p,q}Y)$.
\end{proof}

\begin{proposition}\label{prop:Fourier-inverse}
    For any $\phi\in L^2([0,2\pi];L^2(\Lambda^{p,q}X))$, define
    \begin{align*}
        w_n:=\left.\int_0^{2\pi} e^{\ii\theta(n+h)}\pi^*\phi(\theta)\frac{d\theta}{2\pi}\right|_V\in L^2(\Lambda^{p,q}V),
    \end{align*}
    and define $w|_{T^n V}:=(T^{-n})^*w_n$.

    Then $w\in L^2(\Lambda^{p,q}Y)$ and satisfies $\mathcal{F}w=\phi$. We define \textbf{Fourier inverse transform}
    \begin{align*}
        \mathcal{F}^{-1}:L^2([0,2\pi];L^2(\Lambda^{p,q}X))&\longrightarrow L^2(\Lambda^{p,q}Y)\\
        \phi&\longmapsto w.
    \end{align*}

    Moreover, $\mathcal{F}^{-1}$ can be extended to a bounded linear operator
    \begin{align*}
        \mathcal{F}^{-1}:L^2([0,2\pi];W^1(\Lambda^{p,q}X))\longrightarrow W^1(\Lambda^{p,q}Y).
    \end{align*}
\end{proposition}
\begin{proof}
    Let $\psi(\theta):=e^{\ii\theta h} \pi^*\phi(\theta)|_V\in L^2(\Lambda^{p,q}V)$. Since $\|\psi(\theta)\|_{L^2(V)}=\|\phi(\theta)\|_{L^2(X)}$, $\psi\in L^2([0,2\pi];L^2(\Lambda^{p,q}V))$. Thus $w_n$ is the Hilbert-space-valued Fourier coefficient:
    \begin{align*}
        w_n=\int_0^{2\pi}e^{\ii n\theta}\psi(\theta) \frac{d\theta}{2\pi}=:\widehat\psi(n).
    \end{align*}
    By Plancherel theorem,
    \begin{align*}
        \sum_n\|w_n\|^2_{L^2(V)}=\sum_n\|\widehat\psi(n)\|^2_{L^2(V)}=\int_0^{2\pi}\|\psi(\theta)\|^2_{L^2(V)}\frac{d\theta}{2\pi}=\|\phi\|^2_{L^2_\theta L^2(X)}.
    \end{align*}
    Then
    \begin{align*}
        \|w\|^2_{L^2(Y)}=\sum_n\|w\|^2_{L^2(T^nV)}=\sum_n\|w_n\|^2_{L^2(V)}=\|\phi\|^2_{L^2_\theta L^2(X)},
    \end{align*}
    therefore $w\in L^2(\Lambda^{p,q}Y)$.

    By Plancherel theorem,
    \begin{align*}
        \psi(\theta)=\sum_n e^{-\ii n\theta}\widehat\psi(n)=\sum_n e^{-\ii n\theta}w_n \text{ in } L^2([0,2\pi];L^2(\Lambda^{p,q}V)).
    \end{align*}
    Then
    \begin{align*}
        \pi^*(\mathcal{F}w)(\theta)|_V&=e^{-\ii\theta h}\sum_n e^{-\ii n\theta}(T^n)^*w|_V\\
        &=e^{-\ii\theta h}\sum_n e^{-\ii n\theta}w_n\\
        &=e^{-\ii \theta h}\psi(\theta)\\
        &=\pi^*\phi(\theta)|_V.
    \end{align*}
    Thus $\mathcal{F}w=\phi$.

    Assume $\phi\in L^2([0,2\pi];W^1(\Lambda^{p,q}X))$. Since
    \begin{align*}
        \nabla\psi(\theta)=e^{\ii\theta h}\left(\pi^*\nabla\phi(\theta)+\ii\theta\nabla h\otimes\pi^*\phi(\theta)\right),
    \end{align*}
    and $|\nabla h|\le C$, $\|\psi(\theta)\|_{W^1}\le C\|\phi(\theta)\|_{W^1}$ for any $\theta\in [0,2\pi]$. Thus $\psi\in L^2([0,2\pi];W^1(\Lambda^{p,q}V))$. Again by Plancherel theorem,
    \begin{align*}
        \sum_n\|w_n\|^2_{W^1(V)}=\sum_n\|\widehat\psi(n)\|^2_{W^1(V)}=\int_0^{2\pi}\|\psi(\theta)\|^2_{W^1(V)}\frac{d\theta}{2\pi}\le C\|\phi\|^2_{L^2_\theta W^1(X)}.
    \end{align*}
    To get $w\in W^1(\Lambda^{p,q}Y)$, we also need to check the gluing condition. Let $\Sigma_i:=h^{-1}(i)$ and $\tr_i:W^1(V,\Lambda^{p,q}Y)\to L^2(\Sigma_i,\Lambda^{p,q}Y)$ be the bounded trace operator for $i=0,1$, since $\dd V=\Sigma_0\sqcup\Sigma_1$. Since 
    \begin{align*}
        T^*\tr_1\psi(\theta)&=T^*\tr_1\left(e^{\ii\theta h}\pi^*\phi(\theta)|_V\right)=T^*\left(e^{\ii\theta}\pi^*\phi(\theta)|_{\Sigma_1}\right)\\
        &=e^{\ii\theta}\pi^*\phi(\theta)|_{\Sigma_0}=e^{\ii\theta}\tr_0\psi(\theta_0),
    \end{align*}
    we have
    \begin{align*}
        T^*\tr_1w_n=\int_0^{2\pi}e^{\ii n\theta}T^*\tr_1\psi(\theta)\frac{d\theta}{2\pi}=\int_0^{2\pi}e^{\ii (n+1)\theta}\tr_0\psi(\theta)\frac{d\theta}{2\pi}=\tr_0 w_{n+1}.
    \end{align*}
    Hence $\tr_n(w|_{T^nV})=\tr_n(w|_{T^{n-1}V})$. Then by \cite[Theorem 18.1 (ii)]{Leoni}, $w\in W^1(\Lambda^{p,q}Y)$ and $\|w\|_{W^1(Y)}\le C\|\phi\|_{L^2_\theta W^1(X)}$.
\end{proof}

\begin{remark}
    We can also define the Fourier transform $\mathcal{F}$ for $k=-m<0$ by considering the dual of $\mathcal{F}^{-1}:L^2([0,2\pi];W^m(\Lambda^{p,q}X))\to W^m(\Lambda^{p,q}Y)$. In fact, we will only use the $L^2$ case to prove the Fredholm property and use the elliptic theory for the general $k$, where the latter doesn't need $\mathcal{F}$.
\end{remark}

Now we focus on
$\bar\partial:W^1_{\rho,-\rho}\to L^2_{\rho,-\rho}$
and get a longer diagram using Fourier transform:
\begin{center}
\resizebox{\textwidth}{!}{%
\begin{tikzcd}[
    ampersand replacement=\&,
    column sep=2em,
    row sep=2.8em
]
W^1_{\rho,-\rho}(\Lambda^{p,q}Y)
    \arrow[r, "e^{-\rho h}"]
    \arrow[d, "\bar\partial"']
\&
W^1(\Lambda^{p,q}Y)
    \arrow[r, "\mathcal F"]
    \arrow[d, "\bar\partial_\rho"']
\&
L^2([0,2\pi];W^1(\Lambda^{p,q}X))
    \arrow[d, "\bar\partial_{\rho,\theta}"]
\\
L^2_{\rho,-\rho}(\Lambda^{p,q+1}Y)
    \arrow[r, "e^{-\rho h}"']
\&
L^2(\Lambda^{p,q+1}Y)
    \arrow[r, "\mathcal F"']
\&
L^2([0,2\pi];L^2(\Lambda^{p,q+1}X))
\end{tikzcd}
\qquad
\begin{tikzcd}[
    ampersand replacement=\&,
    column sep=1.4em,
    row sep=2.8em
]
u
    \arrow[r, mapsto]
    \arrow[d]
\&
w
    \arrow[r, mapsto]
    \arrow[d]
\&
\mathcal Fw
    \arrow[d]
\\
\bar\partial u
    \arrow[r, mapsto]
\&
\bar\partial_\rho w
    \arrow[r, mapsto]
\&
\bar\partial_{\rho,\theta}(\mathcal Fw)
\end{tikzcd}%
}
\end{center}

We compute the expression of
$\{\bar\partial_{\rho,\theta}\}_{\theta\in[0,2\pi]}$
as follows:
\begin{align*}
\mathcal Fw(\theta)
&=
\sum_n e^{-\sqrt{-1}\theta(n+h)}
(T^n)^*w,\\
\bar\partial(\mathcal Fw)
&=
-\sqrt{-1}\theta\,
\bar\partial h\wedge\mathcal Fw
+\mathcal F(\bar\partial w).
\end{align*}
Therefore,
\begin{align*}
\mathcal F(\bar\partial_\rho w)
&=
\mathcal F(\bar\partial w
+\rho\bar\partial h\wedge w)\\
&=
\mathcal F(\bar\partial w)
+\rho\bar\partial h\wedge\mathcal Fw\\
&=
\bar\partial(\mathcal Fw)
+(\rho+\sqrt{-1}\theta)
\bar\partial h\wedge\mathcal Fw=:
\bar\partial_{\rho,\theta}(\mathcal Fw),
\end{align*}
where
$\bar\partial_{\rho,\theta}
:=\bar\partial+(\rho+\sqrt{-1}\theta)
\bar\partial h\wedge$.
Since $\bar\partial h$ is $T$-invariant,
$\bar\partial_{\rho,\theta}$ descends to an
operator on $X$. For any $\theta\in[0,2\pi]$,
\begin{align*}
\bar\partial_{\rho,\theta}:
W^1(\Lambda^{p,q}X)
\longrightarrow L^2(\Lambda^{p,q+1}X).
\end{align*}

Moreover, we consider the formal adjoint operator $\db_\rho^*$ of $\db_\rho$, i.e. $\db_\rho^*:W^1(\Lambda^{p,q}Y)\to L^2(\Lambda^{p,q-1}Y)$ satisfies
\begin{align*}
    \langle \db_\rho v,w\rangle_{L^2(Y)}=\langle v,\db_\rho^* w\rangle_{L^2(Y)},\qquad \forall v,w\in C^\infty_c.
\end{align*}
Since $\mathcal{F}$ is an isometry for $L^2(\Lambda^{p,q}Y)\to L^2([0,2\pi];L^2(\Lambda^{p,q}X))$, we have
\begin{align*}
    \langle v,w\rangle_{L^2(Y)}=\langle \mathcal{F}v,\mathcal{F}w\rangle_{L^2_\theta L^2(X)}.
\end{align*}
Let $\db_{\rho,\theta}^*:W^1(\Lambda^{p,q}X)\to L^2(\Lambda^{p,q-1}X)$ be the formal adjoint of $\db_{\rho,\theta}$ for any $\theta\in [0,2\pi]$, then
\begin{align*}
    \langle \mathcal{F}v,\mathcal{F}(\db_\rho^*w)\rangle_{L^2_\theta L^2(X)}&=\langle v,\db_\rho^*w\rangle_{L^2(Y)}=\langle \db_\rho v,w\rangle_{L^2(Y)}=\langle \db_{\rho,\theta}(\mathcal{F}v),\mathcal{F}w\rangle_{L^2_\theta L^2(X)}\\
    &=\int_0^{2\pi}\int_X \langle\db_{\rho,\theta}(\mathcal{F}v),\mathcal{F}w\rangle_{L^2(X)} \;dV_x \frac{d\theta}{2\pi}\\
    &=\int_0^{2\pi}\int_X \langle\mathcal{F}v,\db_{\rho,\theta}^*(\mathcal{F}w)\rangle_{L^2(X)} \;dV_x \frac{d\theta}{2\pi}\\
    &=\langle \mathcal{F}v,\db_{\rho,\theta}^*(\mathcal{F}w)\rangle_{L^2_\theta L^2(X)},
\end{align*}
hence we also have $\mathcal{F}(\db_\rho^* w)=\db^*_{\rho,\theta}(\mathcal{F}w)$.

We summarize as the following proposition:

\begin{proposition}\label{prop:db_rho-interwine}
For any $\theta\in[0,2\pi]$, define the operators
\begin{align*}
\db_{\rho,\theta}
:=&
\db+(\rho+\sqrt{-1}\theta)
\db h\wedge:W^1(\Lambda^{p,q}X)\longrightarrow L^2(\Lambda^{p,q+1}X),\\
\db_{\rho,\theta}^*
:=&
\db^*+(\rho-\sqrt{-1}\theta)
(\db h\wedge)^*:W^1(\Lambda^{p,q}X)\longrightarrow L^2(\Lambda^{p,q-1}X).
\end{align*}
Then for any $\omega\in W^1(\Lambda^{p,q}Y)$,
we have
\begin{align*}
\mathcal F(\db_\rho\omega)
=
\db_{\rho,\theta}(\mathcal F\omega),\qquad \mathcal{F}(\db_\rho^*w)=\db_{\rho,\theta}^*(\mathcal{F}w).
\end{align*}
\end{proposition}

The combination of two-step transformation
$u\mapsto w:=e^{-\rho h}u\mapsto\mathcal Fw$
is called \textbf{Fourier--Laplace transform}, since
\begin{align*}
\mathcal F(e^{-\rho h}u)
&=
\sum_n e^{-\sqrt{-1}\theta(n+h)}
(T^n)^*(e^{-\rho h}u)=
\sum_n e^{-(\rho+\sqrt{-1}\theta)(n+h)}
(T^n)^*u,
\end{align*}
where the decay term $e^{-\rho(n+h)}$ is called the Laplace part,
and the phase term $e^{-\sqrt{-1}\theta(n+h)}$ is called the Fourier part.

\subsection{Periodic Case (II)}
Using Fourier--Laplace transform, we have already reduced the analysis of the elliptic operator $D_\rho:=\db_\rho+\db_\rho^*$ on $Y$ to the analysis of a family of elliptic operators $D_{\rho,\theta}:=\db_{\rho,\theta}+\db_{\rho,\theta}^*$ on $X$. Now we further regard $\db_{\rho,\theta}$ as the differential of  Dolbeault complex of $P_\lambda\in \mathrm{Pic}^0(X)$.

Fix $\rho \in\RR\setminus\{0\}$ and $\theta\in[0,2\pi]$. Let $p\in\{0,2\}$. For any $w\in C^\infty(\Lambda^{p,q}X)$, define
\begin{align*}
    \widehat w:=e^{(\rho+\ii\theta)h}\pi^*w\in C^\infty(\Lambda^{p,q}Y).
\end{align*}
Note that
\begin{align}\label{eqn:db-interwine}
    \db\widehat w=e^{(\rho+\ii\theta)h}\left((\rho+\ii\theta)\db h\wedge\pi^*w+\pi^*\db w\right)=\widehat{\db_{\rho,\theta}w}.
\end{align}
Moreover, $\widehat w$ satisfies an equivariant condition:
\begin{align}\label{eqn:w-equivariant}
    T^*\widehat w=T^*(e^{(\rho+\ii\theta)h}\pi^*w)=\lambda \widehat w,\qquad \lambda:=e^{\rho+\ii\theta}\in\CC^*.
\end{align}

In fact, holomorphic functions on $Y$ with such equivariant condition are equivalent to sections of flat line bundle $P_\lambda\in \mathrm{Pic}^0(X)$ on $X$. See \Cref{sec:line-bundle} for details. Thus we have:
\begin{proposition}\label{prop:complex-isomorphism}
    Let $\lambda:=e^{\rho+\ii\theta}\in \CC^*$ and $P_\lambda\in \mathrm{Pic}^0(X)$ be the line bundle defined in \Cref{sec:line-bundle}. Then there exists a complex linear isomorphism
    \begin{align*}
        \Psi:C^\infty(\Lambda^{p,q}X)&\xrightarrow{\;\simeq\;} C^\infty(\Lambda^{p,q}X\otimes P_{\lambda})\\
        w&\longmapsto \widehat w:=e^{(\rho+\ii\theta) h}\pi^*w,
    \end{align*}
    satisfying
    \begin{align*}
        \Psi(\db_{\rho,\theta}w)=\db_{P_\lambda}\Psi(w).
    \end{align*}
    Consequently, it induces isomorphisms
    \begin{align*}
        \Psi_*:H^q(C^\infty(\Lambda^{p,\bullet}X),\db_{\rho,\theta})\simeq H^q(X,\Omega^p_X\otimes P_\lambda).
    \end{align*}
\end{proposition}
\begin{proof}
    By \eqref{eqn:w-equivariant} and \Cref{prop:P-equivariant}, $\widehat w\in C^\infty(\Lambda^{p,q}X\otimes P_\lambda)$. Conversely, if $\widehat w\in C^\infty(\Lambda^{p,q}Y)$ satisfying $T^*\widehat w=\lambda\widehat w$, then $e^{-(\rho+\ii\theta)h}\widehat w$ is $T$-invariant, hence decends to a smooth form $w\in C^\infty(\Lambda^{p,q}X)$. This proves that $\Psi$ is an isomorphism.

    By \eqref{eqn:db-interwine} and \Cref{prop:P-equivariant}, $\Psi(\db_{\rho,\theta}w)=\db\widehat w=\db_{P_\lambda}\Psi(w)$. The cohomology isomorphisms follows from the isomorphism of the Dolbeault complex.
\end{proof}

Since we know the cohomology of the Dolbeault complex $(C^{\infty}(\Lambda^{p,\bullet}X\otimes P_\lambda),\db_{P_\lambda})$ for $p=0,2$ in \Cref{prop:P-cohomology}, the reduction above leads to estimates on $\db_{\rho,\theta}$.
\begin{proposition}
    Let $\rho\neq 0$, $\theta\in[0,2\pi]$ and $p\in \{0,2\}$. Then the operator
    \begin{align*}
        D_{\rho,\theta}:=\db_{\rho,\theta}+\db_{\rho,\theta}^*:W^1(\Lambda^{p,\bullet}X)\to L^2(\Lambda^{p,\bullet}X)
    \end{align*}
    is a bounded linear isomorphism.
    
    Moreover, there exists $C_\rho>0$ independent of $\theta$, such that the inverse operator
    \begin{align*}
        D_{\rho,\theta}^{-1}:L^2(\Lambda^{p,\bullet}X)\to W^1(\Lambda^{p,\bullet}X)
    \end{align*}
    is uniformly bounded
    \begin{align*}
        \|w\|_{W^1}\le C_\rho\|D_{\rho,\theta} w\|_{L^2}.
    \end{align*}
\end{proposition}
\begin{proof}
    Since $\rho\neq 0$, $\lambda=e^{\rho+\ii\theta}\neq 1$. \Cref{prop:P-cohomology} gives 
    \begin{align*}
        H^q(X,P_\lambda)=H^q(X,\mathcal K_X\otimes P_\lambda)=0,\quad q=0,1,2.
    \end{align*}
    Then \Cref{prop:complex-isomorphism} implies elliptic complex $(C^{\infty}(\Lambda^{p,\bullet}X),\db_{\rho,\theta})$ is acyclic for $p\in \{0,2\}$.

    For any $u\in \ker D_{\rho,\theta}\subseteq W^1(\Lambda^{p,\bullet}X)$, $u\in C^\infty$ by the elliptic regularity. Since $\db_{\rho,\theta}^2=0$, $\langle\db_{\rho,\theta}u,\db_{\rho,\theta}^*u\rangle_{L^2}=\langle\db_{\rho,\theta}^2 u,u\rangle_{L^2}=0$. Thus
    \begin{align*}
        0=\|D_{\rho,\theta}u\|^2_{L^2}=\|\db_{\rho,\theta}u\|^2_{L^2}+\|\db_{\rho,\theta}^*u\|^2_{L^2}.
    \end{align*}
    Hence $\db_{\rho,\theta}u=\db_{\rho,\theta}^*u=0$. Let $u=u_0+u_1+u_2$, where $u_i\in C^\infty(\Lambda^{p,i}X)$. Then $\db_{\rho,\theta}u=\db_{\rho,\theta}^*u=0$ implies $\db_{\rho,\theta}u_i=\db_{\rho,\theta}^*u_i=0$. $H^q(C^\infty(\Lambda^{p,\bullet}X),\db_{\rho,\theta})=0$ gives $v_{i-1}\in C^\infty(\Lambda^{p,i-1}X)$ such that $u_i=\db_{\rho,\theta} v_{i-1}$ for $i=1,2$ and $u_0=0$.
    \begin{align*}
        \|u_i\|^2_{L^2}=\langle\db_{\rho,\theta} v_{i-1},u_i\rangle_{L^2}=\langle v_{i-1},\db_{\rho,\theta}^*u_i\rangle_{L^2}=0.
    \end{align*}
    Thus $u=0$. Hence $\ker D_{\rho,\theta}=0$. In fact, this also follows from the Hodge theorem $\ker D_{\rho,\theta}=\ker \Delta_{\rho,\theta}=\bigoplus_q H^q(C^\infty(\Lambda^{p,\bullet}X),\db_{\rho,\theta})=0$.

    Then by Fredholm theory of the self-adjoint elliptic operators on compact manifold $X$, $\mathrm{Im}D_{\rho,\theta}=(\ker D_{\rho,\theta})^\perp=L^2(\Lambda^{p,\bullet}X)$. Thus $D_{\rho,\theta}:W^1\to L^2$ is bijective. The bounded inverse theorem gives its bounded inverse operator $D_{\rho,\theta}^{-1}$.

    Finally we establish the uniform estimate. Recall
    \begin{align*}
        D_{\rho,\theta}=\db_{\rho,\theta}+\db_{\rho,\theta}^*=\db+\db^*+(\rho+\ii\theta)A+(\rho-\ii\theta)A^*,
    \end{align*}
    where $A:=\db h\wedge\cdot$ is a smooth zero-order operator on the compact manifold $X$. Thus
    \begin{align*}
        D_{\rho,\theta}-D_{\rho,\theta_0}=\ii(\theta-\theta_0)(A-A^*),\qquad \|D_{\rho,\theta}-D_{\rho,\theta_0}\|_{W^1\to L^2}\le C|\theta-\theta_0|,
    \end{align*}
    i.e. $\theta\mapsto D_{\rho,\theta}$ is continuous.
    Since each $D_{\rho,\theta}$ is invertible, $\theta\mapsto D_{\rho,\theta}^{-1}$ is also continuous by Neumann series. Then by compactness of $[0,2\pi]$,
    \begin{align*}
        C_\rho:=\sup_{\theta\in[0,2\pi]}\|D_{\rho,\theta}^{-1}\|_{L^2\to W^1}<\infty
    \end{align*}
    satisfies the assertion.
\end{proof}

Collecting $D_{\rho,\theta}^{-1}$ for $\theta\in [0,2\pi]$ gives an inverse operator.
\begin{proposition}\label{prop:D_rho_cdot-inverse}
    Define the bounded linear operator
    \begin{align*}
        D_{\rho,\cdot}:L^2([0,2\pi];W^1(\Lambda^{p,\bullet}X))&\longrightarrow L^2([0,2\pi];L^2(\Lambda^{p,\bullet}X))\\
        \left(\theta\mapsto w(\theta)\right)&\longmapsto \left(\theta\mapsto D_{\rho,\theta}w(\theta)\right).
    \end{align*}
    Then
    \begin{align}\label{eqn:D_rho-interwine}
        \mathcal{F}\circ D_\rho=D_{\rho,\cdot}\circ \mathcal{F},
    \end{align}
    and has a bounded inverse operator for $\rho\neq 0$ and $p\in \{0,2\}$
    \begin{align*}
        R_{\rho,\cdot}:L^2([0,2\pi];L^2(\Lambda^{p,\bullet}X))&\longrightarrow L^2([0,2\pi];W^1(\Lambda^{p,\bullet}X))\\
        \left(\theta\mapsto w(\theta)\right)&\longmapsto \left(\theta\mapsto D_{\rho,\theta}^{-1}w(\theta)\right).
    \end{align*}
\end{proposition}
\begin{proof}
    \eqref{eqn:D_rho-interwine} follows from \Cref{prop:db_rho-interwine}, $D_\rho=\db_\rho+\db_\rho^*$ and $D_{\rho,\theta}=\db_{\rho,\theta}+\db_{\rho,\theta}^*$. Each $D_{\rho,\theta}:W^1(\Lambda^{p,\bullet}X)\to L^2(\Lambda^{p,\bullet}X)$ is uniformly bounded, thus $D_{\rho,\cdot}$ is bounded.

    Since
    \begin{align*}
        \|R_{\rho,\cdot}w\|^2_{L^2_\theta W^1}=\int_0^{2\pi}\|D_{\rho,\theta}^{-1}w(\theta)\|^2_{W^1}\frac{d\theta}{2\pi}\le C_\rho^2\int_0^{2\pi}\|w(\theta)\|^2_{L^2}\frac{d\theta}{2\pi}=C_\rho^2\|w\|^2_{L^2_\theta L^2},
    \end{align*}
    $R_{\rho,\cdot}$ is a bounded linear operator. Since $R_{\rho,\cdot}$ is pointwise inverse of $D_{\rho,\cdot}$, $R_{\rho,\cdot}$ is the inverse operator of $D_{\rho,\cdot}$.
\end{proof}

By pulling-back through $\mathcal{F}$, we get the bounded inverse of $D_\rho$.
\begin{corollary}\label{cor:inverse-L2-W1-bounded}
    If $\rho\neq0$ and $p\in\{0,2\}$, the bounded linear operator
    \begin{align*}
        D_\rho:=\db_\rho+\db_\rho^*:W^1(\Lambda^{p,\bullet}Y)&\longrightarrow L^2(\Lambda^{p,\bullet}Y)
    \end{align*}
    has the bounded inverse operator 
    \begin{align*}
        D_\rho^{-1}:=\mathcal{F}^{-1}\circ R_{\rho,\cdot}\circ \mathcal{F}:L^2(\Lambda^{p,\bullet}Y)\longrightarrow W^1(\Lambda^{p,\bullet}Y).
    \end{align*}
\end{corollary}
\begin{proof}
    It follows from \Cref{prop:D_rho_cdot-inverse}, \Cref{prop:Fourier-bounded} and \Cref{prop:Fourier-inverse}.
\end{proof}

By the elliptic regularity, we can generalize the estimate to any order and construct the chain homotopy operator.
\begin{proposition}\label{prop:period-inverse}
    Let $\rho\neq 0$ and $p\in\{0,2\}$. For any $k\in\ZZ$, we have a bounded linear isomorphism
    \begin{align*}
        D_\rho:W^{k+1}(\Lambda^{p,\bullet}Y)\xrightarrow{\;\simeq\;} W^k(\Lambda^{p,\bullet}Y)
    \end{align*}
    such that there exists constants $C_{k,\rho}>0$ satisfying
    \begin{align*}
        \|u\|_{W^{k+1}}\le C_{k,\rho}\|D_\rho u\|_{W^k}.
    \end{align*}

    Moreover, there exists a bounded linear operator
    \begin{align*}
        Q_{\rho}:W^k(\Lambda^{p,q}Y)\to W^{k+1}(\Lambda^{p,q-1}Y)
    \end{align*}
    for any $k\in \ZZ$, such that
    \begin{align*}
        \db_\rho Q_\rho+Q_\rho\db_\rho=\mathrm{Id}.
    \end{align*}
    Consequently, for any $k\in\ZZ$, the cohomology of the following complex vanish
    \begin{align*}
        0\to W^k(\Lambda^{p,0}Y)\xrightarrow{\db_\rho}W^{k-1}(\Lambda^{p,1}Y)\xrightarrow{\db_\rho}W^{k-2}(\Lambda^{p,2}Y)\to 0.
    \end{align*}
\end{proposition}
\begin{proof}
    Since $Y$ has bounded geometry as the infinite covering of $X$ and the coefficients of $D_\rho$ are uniformly bounded in any $C^k$ norm, the standard elliptic estimate gives
    \begin{align*}
        \|u\|_{W^{k+1}}\le C_k\left(\|D_\rho u\|_{W^{k}}+\|u\|_{L^2}\right)
    \end{align*}
    for any $k\ge 0$. Let $u=D_\rho^{-1}f$, then \Cref{cor:inverse-L2-W1-bounded} gives
    \begin{align*}
        \|D_\rho^{-1}f\|_{W^{k+1}}\le C_k\left(\|f\|_{W^{k}}+\|D_\rho^{-1}f\|_{L^2}\right)\le C_{k,\rho}\|f\|_{W^k}.
    \end{align*}
    Hence $D_\rho^{-1}:W^k\to W^{k+1}$ is bounded for any $k\ge 0$.

    Let $k=-m<0$. For any $f,g\in L^2$,
    \begin{align*}
        \langle D_\rho^{-1}f,g\rangle_{L^2}=\langle D_\rho^{-1}f,D_\rho D_\rho^{-1}g\rangle_{L^2}=\langle D_\rho D_\rho^{-1}f,D_\rho^{-1} g\rangle_{L^2}=\langle f,D_\rho^{-1}g\rangle_{L^2},
    \end{align*}
    i.e. $D_\rho^{-1}$ is self-adjoint. For any $f\in W^{-m}$ and $\phi\in W^{m-1}$,
    \begin{align*}
        \left|\langle D_\rho^{-1}f,\phi\rangle\right|=\left|\langle f,D_\rho^{-1}\phi\rangle\right|\le C_{m-1,\rho}\|f\|_{W^{-m}}\cdot \|\phi\|_{W^{m-1}},
    \end{align*}
    hence $\|D_\rho^{-1} f\|_{W^{k+1}}\le C_{m-1,\rho}\|f\|_{W^{k}}$.

    Define $Q_\rho:=\db_\rho^*D_\rho^{-2}$ and $\Delta_\rho:=D_\rho^2=\db_\rho\db_\rho^*+\db_\rho^*\db_\rho$. Since $\Delta_\rho:W^{k+2}(\Lambda^{p,q}Y)\to W^k(\Lambda^{p,q}Y)$, $D_\rho^{-2}=\Delta_\rho^{-1}:W^k(\Lambda^{p,q}Y)\to W^{k+2}(\Lambda^{p,q}Y)$ and
    \begin{align*}
        Q_\rho:W^k(\Lambda^{p,q}Y)\longrightarrow W^{k+1}(\Lambda^{p,q-1}Y).
    \end{align*}
    Since both $D_\rho^{-1}$ and $\db_\rho^*$ are bounded, $Q_\rho$ is bounded.

    Since $\db_\rho\Delta_\rho=\Delta_\rho\db_\rho$, $\db_\rho\Delta_\rho^{-1}=\Delta_\rho^{-1}\db_\rho$. Thus
    \begin{align*}
        \db_\rho Q_\rho+Q_\rho\db_\rho=\db_\rho\db_\rho^*\Delta_\rho^{-1}+\db_\rho^*\Delta_\rho^{-1}\db_\rho=(\db_\rho\db_\rho^*+\db_\rho^*\db_\rho)\Delta_\rho^{-1}=\mathrm{Id}.
    \end{align*}
    For any $u\in W^k(\Lambda^{p,q}Y)$ satisfying $\db_\rho u=0$, then
    \begin{align*}
        u=\db_\rho Q_\rho u+Q_\rho\db_\rho u=\db_\rho(Q_\rho u)\in \mathrm{Im}\db_\rho.
    \end{align*}
    Hence the cohomology of the complex vanishes.
\end{proof}

Now we have already proved for the period case, i.e. $\mathcal{L}=\OO_X$ and $(a,b)=(\rho,-\rho)$, the weighted elliptic complex is not only Fredholm, but also acyclic for $p\in\{0,2\}$. As we saw above, this result highly depends on the fact $H^q(X,P_\lambda)=H^q(\mathcal{K}_X\otimes P_\lambda)=0$. This is why we cannot deal with the case $p=1$. Actually, we can prove the case $p=1$ is not Fredholm:
\begin{proposition}\label{prop:not-fredholm}
    For any $\rho\in\RR$, the operator
    \begin{align*}
        D_\rho:W^1(\Lambda^{1,\cdot}Y)\longrightarrow L^2(\Lambda^{1,\cdot}Y)
    \end{align*}
    is NOT Fredholm.
\end{proposition}
\begin{proof}
    Let $\lambda:=e^\rho\in \CC^*$. \Cref{prop:complex-isomorphism} gives an isomorphism
    \begin{align*}
        H^q(\Lambda^{1,\cdot}X,\db_{\rho,0})\simeq H^q(X,\Omega_X^1\otimes P_\lambda).
    \end{align*}
    Since $c_1(P_\lambda)=0$, $\Omega_X^1\otimes P_\lambda$ is a rank $2$ holomorphic bundle with $c_1=c_1(K_X)=-c_1(X)$ and $c_2=c_2(X)$. Then Hirzebruch--Riemann--Roch theorem gives
    \begin{align*}
        \chi(\Omega_X^1\otimes P_\lambda)=\frac{1}{2}(c_1^2-2c_2)+\frac12 c_1\cdot c_1(X)=-c_2(X)=-b_2<0.
    \end{align*}
    Hence
    \begin{align*}
        h^1(\Omega_X^1\otimes P_\lambda)=b_2+h^0+h^2\ge b_2>0.
    \end{align*}
    Thus $H^1(\Lambda^{1,\cdot}X,\db_{\rho,0})\neq 0$.
    By the Hodge theorem, there exists $v\neq 0\in C^\infty(\Lambda^{1,1}X)$ satisfying $\db_{\rho,0}v=\db_{\rho,0}^*v=0$.

    Take $\chi\neq 0\in C^\infty_c\big((0,2)\big)$ and define
    \begin{align*}
        v_R:=\chi\left(\frac{h}{R}\right)\cdot \pi^*v\in C^\infty_c(\Lambda^{1,1}Y),\qquad \supp v_R\subseteq \{R\le h\le 2R\}.
    \end{align*}
    Since $\pi^*v$ is periodic, there exists a constant $C>0$ such that for $R\gg 1$,
    \begin{align*}
        C^{-1}R\le \|v_R\|_{L^2}^2\le CR,\qquad \|v_R\|_{W^1}^2\le CR.
    \end{align*}
    Since $D_\rho v=0$ and $D_\rho=d+\rho\db h\wedge\cdot+\rho(\db h\wedge\cdot)^*$,
    \begin{align*}
        \|D_\rho v_R\|_{L^2}\le 2\left\|\db\chi\left(\frac{h}{R}\right)\right\|_{L^\infty}\cdot\|\pi^*v\|_{L^2(\{R\le h\le 2R\})} \le \frac{C}{R}\cdot C\sqrt R\le C R^{-1/2}.
    \end{align*}
    Let $u_R:=v_R/\|v_R\|_{L^2}$, then we have
    \begin{align*}
        \|u_R\|_{L^2}=1,\quad \|u_R\|_{W^1}\le C,\quad \|D_\rho u_R\|_{L^2}\le CR^{-1}\to 0.
    \end{align*}
    Since $\supp u_R\subseteq \{h\ge R\}$ and $\|u_R\|_{W^1}\le C$, we have $u_R\rightharpoonup 0$ in $W^1$.

    If $D_\rho:W^1(\Lambda^{1,1}Y)\to L^2(\Lambda^{1,\cdot}Y)$ is Fredholm, then $\ker D_\rho$ is finite dimensional. Let $P:W^1\to \ker D_\rho$ be the orthogonal projection. The Fredholm property implies
    \begin{align*}
        D_\rho:(\ker D_\rho)^\perp\longrightarrow \mathrm{Im}D_\rho
    \end{align*}
    is a bounded isomorphism. Then we have
    \begin{align*}
        \|w\|_{W^1}\le C\left(\|D_\rho w\|_{L^2}+\|Pw\|_{W^1}\right).
    \end{align*}
    Let $w=u_R$. Since $u_R\rightharpoonup 0$ in $W^1$ and $P$ is of finite rank, $\|Pu_R\|_{W^1}\to 0$. Since $\|D_\rho u_R\|_{L^2}\to 0$, $\|u_R\|_{W^1}\to 0$. However, it contradicts $\|u_R\|_{W^1}\ge \|u_R\|_{L^2}=1$. So $D_\rho$ is not Fredholm.
\end{proof}
\begin{remark}
    Actually, we can show $\dim \ker D_\rho=\infty$ and $\dim\coker D_\rho=\infty$ in this case by the Fourier--Laplace transform. So pathological phenomenon occurs even in the best case.
\end{remark}

\subsection{General Case}
Now we are back to general case $\mathcal L$ and $a,b\neq 0$. Recall that $(\mathcal L,\tau)$ is asymptotically trivial at infinity: For any
$f\in C^\infty(\{|h|>H_0\},\Lambda^{p,q}Y)$,
\begin{align*}
\bar\partial_L(f\otimes\tau_\pm)=(\bar\partial f+A_L\wedge f)
\otimes\tau_\pm,\qquad |\nabla^j A_L|\leq C_j e^{-\gamma|h|},
\quad \forall j\geq 0.
\end{align*}

Let
\begin{align*}
\bar\partial_L^*:
C^\infty(\Lambda^{p,q}Y\otimes L)
\longrightarrow
C^\infty(\Lambda^{p,q-1}Y\otimes L)
\end{align*}
be the formal adjoint of $\bar\partial_L$
with respect to the $L^2(Y)$ inner product.
In the weighted $L^2$ space
$L^2_{a,b}:=W^0_{a,b}$, the inner product is
\begin{align*}
\langle u_1,u_2\rangle_{0;a,b}
:=
\langle e^{-\phi}u_1,e^{-\phi}u_2\rangle_{L^2}=\langle u_1,e^{-2\phi}u_2\rangle_{L^2}.
\end{align*}
Then for any
$u_1\in C_c^\infty(\Lambda^{p,q}Y\otimes L)$
and
$u_2\in C_c^\infty(\Lambda^{p,q+1}Y\otimes L)$,
\begin{align*}
\langle\bar\partial_Lu_1,u_2\rangle_{0;a,b}
&=
\langle\bar\partial_Lu_1,e^{-2\phi}u_2\rangle_{L^2}=
\langle u_1,\bar\partial_L^*(e^{-2\phi}u_2)
\rangle_{L^2}=
\langle u_1,e^{2\phi}
\bar\partial_L^*(e^{-2\phi}u_2)
\rangle_{0;a,b}.
\end{align*}
Thus the formal adjoint $\bar\partial_L^{*\phi}$
of $\bar\partial_L$ with respect to the weighted
inner product is
\begin{align*}
\bar\partial_L^{*\phi}
=
e^{2\phi}\circ\bar\partial_L^*
\circ e^{-2\phi}.
\end{align*}

Again we turn to the classical Sobolev spaces
by the isometry
\begin{align*}
e^{-\phi}\cdot:
W^k_{a,b}(\Lambda^{p,q}Y\otimes L)
&\xrightarrow{\ \simeq\ }
W^k(\Lambda^{p,q}Y\otimes L),\\
u&\longmapsto w:=e^{-\phi}u.
\end{align*}

Through the isometry, the operators
$\bar\partial_L$ and $\bar\partial_L^{*\phi}$
become
\begin{align*}
\bar\partial_{L,\phi}
&:=
e^{-\phi}\circ\bar\partial_L\circ e^\phi
=\bar\partial_L+\bar\partial\phi\wedge,\\
\bar\partial_{L,\phi}^*
&:=
e^{-\phi}\circ\bar\partial_L^{*\phi}
\circ e^\phi=
e^\phi\circ\bar\partial_L^*\circ e^{-\phi}=
(\bar\partial_{L,\phi})^*.
\end{align*}
Then the Hodge operator
$D_L:=\bar\partial_L+\bar\partial_L^{*\phi}$
on weighted Sobolev spaces turns to the
formal self-adjoint elliptic operator on
classical Sobolev spaces:
\begin{align*}
D_{L,\phi}
&:=
e^{-\phi}\circ D_L\circ e^\phi=
\bar\partial_{L,\phi}
+\bar\partial_{L,\phi}^*:
W^k(\Lambda^{p,\bullet}Y\otimes L)
\longrightarrow
W^{k-1}(\Lambda^{p,\bullet}Y\otimes L).
\end{align*}

Since $\bar\partial_L^2=0$, we have
$\bar\partial_{L,\phi}^2
=(\bar\partial_{L,\phi}^*)^2=0$, and
\begin{align*}
\Delta_{L,\phi}
&:=
D_{L,\phi}^2=
\bar\partial_{L,\phi}
\bar\partial_{L,\phi}^*
+
\bar\partial_{L,\phi}^*
\bar\partial_{L,\phi}:
W^{k+2}(\Lambda^{p,q}Y\otimes L)
\longrightarrow
W^k(\Lambda^{p,q}Y\otimes L).
\end{align*}

We summarize as the following commutative diagram:
\begin{align*}
    \begin{tikzcd}[
    ampersand replacement=\&,
    column sep=2.5em,
    row sep=3em
]
W^k_{a,b}(\Lambda^{p,q}Y\otimes L)
    \arrow[r, "e^{-\phi}\cdot"]
    \arrow[d, "\bar\partial_L"']
\&
W^k(\Lambda^{p,q}Y\otimes L)
    \arrow[d, "\bar\partial_{L,\phi}"]
\\
W^{k-1}_{a,b}(\Lambda^{p,q+1}Y\otimes L)
    \arrow[r, "e^{-\phi}\cdot"']
\&
W^{k-1}(\Lambda^{p,q+1}Y\otimes L)
\end{tikzcd}
\qquad
\begin{tikzcd}[
    ampersand replacement=\&,
    column sep=2em,
    row sep=3em
]
u
    \arrow[r, mapsto]
    \arrow[d, mapsto]
\&
w:=e^{-\phi}u
    \arrow[d, mapsto]
\\
\bar\partial_Lu
    \arrow[r, mapsto]
\&
\bar\partial_{L,\phi}w
\end{tikzcd}
\end{align*}

We will prove for $a,b\neq 0$ and
$p\in\{0,2\}$,
\begin{align*}
D_{L,\phi}:
W^1(\Lambda^{p,\bullet}Y\otimes L)
\longrightarrow
L^2(\Lambda^{p,\bullet}Y\otimes L)
\end{align*}
is Fredholm.

On the positive end $\{h>H_0\}$, we identify
$\Lambda^{p,q}Y\otimes L$ and $\Lambda^{p,q}Y$
using the frame $\tau_+$.
Since $\phi=ah$ and
$\bar\partial_L=\bar\partial+A_L\wedge\cdot$
in this region,
\begin{align*}
\bar\partial_{L,\phi}
&=\bar\partial+A_L\wedge
\cdot+\;a\bar\partial h\wedge\cdot=\bar\partial_a+A_L\wedge\cdot,
\end{align*}
where
$\bar\partial_a:=\bar\partial+a\bar\partial h\wedge\cdot$
is defined in the periodic case.
Since $|\tau_+|_{h_L}\equiv 1$,
\begin{align*}
D_{L,\phi}&=D_a+A_+,\quad \text{where }
D_a:=\bar\partial_a+\bar\partial_a^*,\ A_+:=A_L\wedge\cdot+(A_L\wedge\cdot)^*.
\end{align*}

Similarly, on the negative end $\{h<-H_0\}$,
\begin{align*}
D_{L,\phi}=D_{-b}+A_-.
\end{align*}
$A_\pm$ are zero-order pointwise linear operators,
satisfying
$|\nabla^jA_\pm|\leq C_j e^{-\gamma|h|}$.

We first show the compact supported cutoff of $D_{L,\phi}$ has a parametrix.
\begin{lemma}\label{lem:interior-parametrix}
    Let $\chi_++\chi_0+\chi_-=1$ be partition of unity on $Y$, such that
    \begin{align*}
        \supp(\chi_\pm)&\subseteq \{\pm h>H_0+1\},\qquad \chi_\pm|_{\{\pm h\ge H_0+2\}}\equiv 1.
    \end{align*}
    Let $\widetilde\chi_+,\widetilde\chi_0,\widetilde\chi_-$ be smooth cutoff functions such that
    \begin{align*}
        \supp(\widetilde\chi_\pm)&\subseteq \{\pm h> H_0\},\qquad\quad \widetilde\chi_\pm|_{\supp \chi_\pm}\equiv 1,\\
        \supp(\widetilde\chi_0)&\subseteq\{|h|< H_0+3\},\qquad \widetilde\chi_0|_{\supp\chi_0}\equiv1.
    \end{align*}
    Then there exists a bounded linear operator
    \begin{align*}
        P_0:L^2(Y, \Lambda^{p,\bullet}Y \otimes L) \longrightarrow W^1(Y, \Lambda^{p,\bullet}Y \otimes L),
    \end{align*}
    such that
    \begin{align*}
        D_{L,\phi}(\widetilde\chi_0 P_0\chi_0)-\chi_0&=K_{0,R}:L^2(\Lambda^{p,\bullet}Y\otimes L)\longrightarrow L^2(\Lambda^{p,\bullet}Y\otimes L),\\
        (\widetilde\chi_0P_0\chi_0)D_{L,\phi}-\chi_0&=K_{0,L}:W^1(\Lambda^{p,\bullet}Y\otimes L)\longrightarrow W^1(\Lambda^{p,\bullet}Y\otimes L)
    \end{align*}
    are both compact operators.
\end{lemma}
\begin{proof}
 This can be proved by pseudodifferential operator theory (see \cite[Theorem 18.1.24 and 18.1.13]{Hormander}). Here we give an alternative proof which only needs Hodge theory on compact manifolds.

Take an integer $N>H_0+3$, let
\begin{align*}
W_N:=h^{-1}([-N,N])\subseteq Y.
\end{align*}
Then for
$U_0:=h^{-1}(-(H_0+3),H_0+3)$,
we have
$\supp\widetilde\chi_0\subseteq U_0\subseteq W_N$.
By taking smooth cutoff functions, we define a
smooth $(0,1)$-differential operator
\begin{align*}
\widehat{\bar\partial}_L:
C^\infty(W_N,\Lambda^{p,q}Y\otimes L)
\longrightarrow
C^\infty(W_N,\Lambda^{p,q+1}Y\otimes L)
\end{align*}
such that
$\widehat{\bar\partial}_L=\bar\partial_{L,\phi}$
on $U_0$ and
$\widehat{\bar\partial}_L=\bar\partial$
near $\partial W_N$, where we identify
$\Lambda^{p,q}Y\otimes L$ and $\Lambda^{p,q}Y$
on $W_N\setminus U_0$.

Since two boundary components of
$(L|_{W_N},h_L|_{W_N},\widehat{\bar\partial}_L)$
are identified by $T^{2N}$, we can glue
the boundaries to get the followings on the
closed manifold $X_N=Y/\langle T^{2N}\rangle$:
\begin{itemize}
    \item A smooth Hermitian line bundle
    $L_N\to X_N$.

    \item A smooth $(0,1)$-differential operator
    \begin{align*}
    \db_{X_N}:
    C^\infty(X_N,\Lambda^{p,q}X_N\otimes L_N)
    \longrightarrow
    C^\infty(X_N,\Lambda^{p,q+1}X_N\otimes L_N),
    \end{align*}
    and its formal adjoint
    $\db_{X_N}^*$
    with respect to the inner product
    $L^2(X_N,\Lambda^{p,\bullet}X_N\otimes L_N)$.

    \item A formally self-adjoint elliptic operator
    \begin{align*}
    D_{X_N}:=\db_{X_N}+\db_{X_N}^*,\quad  \Delta_{X_N}:= D_{X_N}^2:W^{k+2}(\Lambda^{p,\bullet}X_N\otimes L_N)\to W^k(\Lambda^{p,\bullet}X_N\otimes L_N).
    \end{align*}
\end{itemize}

Let $p_N:Y\to X_N$ be the covering map.
Since $\widehat{\bar\partial}_L=\bar\partial_{L,\phi}$
on $U_0$, and
$p_N|_{U_0}:U_0\xrightarrow{\sim}p_N(U_0)$
is biholomorphic, we have
\begin{align*}
 D_{X_N}|_{U_0}
\cong D_{L,\phi}|_{U_0}.
\end{align*}

The elliptic theory on the closed manifold $X_N$ gives:
\begin{itemize}
    \item $\mathcal H_{X_N}:=\ker D_{X_N}=\ker\Delta_{X_N}\subseteq C^\infty(\Lambda^{p,\bullet}X_N\otimes L_N)$ is finite-dimensional.
    The $L^2$-orthogonal projection
    \begin{align*}
    H_{X_N}:
    W^k(\Lambda^{p,\bullet}X_N\otimes L_N)
    \longrightarrow
    \mathcal H_{X_N}
    \end{align*}
    is of finite rank.

    \item
    There exists a Green operator
    $G_{X_N}:W^k\to W^{k+2}$ such that
    \begin{align*}
    \Delta_{X_N}G_{X_N}
    =
    G_{X_N}\Delta_{X_N}
    =
    I-H_{X_N}.
    \end{align*}

    \item
    The bounded linear operator
    \begin{align*}
    Q_{X_N}
    &:=
    D_{X_N}G_{X_N}
    =
    G_{X_N}D_{X_N}: W^k\longrightarrow W^{k+1}
    \end{align*}
    satisfies
    \begin{align*}
    D_{X_N}Q_{X_N}=Q_{X_N}D_{X_N}=I-H_{X_N}.
    \end{align*}
\end{itemize}

Take a cutoff function
$\eta_0\in C_c^\infty(U_0)$
such that
$\eta_0|_{\operatorname{supp}(\widetilde\chi_0)}
\equiv 1$.
Define
\begin{align*}
P_0
:=
\eta_0 Q_{X_N}\eta_0:
W^k(\Lambda^{p,\bullet}Y\otimes L)
\longrightarrow
W^{k+1}(\Lambda^{p,\bullet}Y\otimes L).
\end{align*}

Since $\widetilde\chi_0|_{\supp\chi_0}\equiv1$, $\widetilde\chi_0\chi_0=\chi_0$. Thus
\begin{align*}
    D_{L,\phi}(\widetilde\chi_0 P_0\chi_0)=D_{L,\phi}(\widetilde\chi_0 Q_{X_N}\chi_0)=[D_{L,\phi},\widetilde\chi_0]Q_{X_N}\chi_0+\widetilde\chi_0(I-H_{X_N})\chi_0=:\chi_0+K_{0,R},
\end{align*}
where $[D,\widetilde\chi_0]:=D\circ \widetilde\chi_0-\widetilde\chi_0\circ D$ is the commutator, and
\begin{align*}
    K_{0,R}:=[D_{L,\phi},\widetilde\chi_0]Q_{X_N}\chi_0-\widetilde\chi_0H_{X_N}\chi_0.
\end{align*}
The zero-order operator $[D_{L,\phi},\widetilde\chi_0]:W^1(X_N)\to W^1_c(\supp\widetilde\chi_0)$ is bounded. Since $Q_{X_N}\cdot \chi_0:L^2(Y)\xrightarrow{\chi_0} L^2(X_N)\xrightarrow{Q} W^1(X_N)$ is bounded, and $W^1_c(\supp \widetilde\chi_0)\hookrightarrow L^2(Y)$ is a compact embedding by Rellich theorem, the operator $[D_{L,\phi},\widetilde\chi_0]Q_{X_N}\chi_0$ is compact. $\widetilde\chi_0H_{X_N}\chi_0$ is of finite rank, also compact. Hence $K_{0,R}:L^2(Y)\to L^2(Y)$ is compact.

Similarly,
\begin{align*}
    (\widetilde\chi_0P_0\chi_0)D_{L,\phi}=\widetilde\chi_0 Q_{X_N}\chi_0 D_{X_N}=\widetilde\chi_0(I-H_{X_N})\chi_0-\widetilde\chi_0Q_{X_N}[D_{X_N},\chi_0]=:\chi_0+K_{0,L},
\end{align*}
where
\begin{align*}
    K_{0,L}=-\widetilde\chi_0H_{X_N}\chi_0-\widetilde\chi_0Q_{X_N}[D_{X_N},\chi_0].
\end{align*}
Since $[D_{X_N},\chi_0]:W^1(Y)\to W^1_c(\supp\chi_0)$ is bounded, $W^1_c(\supp\chi_0)\hookrightarrow L^2(X_N)$ is a compact embedding, $\widetilde\chi_0Q_{X_N}:L^2(X_N)\xrightarrow{Q} W^1(X_N)\xrightarrow{\widetilde\chi_0} W^1(Y)$ is bounded and $\widetilde\chi_0 H_{X_N}\chi_0$ is of finite rank, we also have $K_{0,L}$ is compact.
\end{proof}

Since we already know both $D_a$ and $D_{-b}$
are invertible, we can patch them together
to get a global parametrix.

\begin{proposition}\label{prop:D-Fredholm}
Let $a,b\neq 0$ and $p\in\{0,2\}$.
Then there exists a bounded linear operator
\begin{align*}
R:
L^2(\Lambda^{p,\bullet}Y\otimes L)
\longrightarrow
W^1(\Lambda^{p,\bullet}Y\otimes L)
\end{align*}
such that both of the following operators
\begin{align*}
D_{L,\phi}\circ R-I:
L^2(\Lambda^{p,\bullet}Y\otimes L)
&\longrightarrow
L^2(\Lambda^{p,\bullet}Y\otimes L),\\
R\circ D_{L,\phi}-I:
W^1(\Lambda^{p,\bullet}Y\otimes L)
&\longrightarrow
W^1(\Lambda^{p,\bullet}Y\otimes L)
\end{align*}
are compact operators.

Consequently, $D_{L,\phi}:W^1(\Lambda^{p,\bullet}Y\otimes L)\longrightarrow L^2(\Lambda^{p,\bullet}Y\otimes L)$ is Fredholm.
\end{proposition}
\begin{proof}
    Since $a,b\neq 0$ and $p\in\{0,2\}$, by \Cref{prop:period-inverse}, there exist bounded inverse operators
    \begin{align*}
        D_a^{-1},D_{-b}^{-1}:L^2(\Lambda^{p,\bullet}Y)\longrightarrow W^1(\Lambda^{p,\bullet}Y).
    \end{align*}
    We regard them as operators on $(\Lambda^{p,\bullet}Y\otimes L)|_{|h|>H_0}$ by frames $\tau_\pm$. Let $\widetilde\chi_\bullet,\chi_\bullet\in C^\infty(Y)$ and
    \begin{align*}
        P_0:L^2(\Lambda^{p,\bullet}Y\otimes L)\longrightarrow W^1(\Lambda^{p,\bullet}Y\otimes L)
    \end{align*}
     be those defined in \Cref{lem:interior-parametrix}, then 
     \begin{align*}
         D_{L,\phi}(\widetilde\chi_0 P_0\chi_0)=\chi_0+K_{0,R},\qquad (\widetilde\chi_0P_0\chi_0)D_{L,\phi}=\chi_0+K_{0,L},
     \end{align*}
     where $K_{0,R}:L^2\to L^2$ and $K_{0,L}:W^1\to W^1$ are both compact.

Define
\begin{align*}
R
&:=
\widetilde\chi_+D_a^{-1}\chi_+
+\widetilde\chi_0P_0\chi_0
+\widetilde\chi_-D_{-b}^{-1}\chi_-:
L^2(\Lambda^{p,\bullet}Y\otimes L)
\longrightarrow
W^1(\Lambda^{p,\bullet}Y\otimes L).
\end{align*}
The first term
\begin{align*}
D_{L,\phi}(\widetilde\chi_+D_a^{-1}\chi_+)
&=
[D_{L,\phi},\widetilde\chi_+]
D_a^{-1}\chi_+
+\widetilde\chi_+(D_a+A_+)D_a^{-1}\chi_+=:\chi_++K_{+,1}+K_{+,2},
\end{align*}
where
\begin{align*}
K_{+,1}:=
[D_{L,\phi},\widetilde\chi_+]
D_a^{-1}\chi_+,\qquad K_{+,2}:=
\widetilde\chi_+A_+D_a^{-1}\chi_+.
\end{align*}

Since $D_{L,\phi}$ is a first-order linear differential
operator, $[D_{L,\phi},\widetilde\chi_+]$ is a
zero-order operator only depending on
$d\widetilde\chi_+$.
Since $\widetilde\chi_+|_{\{h\leq H_0\}}\equiv 0$ and $\widetilde\chi_+|_{\{h\geq H_0+2\}}\equiv 1$, we have
\begin{align*}
\operatorname{supp}
([D_{L,\phi},\widetilde\chi_+])
\subseteq
C_+:=h^{-1}([H_0,H_0+2]).
\end{align*}
Thus $K_{+,1}$ decomposes as
\begin{align*}
L^2(Y)
&\xrightarrow{\ D_a^{-1}\chi_+\ }
W^1(Y)
\xrightarrow{\ [D_{L,\phi},\widetilde\chi_+]\ }
W_c^1(C_+)
\xrightarrow{\ \text{compact}\ }
L^2(Y),
\end{align*}
hence $K_{+,1}$ is compact.

For any $R>H_0+3$, take a smooth cutoff function
$\eta_R\in C^\infty(Y)$ such that
\begin{align*}
\eta_R|_{\{h\leq R\}}&\equiv 1,\qquad\eta_R|_{\{h\geq R+1\}}\equiv 0.
\end{align*}
Then
\begin{align*}
\widetilde\chi_+A_+
=
\eta_R\cdot\widetilde\chi_+A_+
+(1-\eta_R)\widetilde\chi_+A_+.
\end{align*}

Since $\supp(\eta_R\cdot\widetilde\chi_+A_+)
\subseteq h^{-1}([H_0,R+1])$, the operator
\begin{align*}
W^1(Y)
\xrightarrow{\ \eta_R\widetilde\chi_+A_+\ }
W_c^1(h^{-1}([H_0,R+1]))
\xrightarrow{\ \text{compact}\ }
L^2(Y)
\end{align*}
is compact.
\begin{align*}
\|(1-\eta_R)\widetilde\chi_+A_+w\|_{L^2(Y)}
&\leq
\sup_{h\geq R}|A_+|\cdot\|w\|_{L^2(Y)}\leq
C_0e^{-\delta R}\|w\|_{W^1(Y)},
\end{align*}
hence
\begin{align*}
\eta_R\widetilde\chi_+A_+
\longrightarrow
\widetilde\chi_+A_+
\quad\text{in }
\mathcal L(W^1(Y),L^2(Y)),\qquad \text{as } R\to+\infty.
\end{align*}
Then $\widetilde\chi_+A_+$ is the limit of
compact operators, thus is also compact.
Since $D_a^{-1}\chi_+:L^2(Y)\to W^1(Y)$ is bounded,
$K_{+,2}:L^2(Y)\to L^2(Y)$ is compact.

By the same computation to $D_{L,\phi}(\widetilde\chi_-D_{-b}^{-1}\chi_-)$ and \Cref{lem:interior-parametrix}, we have
\begin{align*}
    D_{L,\phi}R=I+K_{R}:L^2(\Lambda^{p,\bullet}Y\otimes L)\longrightarrow L^2(\Lambda^{p,\bullet}Y\otimes L),
\end{align*}
where $K_R=K_{+,1}+K_{+,2}+K_{0,R}+K_{-,1}+K_{-,2}$ is compact. Similarly, we have
\begin{align*}
    RD_{L,\phi}=I+K_L:W^1(\Lambda^{p,\bullet}Y\otimes L)\longrightarrow W^1(\Lambda^{p,\bullet}Y\otimes L),
\end{align*}
where $K_L$ is also compact.

Finally, the Fredholm property follows from \Cref{prop:Atkinson}.
\end{proof}

Next we construct Hodge theory on the weighted complex. We first need to show $D_{L,\phi}$ is self-adjoint as a densely defined unbounded operator.
\begin{lemma}\label{lem:self-adjoint}
    The densely defined unbounded operator
    \begin{align*}
        D_{L,\phi}:W^1(\Lambda^{p,\bullet}Y\otimes L)\subseteq L^2(\Lambda^{p,\bullet}Y\otimes L)\longrightarrow L^2(\Lambda^{p,\bullet}Y\otimes L)
    \end{align*}
    is self-adjoint, i.e. $D_{L,\phi}=D_{L,\phi}^\dagger$, where
    \begin{align*}
        \mathrm{Dom}(D^\dagger)&:=\{v\in L^2:\exists w\in L^2 \text{ such that }\langle Du,v\rangle_{L^2}=\langle u,w\rangle_{L^2}, \forall u\in \mathrm{Dom}(D)\},\\
        D^\dagger&:\mathrm{Dom}(D^\dagger)\subseteq L^2\longrightarrow L^2,\qquad D^\dagger v:=w.
    \end{align*}
\end{lemma}
\begin{proof}
    Since $D_{L,\phi}=\db_{L,\phi}+\db_{L,\phi}^*$ is formally self-adjoint, i.e. $\langle Du,v\rangle_{L^2}=\langle u,Dv\rangle_{L^2}$ for any $u,v\in C^\infty_c$, and $C^\infty_c$ is dense in $W^1$, we have
    \begin{align*}
        \langle Du,v\rangle_{L^2}=\langle u,Dv\rangle_{L^2},\qquad u,v\in W^1,
    \end{align*}
    i.e. $D\subseteq D^\dagger$. It suffices to show $\mathrm{Dom}(D^\dagger)=\mathrm{Dom}(D)=W^1$.

    Let $u\in\mathrm{Dom}(D^\dagger)$ and $f:=D^\dagger u\in L^2$. The definition of $D^\dagger$ implies $Du=f$ in the distribution sense. The local elliptic estimate gives $u\in W^1_{\mathrm{loc}}$. Take a cutoff function $\chi\in C^\infty_c(\RR)$ satisfying $\chi|_{[-1,1]}\equiv 1$. Let $\chi_R:=\chi(h/R)\in C^\infty_c(Y)$. Thus $\chi_R\cdot u\in W^1$ has compact support. Since $Y$ has bounded geometry and the coefficients of $D$ are bounded, the elliptic estimate gives
    \begin{align*}
        \|\chi_Ru\|_{W^1}&\le C\left(\|D(\chi_Ru)\|_{L^2}+\|\chi_Ru\|_{L^2}\right)\\
        & \le C\left(\|\chi_R f\|_{L^2}+\|[D,\chi_R]u\|_{L^2}+\|u\|_{L^2}\right),
    \end{align*}
    where $|[D,\chi_R]|\le C\|d\chi_R\|_{L^\infty}\le C R^{-1}$. Hence for any $R\ge 1$,
    \begin{align*}
        \|\chi_Ru\|_{W^1}&\le C\left(\|f\|_{L^2}+\|u\|_{L^2}\right).
    \end{align*}
    $R\to \infty$ gives $u\in W^1$. Hence $\mathrm{Dom}(D^\dagger)=W^1=\mathrm{Dom}(D)$.
\end{proof}

\begin{proposition}\label{prop:H-finitedim-B}
    Let $a,b\neq 0$ and $p\in\{0,2\}$. Let
    \begin{align*}
        \mathcal{H}:=\ker D_{L,\phi}\subseteq L^2(\Lambda^{p,\bullet}Y\otimes Y).
    \end{align*}
    Then $\mathcal{H}$ is a finite dimensional vector space, and gives an orthogonal decomposition
    \begin{align*}
        L^2(\Lambda^{p,\bullet}Y\otimes L)=\mathcal{H}\oplus \im D_{L,\phi}.
    \end{align*}
    Let $P:L^2\to\mathcal H$ be the orthogonal
projection. Then there exists a bounded operator
\begin{align*}
B:L^2(\Lambda^{p,\bullet}Y\otimes L)
\longrightarrow
W^1(\Lambda^{p,\bullet}Y\otimes L)
\end{align*}
such that
\begin{align*}
D_{L,\phi}B&=I-P,\quad BD_{L,\phi}=I-P,\quad PB=BP=0.
\end{align*}
Moreover, we have $B^*=B$ as a bounded
operator $L^2\to L^2$.
\end{proposition}

\begin{proof}
Let $D:=D_{L,\phi}$.
By \Cref{prop:D-Fredholm}, $\mathcal H=\ker D$
is finite-dimensional, and $\operatorname{Im}D$
is closed. By \Cref{lem:self-adjoint},
\begin{align*}
(\operatorname{Im}D)^\perp=\ker D^\dagger=\ker D=\mathcal H.
\end{align*}
Hence we have the orthogonal decomposition
\begin{align*}
L^2=\operatorname{Im}D
\oplus(\operatorname{Im}D)^\perp=\operatorname{Im}D\oplus\mathcal H.
\end{align*}

The restriction
\begin{align*}
D|_{\mathcal{H}^\perp}:
W^1\cap\mathcal H^{\perp_{L^2}}
\longrightarrow
\mathcal H^{\perp_{L^2}}=\im D
\end{align*}
is a bounded bijection, then we can define $B:L^2\to W^1$ such that
\begin{align*}
B|_{\mathcal H}&=0,\qquad B|_{\mathcal H^\perp}=
\left(D|_{ H^\perp}\right)^{-1}.
\end{align*}
Thus it is easy to check
\begin{align*}
DB&=I-P:L^2\longrightarrow L^2,\qquad BD=I-P:W^1\longrightarrow W^1.
\end{align*}
Note that the latter projection $P$ is also the $L^2$ projection restricted on $W^1$,
rather than the $W^1$ projection.
It's also easy to check $PB=BP=0$ by definition.

If we regard $B$ as
$L^2\to W^1\hookrightarrow L^2$,
$B$ is a bounded operator.
For any $f,g\in L^2$, since $D$ is symmetric
in $W^1$, and
$\operatorname{Im}B=W^1\cap\mathcal H^{\perp_{L^2}}$,
\begin{align*}
\langle Bf,g\rangle_{L^2}=\langle Bf,DBg+Pg\rangle_{L^2}=\langle DBf,Bg\rangle_{L^2}=\langle f-Pf,Bg\rangle_{L^2}=
\langle f,Bg\rangle_{L^2}.
\end{align*}
Hence $B^*=B$ is self-adjoint.
\end{proof}

By the elliptic regularity, we generalize the results to any order $k\in\ZZ$.
\begin{proposition}
In the setting of \Cref{prop:H-finitedim-B}, the followings hold:
\begin{enumerate}
    \item The space of harmonic forms satisfies
    \begin{align*}
    \mathcal H
    \subseteq
    \bigcap_{k\in\mathbb Z}
    W^k(\Lambda^{p,\bullet}Y\otimes L),
    \end{align*}
    and $P:W^k\longrightarrow W^\ell$ is bounded for any
    $k,\ell\in\mathbb Z$.

    \item For any $k\in\mathbb Z$, $B$ has a unique
    bounded extension
    \begin{align*}
    B:
    W^k(\Lambda^{p,\bullet}Y\otimes L)
    \longrightarrow
    W^{k+1}(\Lambda^{p,\bullet}Y\otimes L),
    \end{align*}
    such that
    \begin{align*}
    DB=I-P:W^k\longrightarrow W^k,\qquad BD=I-P:W^{k+1}\longrightarrow W^{k+1}.
    \end{align*}
    \item For any $k\in\mathbb Z$,
    $D:W^{k+1}\longrightarrow W^k$ is Fredholm
    and $\ker D=\mathcal H$.
\end{enumerate}
\end{proposition}

\begin{proof}
For any $u\in\mathcal H$, $Du=0$.
By the bounded geometry of $Y$ and uniform bounded
coefficients of $D$, elliptic estimate gives
$u\in W^k$ for any $k\geq 0$.
Since $L^2\subseteq W^{-m}$, we have $\mathcal H
\subseteq \bigcap_{k\in\mathbb Z}W^k$.

Let $e_1,\ldots,e_N$ be the $L^2$-orthonormal
basis of $\mathcal H$. Then
\begin{align*}
Pf=\sum_{j=1}^N\langle f,e_j\rangle_{L^2}\cdot e_j,
\qquad \forall f\in L^2.
\end{align*}
Since $e_j\in\bigcap_{k\in\mathbb Z}W^k$, $P$ can be extended to $f\in W^k$ for any $k\in\mathbb Z$ satisfying 
\begin{align*}
\|Pf\|_{W^\ell}
&\leq
\sum_{j=1}^N\|e_j\|_{W^\ell}\|f\|_{W^k}\|e_j\|_{W^{-k}}=\left(\sum_{j=1}^N\|e_j\|_{W^\ell}\cdot\|e_j\|_{W^{-k}}\right)\|f\|_{W^k}.
\end{align*}
Hence $P:W^k\to W^\ell$ is bounded
for any $k,\ell\in\mathbb Z$.
Thus we prove (i).

Let $k\geq 0$, and $f\in W^k$. The global elliptic estimate gives
\begin{align*}
\|u\|_{W^{k+1}}
\leq
C_k\left(
\|Du\|_{W^k}+\|u\|_{L^2}
\right),\qquad \forall u\in W^1,\; Du\in W^m.
\end{align*}
Since $B:L^2\to W^1$ is bounded,
$u:=Bf\in W^1$. Since $Du=DBf=(I-P)f\in W^k$,
\begin{align*}
\|Bf\|_{W^{k+1}}
&\leq
C_k\left(\|(I-P)f\|_{W^k}+\|Bf\|_{L^2}\right)\leq C_k\|f\|_{W^k}.
\end{align*}
Thus $B:W^k\to W^{k+1}$ is bounded
for any $k\geq 0$.

Let $k=-m<0$. For any $f\in L^2\subseteq W^{-m}$ and $\varphi\in W^{m-1}$, since $B:L^2\to L^2$ is self-adjoint,
\begin{align*}
|\langle Bf,\varphi\rangle_{L^2}|
&=|\langle f,B\varphi\rangle_{L^2}|\leq \|f\|_{W^{-m}}\|B\varphi\|_{W^m}\leq C_m\|f\|_{W^{-m}}\|\varphi\|_{W^{m-1}}.
\end{align*}
Since $L^2$ is dense in $W^{-m}$, $B$ extends to a bounded operator $W^{-m}\to W^{-m+1}$ satisfying
\begin{align*}
\langle Bf,\varphi\rangle
=\langle f,B\varphi\rangle_{L^2},\qquad\forall f\in W^{-m},\ \varphi\in W^{m-1}.
\end{align*}
Thus $B:W^k\to W^{k+1}$ is bounded for any $k\in\mathbb Z$.

Since $C_c^\infty$ is dense in $W^k$ and $BDf=DBf=(I-P)f$ for any $f\in C_c^\infty$, we have
\begin{align*}
DB&=I-P:W^k\longrightarrow W^k,\qquad BD=I-P:W^{k+1}\longrightarrow W^{k+1}.
\end{align*}
Hence we get (ii).

For (iii), let $u\in W^{k+1}$ and $Du=0$, then
\begin{align*}
u=(BD+P)u=Pu\in\mathcal H.
\end{align*}
Thus $\ker(D:W^{k+1}\to W^k)=\mathcal H$ for any $k\in\mathbb Z$.

For $\phi\in C_c^\infty$,
\begin{align*}
PD\phi=\sum_{j=1}^N
\langle D\phi,e_j\rangle_{L^2}\,e_j=\sum_{j=1}^N\langle\phi,De_j\rangle_{L^2}\,e_j=0.
\end{align*}
Since $PD:W^k\to W^{k-1}\to W^\ell$ is bounded, $PD\equiv 0$. Hence
\begin{align*}
\operatorname{Im}(D:W^{k+1}\to W^k)
\subseteq
\ker(P:W^k\to\mathcal H).
\end{align*}

For any $f\in W^k$ with $Pf=0$,
\begin{align*}
f=(DB+P)f=D(Bf)
\in\operatorname{Im}(D:W^{k+1}\to W^k).
\end{align*}
Thus
\begin{align*}
\operatorname{Im}(D:W^{k+1}\to W^k)
=
\ker(P:W^k\to\mathcal H)
\end{align*}
is closed, and
\begin{align*}
W^k/\operatorname{Im}D=W^k/\ker P\simeq\operatorname{Im}P=\mathcal H.
\end{align*}

Hence
\begin{align*}
\ker D\simeq W^k/\operatorname{Im}D
\simeq\mathcal H,\qquad \im D\simeq \ker P.
\end{align*}
$D:W^{k+1}\to W^k$ is Fredholm
for any $k\in\mathbb Z$.
\end{proof}

Now we are ready to show the Hodge theory on the weighted complex. The arguments are almost same as the compact case.
\begin{proposition}\label{prop:weighted-cohomology}
In the setting of \Cref{prop:H-finitedim-B}, there exists a
chain homotopy operator
\begin{align*}
Q:
W^k(\Lambda^{p,q}Y\otimes L)
\longrightarrow
W^{k+1}(\Lambda^{p,q-1}Y\otimes L),
\end{align*}
which is bounded for any $k\in\mathbb Z$,
satisfying
\begin{align*}
\bar\partial_{L,\phi}Q
+Q\bar\partial_{L,\phi}
=I-P:W^k\longrightarrow W^k.
\end{align*}

Consequently, for any $q\in\{0,1,2\}$ and
$k\in\mathbb Z$, there exists a natural isomorphism
\begin{align*}
H^q\bigl(
W^{k-\bullet}(\Lambda^{p,\bullet}Y\otimes L),
\bar\partial_{L,\phi}
\bigr)
\cong
\mathcal H^q
:=
\mathcal H\cap L^2(\Lambda^{p,q}Y\otimes L).
\end{align*}
In particular, the cohomology is finite-dimensional
and independent of $k$.
\end{proposition}

\begin{proof}
For $u\in C_c^\infty$, since $\bar\partial_{L,\phi}^2=(\bar\partial_{L,\phi}^*)^2=0$ and $D$ is self-adjoint,
\begin{align*}
\|Du\|_{L^2}^2
=\|\bar\partial_{L,\phi}u\|_{L^2}^2+\|\bar\partial_{L,\phi}^*u\|_{L^2}^2=\langle u,\Delta_{L,\phi} u\rangle_{L^2},
\end{align*}
where $\Delta_{L,\phi}:=D^2_{L,\phi}$.
Since $C_c^\infty$ is dense in $W^1$, 
\begin{align*}
\mathcal H
=\ker\bar\partial_{L,\phi}
\cap\ker\bar\partial_{L,\phi}^*=\ker \Delta_{L,\phi}.
\end{align*}

For $u\in\mathcal H$, write
$u=u_0+u_1+u_2$, where
$u_q\in L^2(\Lambda^{p,q}Y\otimes L)$.
Then $\bar\partial_{L,\phi}u=0$ implies
$\bar\partial_{L,\phi}u_q=0$.
Hence $u_q\in \mathcal{H}^q$ and $\mathcal H=\bigoplus_{q=0}^2\mathcal H^q$.

For $u\in C_c^\infty$,
\begin{align*}
\langle \bar\partial_{L,\phi}u,e_j\rangle_{L^2}
&=
\langle u,\bar\partial_{L,\phi}^*e_j\rangle_{L^2}
=0.
\end{align*}
Hence $P\circ\bar\partial_{L,\phi}=0$.
Since $\bar\partial_{L,\phi}\mathcal H=0$,
$\bar\partial_{L,\phi}\circ P=0$.
Similarly,
\begin{align*}
P\circ\bar\partial_{L,\phi}=\bar\partial_{L,\phi}\circ P=P\circ\bar\partial_{L,\phi}^*=\bar\partial_{L,\phi}^*\circ P=0.
\end{align*}

Define the Green operator $G:=B^2:W^k\to W^{k+2}$.
Then
\begin{align*}
\Delta G
&=D^2B^2
=D(I-P)B
=DB=I-P,\\
G\Delta
&=B^2D^2
=B(I-P)D
=BD=I-P.
\end{align*}
$BP=PB=0$ gives $GP=PG=0$.

Let
\begin{align*}
\Pi_q:
\Lambda^{p,\bullet}Y\otimes L
\longrightarrow
\Lambda^{p,q}Y\otimes L
\end{align*}
be the projection.
Since
$\Delta=\bar\partial_{L,\phi}\bar\partial_{L,\phi}^*
+\bar\partial_{L,\phi}^*\bar\partial_{L,\phi}$
preserves the bidegree and $\mathcal H=\bigoplus_{q=0}^2\mathcal H^q$ is graded,
\begin{align*}
    \Delta\Pi_q=\Pi_q\Delta,\qquad P\Pi_q=\Pi_qP.
\end{align*}

For any $f\in C_c^\infty$, let
$w:=\Pi_qGf-G\Pi_qf$.
Then
\begin{align*}
\Delta w
&=\Pi_q(I-P)f-(I-P)\Pi_qf=0.
\end{align*}
Thus $w\in\mathcal H$. Since
\begin{align*}
Pw
&=\Pi_q(PG)f-(PG)\Pi_qf=0,
\end{align*}
we have $w=0$, i.e.,
$\Pi_qGf=G\Pi_qf$.
Thus $G$ also preserves the degree.

By similar arguments, we can also show
$\bar\partial_{L,\phi}G=G\bar\partial_{L,\phi}$
as follows. By definition,
$\bar\partial_{L,\phi}\Delta
=\Delta\bar\partial_{L,\phi}$.
For $f\in C_c^\infty$, let $w:=\bar\partial_{L,\phi}Gf-G\bar\partial_{L,\phi}f$. Then
\begin{align*}
\Delta w
&=\bar\partial_{L,\phi}(I-P)f
-(I-P)\bar\partial_{L,\phi}f=0.
\end{align*}
Hence $w\in\mathcal H$. We also have
\begin{align*}
Pw
&=(P\bar\partial_{L,\phi})Gf
-(PG)\bar\partial_{L,\phi}f=0.
\end{align*}
Hence $w=0$, i.e.,
$\bar\partial_{L,\phi}Gf
=G\bar\partial_{L,\phi}f$.
Similarly,
$\bar\partial_{L,\phi}^*G
=G\bar\partial_{L,\phi}^*$.

Now we can define
\begin{align*}
Q:=\bar\partial_{L,\phi}^*G:
W^k(\Lambda^{p,q}Y\otimes L)
\longrightarrow
W^{k+1}(\Lambda^{p,q-1}Y\otimes L).
\end{align*}
Then
\begin{align*}
\bar\partial_{L,\phi}Q
+Q\bar\partial_{L,\phi}=\bar\partial_{L,\phi}
\bar\partial_{L,\phi}^*G
+\bar\partial_{L,\phi}^*
G\bar\partial_{L,\phi}=\Delta G=I-P.
\end{align*}

Finally, define the map
\begin{align*}
\Phi:\mathcal H^q
&\longrightarrow
H^q\bigl(
W^{k-\bullet}(\Lambda^{p,\bullet}Y\otimes L),
\bar\partial_{L,\phi}
\bigr),\\
h&\longmapsto[h].
\end{align*}
$h\in\mathcal H^q$ implies
$h\in W^k(\Lambda^{p,q}Y\otimes L)$
and $\bar\partial_{L,\phi}h=0$.
Thus the map is well-defined.

For any
$u\in W^{k-q}(\Lambda^{p,q}Y\otimes L)$
with $\bar\partial_{L,\phi}u=0$,
\begin{align*}
u=Pu+\bar\partial_{L,\phi}Qu
+Q\bar\partial_{L,\phi}u=Pu+\bar\partial_{L,\phi}(Qu),
\end{align*}
where $Pu\in\mathcal H^q$. Thus
\begin{align*}
[u]=[Pu]=\Phi(Pu).
\end{align*}
$\Phi$ is surjective.

If $h\in \mathcal{H}^q$ and $h=\db_{L,\phi}v$ for some $v\in W^{k-q+1}(\Lambda^{p,q-1}Y\otimes L)$, then
\begin{align*}
    h=Ph=P\db_{L,\phi}v=0.
\end{align*}
$\Phi$ is injective. Therefore $\Psi$ is an isomorphism.
\end{proof}

Finally, we can conclude results on the original weighted Sobolev spaces through the isometry $e^{\phi}\cdot :W^k(\Lambda^{p,q}Y\otimes L)\longrightarrow W^k_{a,b}(\Lambda^{p,q}Y\otimes L)$.
\begin{theorem}\label{thm:weighted-cohomology}
    Let $a,b\neq0$, $p\in\{0,2\}$ and $(\mathcal{L},\tau)$ be an asymptotically trivial line bundle on $Y$. Then for any $k\in\ZZ$, the weighted Sobolev complex
    \begin{align*}
        0\to W^k_{a,b}(\Lambda^{p,0}Y\otimes L)
\xrightarrow{\bar\partial_L}W^{k-1}_{a,b}(\Lambda^{p,1}Y\otimes L)\xrightarrow{\bar\partial_L}W^{k-2}_{a,b}(\Lambda^{p,2}Y\otimes L)\to 0
    \end{align*}
    has finite dimensional cohomology
    \begin{align*}
        H^{p,q}_{a,b}(Y,\mathcal{L})\simeq \mathcal{H}^{p,q}_{a,b}\subseteq \bigcap_{k\in\ZZ}W^k_{a,b}(\Lambda^{p,q}Y\otimes L),
    \end{align*}
    where $\mathcal{H}^{p,q}_{a,b}:=\ker (D_{L}:=\db_L+\db_{L}^{*\phi})\cap L^2_{a,b}(\Lambda^{p,q}Y\otimes L)$ is independent of $k$.
    
    Moreover, there exists a chain homotopy operator
    \begin{align*}
        Q_{a,b}:W^k_{a,b}(\Lambda^{p,q}Y\otimes L)\longrightarrow W^{k+1}_{a,b}(\Lambda^{p,q-1}Y\otimes L),\qquad \forall k\in\ZZ,
    \end{align*}
    such that
    \begin{align*}
        \db_L Q_{a,b}+Q_{a,b}\db_L=I-P_{a,b},
    \end{align*}
    where $P_{a,b}:W^k_{a,b}(\Lambda^{p,q}Y\otimes L)\longrightarrow \mathcal{H}^{p,q}_{a,b}$ is the orthogonal projection.
\end{theorem}
\begin{proof}
    It follows from \Cref{prop:weighted-cohomology} and the isometry $e^\phi\cdot:W^k\to W^k_{a,b}$. Here 
    \begin{align*}
        P_{a,b}=e^\phi\circ P\circ e^{-\phi},\quad Q_{a,b}=e^\phi\circ Q\circ e^{-\phi},\quad \mathcal{H}^{p,q}_{a,b}=e^\phi\mathcal{H}^{p,q}.
    \end{align*}
\end{proof}

\begin{proposition}\label{prop:single-weight-cohomology}
    Let $\rho\neq 0$ and $p\in \{0,2\}$. Then
    \begin{align*}
        H^{p,q}_{\rho,-\rho}(Y,\OO_Y)=0.
    \end{align*}
\end{proposition}
\begin{proof}
    It follows from \Cref{prop:period-inverse}.
\end{proof}

\subsection{Weighted duality and index theorem}

\begin{theorem}[Weighted Serre duality]\label{thm:serre}
    Let $a,b\neq 0$, $p\in\{0,2\}$, $q\in\{0,1,2\}$ and $(\mathcal{L},\tau)$ be an asymptotically trivial line bundle. Thus $(\mathcal{L}^*,\tau^*)$ is also asymptotically trivial.

    Then the pairing
    \begin{align*}
        \mathcal{B}:H^{p,q}_{a,b}(Y,\mathcal{L})\times  H^{2-p,2-q}_{-a,-b}(Y,\mathcal{L}^*)&\longrightarrow\CC,\\
        \big([u], [v]\big) &\longmapsto \int_Y u \wedge v
    \end{align*}
    is a well-defined nondegenerate bilinear pairing. It induces a canonical isomorphism
    \begin{align*}
        H^{p,q}_{a,b}(Y,\mathcal{L}) \simeq \Big(H^{2-p, 2-q}_{-a, -b}(Y, \mathcal{L}^*)\Big)^*
    \end{align*}
    between finite dimensional complex vector spaces.
\end{theorem}

\begin{proof}
By \Cref{thm:weighted-cohomology}, the cohomology is independent of Sobolev order $k$. Thus it suffices to consider $u\in L^2_{a,b}(\Lambda^{p,q}Y\otimes L)$ and $v\in L^2_{-a,-b}(\Lambda^{2-p,2-q}Y\otimes L^*)$.

Let $\phi=\phi_{a,b}$ and
\begin{align*}
\widetilde u
&:=e^{-\phi}u
\in L^2(\Lambda^{p,q}Y\otimes L),\qquad\widetilde v
:=e^\phi v=e^{-\phi_{-a,-b}}v
\in L^2(\Lambda^{2-p,2-q}Y\otimes L^*).
\end{align*}
Then $\widetilde u\wedge\widetilde v
=(e^{-\phi}u)\wedge(e^\phi v)
=u\wedge v$.
Thus
\begin{align*}
\int_Y|u\wedge v|
&=\int_Y|\widetilde u\wedge\widetilde v|\le
\int_Y
|\widetilde u|_{g_Y\otimes h_L}
\cdot
|\widetilde v|_{g_Y\otimes h_L^{-1}}\le
\|\widetilde u\|_{L^2}
\cdot\|\widetilde v\|_{L^2}=
\|u\|_{0;a,b}\cdot
\|v\|_{0;-a,-b}.
\end{align*}
Hence $u\wedge v$ is absolutely integrable.

To show the pairing is independent of the choice
of representatives, it suffices to show:
for any
$u\in W^1_{a,b}(\Lambda^{p,q-1}Y\otimes L)$
and
$v\in W^1_{-a,-b}(\Lambda^{2-p,2-q}Y\otimes L^*)$,
\begin{align*}
\int_Y
\left(
\bar\partial_Lu\wedge v
+(-1)^{p+q-1}
u\wedge\bar\partial_{L^*}v
\right)=0.
\end{align*}

Take a cutoff function $\chi\in C_c^\infty(\mathbb R)$
such that $\chi|_{[-1,1]}\equiv 1$ and
$\operatorname{supp}\chi\subseteq(-2,2)$.
Let
\begin{align*}
\chi_R(y):=\chi\left(\frac{h}{R}\right)
\in C_c^\infty(Y),
\end{align*}
then $|d\chi_R|\leq C/R$.
Since $\chi_Ru\wedge v$ is a compactly supported
$(2,1)$-form,
\begin{align*}
0=\int_Y\bar\partial(\chi_Ru\wedge v)=\int_Y\bar\partial\chi_R\wedge u\wedge v+
\int_Y\chi_R
\left(
\bar\partial_Lu\wedge v
+(-1)^{p+q-1}
u\wedge\bar\partial_{L^*}v
\right),
\end{align*}
where
\begin{align*}
\left|
\int_Y\bar\partial\chi_R\wedge u\wedge v
\right|\leq
\frac{C}{R}\int_Y|u\wedge v|\leq
\frac{C}{R}
\|u\|_{0;a,b}
\|v\|_{0;-a,-b}
\to 0,
\qquad R\to+\infty.
\end{align*}
Since $\bar\partial_Lu\wedge v
+(-1)^{p+q-1}
u\wedge\bar\partial_{L^*}v
\in L^1$, and $|\chi_R|\leq C$, $\chi_R\to 1$,
the Dominated Convergence Theorem gives
\begin{align*}
\int_Y\chi_R
\left(
\bar\partial_Lu\wedge v
+(-1)^{p+q-1}
u\wedge\bar\partial_{L^*}v
\right)\to
\int_Y
\left(
\bar\partial_Lu\wedge v
+(-1)^{p+q-1}
u\wedge\bar\partial_{L^*}v
\right).
\end{align*}
Hence
\begin{align*}
\int_Y
\left(
\bar\partial_Lu\wedge v
+(-1)^{p+q-1}
u\wedge\bar\partial_{L^*}v
\right)=0.
\end{align*}
The pairing is well-defined.

For
$\alpha\in C_c^\infty(\Lambda^{p,q-1}Y\otimes L)$
and
$\beta\in C_c^\infty(\Lambda^{p,q}Y\otimes L)$,
\begin{align*}
\langle\alpha,\bar\partial_L^*\beta\rangle_{L^2}
&=
\langle\bar\partial_L\alpha,\beta\rangle_{L^2}=
\int_Y\bar\partial_L\alpha
\wedge\bar *_L\beta=
(-1)^{p+q}
\int_Y\alpha\wedge
\bar\partial_{L^*}(\bar *_L\beta)\\
&=
(-1)^{p+q}
\int_Y\alpha\wedge\bar *_L
\left(
(-1)^{p+q-1}
\bar *_{L^*}\bar\partial_{L^*}
\bar *_L\beta
\right)\\
&=
\left\langle
\alpha,
-\bar *_{L^*}\circ
\bar\partial_{L^*}\circ
\bar *_L\beta
\right\rangle_{L^2}.
\end{align*}
Hence
\begin{align*}
\bar\partial_L^*=
-\bar *_{L^*}\circ
\bar\partial_{L^*}\circ\bar *_L,\qquad\bar\partial_{L^*}^*=
-\bar *_L\circ
\bar\partial_L\circ\bar *_{L^*}.
\end{align*}

Define a map
\begin{align*}
\Phi:
\mathcal H^{p,q}_{a,b}(Y,\mathcal L)
&\longrightarrow
\mathcal H^{2-p,2-q}_{-a,-b}(Y,\mathcal L^*),\\
u&\longmapsto e^{-2\phi}\bar *_Lu.
\end{align*}
Let $w:=\Phi(u)$.
Since $u\in\mathcal H^{p,q}_{a,b}$, $u\in\bigcap_{k\in\mathbb Z}W^k_{a,b}$ and $\bar\partial_Lu=\bar\partial_L^{*\phi}u=0$.
Since $\phi_{-a,-b}=-\phi$,
\begin{align*}
e^{-\phi_{-a,-b}}w
=e^\phi w
=\bar *_L(e^{-\phi}u).
\end{align*}
$e^{-\phi}u\in\bigcap_{k\in\mathbb Z}W^k$
implies
$e^\phi w\in\bigcap_{k\in\mathbb Z}W^k$,
hence $w\in\bigcap_{k\in\mathbb Z}W^k_{-a,-b}$ and
\begin{align*}
\|w\|_{0;-a,-b}=\|e^\phi w\|_{L^2}=\|\bar *_L(e^{-\phi}u)\|_{L^2}=\|e^{-\phi}u\|_{L^2}=\|u\|_{0;a,b}.
\end{align*}

Since
\begin{align*}
\bar\partial_{L^*}w&=\bar\partial_{L^*}\bar *_L(e^{-2\phi}u)=\pm\bar *_L\bar\partial_L^*(e^{-2\phi}u)=\pm\bar *_L e^{-2\phi}\bar\partial_L^{*\phi}u=0,\\
\bar\partial_{L^*}^{*-\phi}w&=\left(e^{-2\phi}\bar\partial_{L^*}^*e^{2\phi}\right)(e^{-2\phi}\bar *_Lu)=e^{-2\phi}\bar\partial_{L^*}^*\bar *_Lu=\pm e^{-2\phi}\bar *_L\bar\partial_Lu=0,
\end{align*}
we have $w=\Phi(u)
\in\mathcal H^{2-p,2-q}_{-a,-b}$, i.e. $\Phi$ is well-defined. It has an inverse map
\begin{align*}
    \Phi^{-1}(w) = (-1)^{p+q} e^{2\phi} \bar{*}_{L^*} w,
\end{align*}
thus $\Phi$ is an anti-linear isomorphism.

For any
$[u]\neq 0\in H^{p,q}_{a,b}$,
take its harmonic representative
$u\neq 0\in\mathcal H^{p,q}_{a,b}$.
Let $v:=\Phi(u)
\in\mathcal H^{2-p,2-q}_{-a,-b}$. Then
\begin{align*}
\mathcal B([u],[v])
&=
\int_Yu\wedge v=\int_Yu\wedge e^{-2\phi}\bar *_Lu=
\int_Ye^{-2\phi}|u|^2=\|u\|_{0;a,b}^2>0.
\end{align*}

Hence $\mathcal B$ is non-degenerate in the first variable.
By symmetry, $\mathcal{B}$ is non-degenerate.
\end{proof}

We will give an index theorem for the weighted cohomology using the fact that $(\mathcal{L},\tau)$ is asymptotically trivial at infinity and the Hirzebruch--Riemann--Roch theorem on compact manifolds.

\begin{definition}\label{def:compact-support-line-bundle}
    $(L,\tau)$ is called a \textbf{compact supported line bundle} on $Y$ if $L\to Y$ is a \emph{smooth} line bundle and $\tau=(\tau_+,\tau_-)$ are frames outside a compact set:\begin{align*}
\tau_+\in C^\infty(\{h>H_0\},L\setminus\{0\}),\qquad\tau_-\in C^\infty(\{h<-H_0\},L\setminus\{0\})
\end{align*}
for some $H_0>0$.
\end{definition}
\begin{remark}
    An asymptotically trivial line bundle $(\mathcal{L},\tau)$ is exactly a compact supported line bundle $(L,\tau)$ equipped with a holomorphic structure $\db_L$ which is asymptotically trivial with respect to the frame $\tau$.
\end{remark}

We can define the relative Chern class $c_1(L,\tau)\in H^2_c(Y,\ZZ)$ for compact supported line bundles, see \Cref{sec:relative-Chern}. We consider the intersection pairing in \Cref{def:intersection-pairing}:
\begin{align*}
    &H^2_c(Y,\ZZ)\times H^2(Y,\ZZ)\longrightarrow H^4_c(Y,\ZZ)\simeq \ZZ,\qquad \alpha\cdot\beta:=\int_Y \alpha\cup\beta,\\
    &H^2_c(Y,\ZZ)\times H^2_c(Y,\ZZ)\longrightarrow  H^4_c(Y,\ZZ)\simeq \ZZ,\qquad \alpha\cdot\beta:=\int_Y \alpha\cup j(\beta).
\end{align*}

We recall several properties of Fredholm operators.
\begin{lemma}\label{lem:Fredhom123}
    Let $H_1,H_2,H_1',H_2'$ be Hilbert spaces. We have
    \begin{enumerate}
        \item If $T_1:H_1\to H_2$ and $T_2:H_1'\to H_2'$ are both Fredholm operators, then $T_1\oplus T_2:H_1\oplus H_1'\to H_2\oplus H_2'$ is also Fredholm, and $\ind T_1\oplus T_2=\ind T_1+\ind T_2$.
        \item If $T:H_1\to H_2$ is Fredholm, $U_1:H_1'\to H_1$ and $U_2:H_2\to H_2'$ are bounded invertible operators, then $T':=U_2 T U_1:H_1'\to H_2'$ is Fredholm and $\ind T'=\ind T$.
        \item If $T:H_1\to H_2$ is Fredholm, $K:H_1\to H_2$ is compact, then $T':=T+K$ is Fredholm and $\ind T'=\ind T$.
    \end{enumerate}
\end{lemma}
Now we are ready to prove the weighted index theorem. Index theorem on noncompact manifolds was first studied by \cite{GromovLawson} which inspires us the idea of relative index theorem and excision.
\begin{theorem}\label{thm:weighted-index}
    Let $(\mathcal{L},\tau)$ be an asymptotically trivial line bundle on $Y$ and $a,b>0$. Then
    \begin{align*}
        \chi_{a,b}(\mathcal L):=\sum_{q=0}^2(-1)^q\dim H^{0,q}_{a,b}(Y,\mathcal{L})=\chi_{a,b}(\OO_Y)+\frac12\left(c_1^2(L,\tau)- c_1(L,\tau)\cdot K_Y\right).
    \end{align*}
\end{theorem}
\begin{proof}
    \textbf{Step 1. Reduce Euler characteristic to Fredholm index}

    Let $\phi=\phi_{a,b}$, and
    \begin{align*}
        \Lambda^{0,\ev}Y:=\Lambda^{0,0}Y\oplus \Lambda^{0,2}Y,\qquad \Lambda^{0,\odd}Y:=\Lambda^{0,1}Y.
    \end{align*}
    Since $\db_{L,\phi}$ and $\db_{L,\phi}^*$ change the degree of forms by $(0,1)$ and $(0,-1)$, the Fredholm operator $D_{L,\phi}=\db_{L,\phi}+\db_{L,\phi}^*$ decomposes as
    \begin{align*}
        D_{L,\phi}=\begin{pmatrix}
            0 & D^+_{L,\phi}\\ D^-_{L,\phi} & 0
        \end{pmatrix}
    \end{align*}
    with respect to the decomposition $\Lambda^{0,\bullet}Y=\Lambda^{0,\ev}Y\oplus \Lambda^{0,\odd}Y$, where
    \begin{align*}
        D^+_{L,\phi}&=(\db_{L,\phi}+\db_{L,\phi}^*)|_{\ev}:W^1(\Lambda^{0,\ev}Y\otimes L)\longrightarrow L^2(\Lambda^{0,\odd}Y\otimes L),\\
        D^-_{L,\phi}&=(\db_{L,\phi}+\db_{L,\phi}^*)|_{\odd}:W^1(\Lambda^{0,\odd}Y\otimes L)\longrightarrow L^2(\Lambda^{0,\ev}Y\otimes L).
    \end{align*}
    Since $D_{L,\phi}$ is self-adjoint by \Cref{lem:self-adjoint}, $D^-_{L,\phi}=(D^+_{L,\phi})^\dagger$. Hence
    \begin{align*}
        \coker D^+_{L,\phi}=\left(\im D^+_{L,\phi}\right)^\perp=\ker D^-_{L,\phi}=\mathcal{H}^{0,1}(Y,\mathcal{L}).
    \end{align*}
    Since $\ker D^+_{L,\phi}=\mathcal{H}^{0,0}(Y,\mathcal L)\oplus \mathcal{H}^{0,2}(Y,\mathcal{L})$ and $H^{0,q}_{a,b}(\mathcal{L})\simeq \mathcal{H}_{a,b}^{0,q}(\mathcal L)=e^\phi\mathcal{H}^{0,q}(\mathcal{L})\simeq \mathcal{H}^{0,q}(\mathcal{L}) $ by \Cref{thm:weighted-cohomology},
    \begin{align*}
        \chi_{a,b}(\mathcal{L})=\dim\ker D^+_{L,\phi}-\dim\coker D^+_{L,\phi}=\ind D^+_{L,\phi}.
    \end{align*}

    \textbf{Step 2. Modify the operator without changing index}

    Take an integer $N>H_0$, where $\tau\in C^\infty(\{|h|> H_0\},L\setminus\{0\})$. Let
    \begin{align*}
        K:=h^{-1}([-(N+1),N+1]),\qquad K':=h^{-1}([-N,N]),\qquad K'\subseteq K\subseteq Y.
    \end{align*}
    
     Changing $\phi$ in a compact set only changes $D_{L,\phi}$ by a compact supported zero-order operator, which is a compact operator by $W^1(Y)\to W^1_c\xrightarrow{\mathrm{compact}} L^2(Y)$. Thus by \Cref{lem:Fredhom123} (iii), we can assume $\phi|_K\equiv 0$.

    Take a smooth $(0,1)$-connection $\widehat\db_L:C^\infty(\Lambda^{0,q}Y\otimes L)\longrightarrow C^\infty(\Lambda^{0,q+1}Y\otimes L)$ such that $\widehat\db_L(f\otimes \tau)=\db f\otimes \tau$. Such $(0,1)$-connection always exists by partition of unity. Note that we don't need $\widehat\db_L$ to be integrable, since we already reduce the dimension of cohomology to the index of Fredholm operator, while latter doesn't need the integrability.

    Let $\widehat\db_{L,\phi}:=e^{-\phi}\widehat\db_L e^\phi=\widehat\db_L+\db\phi\wedge\cdot$, and
    \begin{align*}
        \widehat D^+_{L,\phi}:=(\widehat\db_{L,\phi}+\widehat \db_{L,\phi}^*)|_{\ev}:W^1(\Lambda^{0,\ev}Y\otimes L)\longrightarrow L^2(\Lambda^{0,\odd}Y\otimes L).
    \end{align*}
    We compare $\widehat D^+_{L,\phi}$ and $D^+_{L,\phi}$. Since on $\db_L=\db+A_L\wedge\cdot$ and $\widehat\db_L=\db$ on $\{|h|>H_0\}$,
    \begin{align*}
        D^+_{L,\phi}-\widehat D^+_{L,\phi}=(A_L\wedge\cdot)+(A_L\wedge\cdot)^*,\qquad |\nabla^jA_L|\le C_j e^{-\gamma|h|}\quad\forall j\ge0.
    \end{align*}
    In the proof of \Cref{prop:D-Fredholm}, we proved the zero order operator with exponential decay is compact. Thus again by \Cref{lem:Fredhom123} (iii),
    \begin{align*}
        \ind \widehat D_{L,\phi}^+=\ind D^+_{L,\phi}.
    \end{align*}

    Since $\widehat \db_L=\db$ on $\{|h|>H_0\}$, we can identify $(L|_{Y\setminus K'},\widehat\db_L)$ and $(\OO_Y|_{Y\setminus K'},\db)$. Let $\db_{\OO,\phi}:=\db+\db\phi\wedge\cdot$, then on $\overline{Y\setminus K'}$, $\widehat D^+_{L,\phi}$ is same as
    \begin{align*}
        D^+_{\OO,\phi}:=(\db_{\OO,\phi}+\db_{\OO,\phi}^*)|_{\ev}:W^1(\Lambda^{0,\ev}Y)\longrightarrow L^2(\Lambda^{0,\odd}Y).
    \end{align*}
    Since $\phi|_K\equiv 0$, on the collar
    \begin{align*}
        C:=\{N\le |h|\le N+1\}= \overline{K\setminus K'},
    \end{align*}
    we have
    \begin{align*}
        \widehat D^+_{L,\phi}|_C=D^+_{\OO,\phi}|_C=(\db+\db^*)|_{\ev}=:D^+_{\mathrm{std}}.
    \end{align*}

    \textbf{Step 3. Excision to compact case}
    
    Since each integer is a regular value of $h$, gluing the boundaries $h^{-1}(N+1)\sqcup h^{-1}(-N-1)$ of $K$ by $T^{2N+2}$ gives a compact complex surface $X_N:=Y/\langle T^{2N+2}\rangle$, which is a $(2N+2)$-fold covering of $X$. Since we identify $(L,\widehat\db_L)$ as $(\OO_Y,\db)$ by the frame $\tau$ in the collar $C$, we get a smooth complex line bundle $L_N\longrightarrow X_N$ and a smooth $(0,1)$-connection $\widehat\db_{L_N}$ on $L_N$.

    Consider the elliptic operator of $L_N$ and $\OO_{X_N}$ on $X_N$:
    \begin{align*}
        &\widehat D^+_{L_N}:=(\widehat\db_{L_N}+\widehat\db_{L_N}^*)|_{\ev}:W^1(\Lambda^{0,\ev}X_N\otimes L_N)\longrightarrow L^2(\Lambda^{0,\odd}X_N\otimes L_N),\\
        &D^+_{\OO,X_N}:=(\db+\db^*)|_{\ev}=D^+_{\mathrm{std}}:W^1(\Lambda^{0,\ev}X_N)\longrightarrow L^2(\Lambda^{0,\odd}X_N).
    \end{align*}
    Note that
    \begin{align*}
        \widehat D^+_{L,\phi}|_{K}=\widehat D^+_{L_N}|_K,\qquad D^+_{\OO,\phi}|_K=D^+_{\OO,X_N}|_K,\\
        \widehat D^+_{L,\phi}|_C=\widehat D^+_{L_N}|_C=D^+_{\OO,\phi}|_C=D^+_{\OO,X_N}|_C=D^+_{\mathrm{std}}.
    \end{align*}

    Consider the direct sum operators:
    \begin{align*}
        T_1&:=\widehat D^+_{L,\phi}\oplus D^+_{\OO,X_N}:H_1^\ev\to H_1^\odd,\qquad T_2:=D^+_{\OO,\phi}\oplus \widehat D^+_{L_N}:H_2^\ev\to H_2^\odd,
    \end{align*}
    where
    \begin{align*}
        &H_1^\ev=W^1(\Lambda^{0,\mathrm{ev}}Y\otimes L)\oplus W^1(\Lambda^{0,\mathrm{ev}}X_N),\quad H_1^\odd=L^2(\Lambda^{0,\odd}Y\otimes L)\oplus L^2(\Lambda^{0,\odd}X_N),\\
        &H_2^\ev=W^1(\Lambda^{0,\mathrm{ev}}Y)\oplus W^1(\Lambda^{0,\mathrm{ev}}X_N\otimes L_N),\quad H_2^\odd=L^2(\Lambda^{0,\odd}Y)\oplus L^2(\Lambda^{0,\odd}X_N\otimes L_N).
    \end{align*}
    By \Cref{lem:Fredhom123} (i), both $T_1$ and $T_2$ are Fredholm.
    Note that:
    \begin{itemize}
        \item On $\overline{Y\setminus K'}$, we have $\Lambda^{0,\bullet}Y\otimes L\simeq \Lambda^{0,\bullet}Y$ and $\Lambda^{0,\bullet}X_N\simeq \Lambda^{0,\bullet}X_N\otimes L_N$ by the frame $\tau$;
        \item On $K$, we have $\Lambda^{0,\bullet}Y\otimes L\simeq \Lambda^{0,\bullet}X_N\otimes L_N$ and $\Lambda^{0,\bullet}X_N\simeq \Lambda^{0,\bullet}Y$ by the covering map $Y\longrightarrow X_N$;
        \item On $C$, we have $\Lambda^{0,\bullet}Y\otimes L\simeq \Lambda^{0,\bullet}Y\simeq \Lambda^{0,\bullet}X_N\simeq \Lambda^{0,\bullet}X_N\otimes L_N$ by both the frame and covering map.
    \end{itemize}

    Take a smooth function $\theta_0\in C^\infty(\RR)$ such that $\supp \theta_0\subseteq [-(N+1),N+1]$ and $\theta_0|_{[-N,N]}\equiv \frac{\pi}{2}$. Let $\theta:=\theta(h)\in C^\infty_c(Y)$, then 
    \begin{align*}
        \supp\theta\subseteq K,\qquad \theta|_{K'}\equiv \frac{\pi}{2}.
    \end{align*}
    Define the linear operator 
    \begin{align*}
        U^\bullet:H_1^\bullet&\longrightarrow H_2^\bullet\\
        \begin{pmatrix}
            u\\ v
        \end{pmatrix}&\longmapsto
        \begin{pmatrix}
            \cos\theta&-\sin\theta\\
            \sin\theta & \cos \theta
        \end{pmatrix}
        \begin{pmatrix}
            u \\ v
        \end{pmatrix},
    \end{align*}
    where we use the identification above on $Y\setminus K\subseteq \overline{Y\setminus K'}$, $K'\subseteq K$ and $C$, respectively.

    Since $(U^\ev)^{-1}:H_2^\ev\to H_1^\ev$ and $U^\odd:H_1^\odd\to H_2^\odd$ are invertible bounded operators, \Cref{lem:Fredhom123} (ii) gives $U^\odd T_1(U^\ev)^{-1}:H_2^\ev\to H_2^\odd$ is Fredholm and
    \begin{align*}
        \ind \big(U^\odd T_1(U^\ev)^{-1}\big)=\ind T_1.
    \end{align*}
    We compare $UT_1U^{-1}$ and $T_2$: On $Y\setminus \supp\theta$, $U=\Id$, $\widehat D^+_{L,\phi}=D^+_{\OO,\phi}$ and $D^+_{\OO,X_N}=\widehat D^+_{L_N}$, thus
    \begin{align*}
        (UT_1U^{-1}-T_2)|_{Y\setminus \supp\theta}=(T_1-T_2)|_{Y\setminus \supp\theta}=0.
    \end{align*}
    On $K'$, $U|_{K'}\equiv \begin{pmatrix}
        0&-1\\1&0
    \end{pmatrix}$, thus
    \begin{align*}
        \begin{pmatrix}
            0&-1\\1&0
        \end{pmatrix}
        \begin{pmatrix}
            \widehat D^+_{L,\phi}|_{K'}& 0\\ 0 & D^+_{\OO,X_N}|_{K'}
        \end{pmatrix}
        \begin{pmatrix}
            0 &1\\-1&0
        \end{pmatrix}=
        \begin{pmatrix}
            D^+_{\OO,X_N}|_{K'}& 0\\ 0 & \widehat D^+_{L,\phi}|_{K'}
        \end{pmatrix}=
        \begin{pmatrix}
            D^+_{\OO,\phi}|_{K'}& 0\\ 0 & \widehat D^+_{L_N}|_{K'}
        \end{pmatrix}.
    \end{align*}
    Hence $(UT_1U^{-1}-T_2)|_{K'}=0$.

    On $C$, since all of the four operators are same as $D^+_{\mathrm{std}}$, we have
    \begin{align*}
        T_1|_C=T_2|_C=\begin{pmatrix}
            D^+_{\mathrm{std}} & 0\\ 0 &D^+_{\mathrm{std}}
        \end{pmatrix}=D^+_{\mathrm{std}}\otimes I_2.
    \end{align*}
    For any $\psi\in C^\infty(C)$, the commutator $[D^+_{\mathrm{std}},\psi]u:=D^+_{\mathrm{std}}(\psi u)-\psi D^+_{\mathrm{std}}u=\sigma(d\psi)u$, where $\sigma(d\psi):=(\db\psi\wedge\cdot)-(\db\psi\wedge\cdot)^*$ is a zero order operator. Thus
    \begin{align*}
        (UT_1U^{-1}-T_2)|_C=[U,T]U^{-1}+TUU^{-1}-T=-[D^+_{\mathrm{std}}\otimes I_2,U]U^{-1},
    \end{align*}
    where
    \begin{align*}
        [D^+_{\mathrm{std}}\otimes I_2,U]=\begin{pmatrix}
            [D^+_{\mathrm{std}},\cos\theta]&[D^+_{\mathrm{std}},-\sin\theta]\\
            [D^+_{\mathrm{std}},\sin\theta]&[D^+_{\mathrm{std}},\cos\theta]
        \end{pmatrix}
        =\sigma(d\theta)\cdot\begin{pmatrix}
            -\sin\theta & -\cos\theta\\ \cos\theta&-\sin\theta
        \end{pmatrix}.
    \end{align*}
    Hence
    \begin{align*}
        (UT_1U^{-1}-T_2)|_C=\sigma(d\theta)\otimes\begin{pmatrix}
            0 & 1\\-1&0
        \end{pmatrix},
    \end{align*}
    which is a compact supported zero-order operator. Thus
    \begin{align*}
        \supp (UT_1U^{-1}-T_2)\subseteq C,\qquad UT_1U^{-1}-T_2: W^1\longrightarrow L^2 \text{ is compact}.
    \end{align*}
    Again by \Cref{lem:Fredhom123} (iii),
    \begin{align*}
        \ind T_2=\ind \big(U^\odd T_1(U^\ev)^{-1}\big)=\ind T_1.
    \end{align*}
    By \Cref{lem:Fredhom123} (i),
    \begin{align*}
        \ind T_1=\ind \widehat D^+_{L,\phi}+\ind D^+_{\OO,X_N},\qquad \ind T_2=\ind D^+_{\OO,\phi}+\ind \widehat D^+_{L_N}.
    \end{align*}
    Therefore
    \begin{align*}
        \ind \widehat D^+_{L,\phi}-\ind D^+_{\OO,\phi}=\ind \widehat D^+_{L_N}-\ind D^+_{\OO,X_N}.
    \end{align*}
    Now we reduce the index on $Y$ to index on $X_N$.

    \textbf{Step 4. Computation on the compact manifold}

    We need to compute $\ind \widehat D^+_{L_N}-\ind D^+_{\OO,X_N}$. Recall $\widehat D^+_{L_N}$ is induced by a smooth $(0,1)$-connection $\widehat \db_{L_N}$ on $L_N$, which may be not integrable. Since we want to apply Hirzebruch--Riemann--Roch theorem, we perturb it to integrable one.

    By \Cref{lem:n-covering}, $X_N$ is also a minimal Class VII surface. In particular, $h^{0,2}(\OO_{X_N})=0$. The short exact sequence $0\to \ZZ\to\OO\to \OO^*\to 0$ induces the long exact sequence
    \begin{align*}
        H^1(X_N,\OO^*_{X_N})\xrightarrow{c_1} H^2(X_N,\ZZ)\to H^2(X_N,\OO_{X_N})\simeq H^{0,2}(\OO_{X_N})=0.
    \end{align*}
    Hence $c_1:\mathrm{Pic}(X_N)\longrightarrow H^2(X_N,\ZZ)$ is surjective. Since smooth line bundles on $X_N$ are classified by $c_1$, there exists a holomorphic structure $\db_{L_N}$ on $L_N$. Since $\widehat \db_{L_N}$ and $\db_{X_N}$ are both $(0,1)$-connection on $L_N$, $\widehat \db_{L_N}-\db_{L_N}=A_0\in C^\infty(\Lambda^{0,1}X_N)$. Let
    \begin{align*}
        D^+_{L_N}:=(\db_{L_N}+\db_{L_N}^*)|_\ev,\qquad \widehat D^+_{L_N}-D^+_{L_N}=A+A^*,
    \end{align*}
    where $A+A^*$ is a zero-order operator. Since $X_N$ is compact, $A+A^*$ is a compact operator. Thus
    \begin{align*}
        \ind \widehat D^+_{L_N}-\ind D^+_{\OO,X_N}=\ind D^+_{L_N}-\ind D^+_{\OO,X_N}.
    \end{align*}

    Since $\db_{L_N}$ and $\db$ are holomorphic structures, by arguments in Step 1, we have
    \begin{align*}
        \ind D^+_{L_N}=\chi(X_N,\mathcal{L}_N),\qquad \ind D^+_{\OO,X_N}=\chi(X_N,\OO_{X_N}).
    \end{align*}
    By the Hirzebruch--Riemann-Roch theorem on $X_N$,
    \begin{align*}
        \ind D^+_{L_N}-\ind D^+_{\OO,X_N}=\frac12\big( c_1^2(L_N)- c_1(L_N)\cdot K_{X_N}\big). 
    \end{align*}
    Finally, by \Cref{prop:intersection-gluing},
    \begin{align*}
        \chi_{a,b}(\mathcal{L})-\chi_{a,b}(\OO_Y)=\ind D^+_{L_N}-\ind D^+_{\OO,X_N}=\frac12\left(c_1^2(L,\tau)- c_1(L,\tau)\cdot K_Y\right).
    \end{align*}
\end{proof}

\section{Asymptotically trivial line bundles}\label{sec:compact-supported}

Given the weighted index theory established in \Cref{sec:weighted-index-theory}, we will construct sufficiently many holomorphic line bundles with nonzero global sections on $Y$, then get enough divisors on $Y$. The first step is to construct asymptotically trivial line bundles (\Cref{def:asymp-trivial}). The strategy is:
\begin{enumerate}
    \item Lift \textbf{smooth} line bundles on $X$ to its fundamental domain $V:=h^{-1}([0,1])\subseteq Y$ and extend it trivially outside $V$. Then we get compact supported \textbf{smooth} line bundles $(L,\tau)$ (\Cref{def:compact-support-line-bundle}).

    \item Construct asymptotically trivial \textbf{holomorphic structures} $\db_L$ on $L$ by solving $\bar\partial$-equations.
    This follows from the vanishing of the weighted cohomology $H^{0,2}_{-R,-R}(\mathcal O_Y)$.
\end{enumerate}

There is a technical issue that constructing compact supported smooth line bundles needs line bundles on $X$ are trivial near the cut locus $Z:=\pi(h^{-1}(0))$ such that the lifting bundles are trivial near the boundary $\dd V=Z_0\sqcup Z_1$. However, we can only get at least $b_2(X)-C_0$ independent such bundles (\Cref{prop:combination-trick}).
Thus we use a finite covering trick to overcome this error:
$nb_2(X)-C_0> n(b_2(X)-1)$ ($n\gg 1$).

\subsection{Compact supported smooth line bundles}

As explained above, we first consider finite cyclic covering
of $X$.

\begin{lemma}\label{lem:n-covering}
For any $n\geq 1$, let $X_n:=Y/\langle T^n\rangle$ and $p_n:X_n\to X$ be the $n$-fold covering.
Then $X_n$ is a minimal Class VII surface and
\begin{align*}
b_2(X_n)&=n b_2(X),\qquad K_{X_n}=p_n^*K_X.
\end{align*}
\end{lemma}

\begin{proof}
    
Let $G_n:=\operatorname{Deck}(X_n/X)\cong\mathbb Z_n$. Since $p_n$ is a finite nonbranched holomorphic covering,
$K_{X_n}=p_n^*K_X$.

If there exists $0\neq s\in H^0(X_n,K_{X_n}^{\otimes m})$ for some $m\ge 1$,
then
\begin{align*}
\widetilde{s}:=\prod_{g\in G_n}g^*s
\in H^0(X_n,K_{X_n}^{\otimes mn})
\end{align*}
is a nontrivial $G_n$-invariant pluricanonical
section, thus descends to a nontrivial
pluricanonical section of $X$.
This contradicts $\operatorname{kod}(X)=-\infty$.
So
$H^0(X_n,K_{X_n}^{\otimes m})=0$
for all $m\geq 1$, i.e.,
$\operatorname{kod}(X_n)=-\infty$.

If $X_n$ is Kähler, let $\omega_n$ be its
Kähler form. Then
\begin{align*}
\widetilde{\omega}_n
:=\sum_{g\in G_n}g^*\omega_n
\end{align*}
is $G_n$-invariant and induces a Kähler form
on $X$. Therefore $X_n$ is non-Kähler.

By the Enriques--Kodaira classification,
any non-Kähler compact complex surface with
$\operatorname{kod}=-\infty$ must be of Class VII.
Hence $b_1(X_n)=1$.

For any Class VII surface, the Euler characteristic is
\begin{align*}
\chi:=b_0-b_1+b_2-b_3+b_4=1-1+b_2-1+1=b_2.
\end{align*}
Thus
\begin{align*}
b_2(X_n)=\chi(X_n)=n\chi(X)=nb_2(X).
\end{align*}

If $X_n$ is not minimal, then there exists a
$(-1)$-curve $C\subset X_n$, i.e., $C$ is a
smooth rational curve with $C^2=-1$.
By the adjunction formula, $K_{X_n}\cdot C=-1$.
Let $B:=p_n(C)$, which is an irreducible curve
of $X$. By considering the normalization of $B$,
$(p_n)_*[C]=d[B]$ for some integer $d\geq 1$.
Then the projection formula gives
\begin{align*}
0>-1
&=K_{X_n}\cdot C
=p_n^*K_X\cdot C=K_X\cdot(p_n)_*C
=d(K_X\cdot B),
\end{align*}
which contradicts \eqref{eqn:curve-intersection}.
Hence $X_n$ is minimal.
\end{proof}

As the construction we described above, we need to consider the restriction of line bundles of $X_n$ on the cut locus $Z$.
\begin{lemma}\label{lem:zero-torsion}
    Let $X_n:=Y/\langle T^n\rangle$, $Z:=p_n(h^{-1}(0))\subseteq X_n$ be $3$-dimensional real submanifold, and $i:Z\hookrightarrow X_n$ be the inclusion map. Then the restriction
    \begin{align*}
       i_\RR^*: H^2(X_n,\RR)\longrightarrow H^2(Z,\RR)
    \end{align*}
    is zero, i.e. $i_\RR^*=0$.

    Consequently,
    \begin{align*}
        \im \big(i_\ZZ^*:H^2(X_n,\ZZ)\longrightarrow H^2(Z,\ZZ)\big)\subseteq \mathrm{Tors}H^2(Z,\ZZ).
    \end{align*}
\end{lemma}
\begin{proof}
    Consider the push forward
    \begin{align*}
        i_*^\RR:H_2(Z,\RR)\longrightarrow H_2(X_n,\RR).
    \end{align*}
    For any $a\in H_2(Z,\RR)$, $i^\RR_*a\in H_2(X_n,\RR)$. Since $Y$ is oriented, $Z=p_n(h^{-1}(0))$ is two-sided codimension $1$ submanifold, hence the normal bundle of $Z$ is trivial. Thus $Z$ has a tubular neighborhood $U\subseteq X_n$ and a diffeomorphism
    \begin{align*}
        \Phi:Z\times (-\varepsilon,\varepsilon)\xrightarrow{\simeq} U.
    \end{align*}
    Take a singular $2$-cycle $A$ such that $a=[A]$. For any $t\in (-\varepsilon,\varepsilon)$, let $A_t:=\Phi(A\times \{t\})$. Then $[A_t]=i^\RR_*a$ for any $t$, and $A_{t_1}\cap A_{t_2}=\varnothing$ for $t_1\neq t_2$. Thus
    \begin{align*}
        (i^\RR_*a)\cdot(i^\RR_*a)=[A_0]\cdot [A_t]=0.
    \end{align*}
    By \Cref{lem:n-covering}, $X_n$ is a minimal Class VII surface. By \Cref{prop:class-vii-numbers}, the intersection form of $X_n$ is negative-definite. Hence $(i^\RR_*a)^2=0$ implies $i^\RR_*a=0\in H_2(X_n,\RR)$, i.e. $i^\RR_*=0$.

    Since $H^2(-,\RR)=\Hom(H_2(-,\RR),\RR)$, $i^\RR_*=0$ is equivalent to $i_\RR^*=0$. Since $H^2(Z,\ZZ)$ is finite generated Abelian group,
    \begin{align*}
        \ker\big(H^2(Z,\ZZ)\longrightarrow H^2(Z,\RR)=H^2(Z,\ZZ)\otimes_\ZZ\RR\big)=\mathrm{Tors}H^2(Z,\ZZ).
    \end{align*}
\end{proof}

\begin{proposition}\label{prop:combination-trick}
    Let $C_0=\left|\mathrm{Tors}H^2(Z,\ZZ)\right|$ be the constant independent of $n$.
    Then there exists $w_1,\cdots,w_N\in H^2(X_n,\ZZ)$ such that
    \begin{align*}
        w_i^2=w_i\cdot K_{X_n}<0,\qquad i^*_\ZZ w_i=0\in H^2(Z,\ZZ), \qquad N\ge nb_2-C_0,
    \end{align*}
    and $\{w_i^\RR\}$ are linear independent in $H^2(X_n,\RR)$.
\end{proposition}
\begin{proof}
    Let $\widetilde Z:=h^{-1}(0)\subseteq Y$ the closed smooth $3$-dimensional real manifold. Since the covering map is locally diffeomorphism, $p_n:\widetilde Z\longrightarrow Z$ is diffeomorphism. Thus $H^2(Z,\ZZ)\simeq H^2(\widetilde Z,\ZZ)$, while the latter is independent of $n$. Since $H^2(Z,\ZZ)$ is a finite generated Abelian group, $\mathrm{Tors}H^2(Z,\ZZ)$ is finite.

     Let $e_1,\cdots,e_{nb_2}$ be the basis of $H^2(X_n,\ZZ)/\mathrm{Tors}$ in \Cref{prop:class-vii-numbers}, which satisfies $e_i\cdot e_j=-\delta_{ij}$ and $c_1^\RR(K_{X_n})=e_1+\cdots+e_{nb_2}$. If $w^\RR=\sum n_ie_i$ for $n_i\in\ZZ$, then
     \begin{align*}
         w^2=-\sum n_i^2,\qquad w\cdot K_{X_n}=-\sum n_i.
     \end{align*}
     Since $n^2\ge n$,
     \begin{align*}
         w^2=w\cdot K_{X_n}<0 \iff n_i\in\{0,1\},\; n_i\not\equiv0.
     \end{align*}

     Let $a_i:=i_\ZZ^* e_i\in H^2(Z,\ZZ)$. By \Cref{lem:zero-torsion}, $a_i\in \mathrm{Tors}H^2(Z,\ZZ)$. Then $i^*_\ZZ w=\sum n_ia_i\in \mathrm{Tors}H^2(Z,\ZZ)$, where $n_i\in\{0,1\}$. Take a maximal index set $S\subseteq\{1,\cdots, nb_2\}$ such that
     \begin{align*}
         \sum_{j\in J} a_j\neq 0,\quad \text{ for any nonempty }J\subseteq S,
     \end{align*}
     where the maximal means adding any other index $i\notin S$ to $S$ breaks the property above. If $a_j\equiv0$, let $S=\varnothing$. Since $nb_2<\infty$, such index set always exists. Assume $S=\{j_1,\cdots,j_m\}$. Consider the following $m$ elements:
     \begin{align*}
        a_{j_1},\ a_{j_1}+a_{j_2},\ \cdots,\  a_{j_1}+\cdots+a_{j_m}\in \mathrm{Tors}H^2(Z,\ZZ).
     \end{align*}
     If there exists $1\le i<k\le m$ such that $a_{j_1}+\cdots +a_{j_i}=a_{j_1}+\cdots+a_{j_k}$, then $a_{j_i+1}+\cdots +a_{j_k}=0$, which contradicts with the property of $S$. Hence these $m$ elements are pairwise different, we have $|S|\le C_0$.

     For any $i\notin S$, $S\cup\{i\}$ must break the property since $S$ is maximal. Then there exists $J_i\subseteq S$ such that
     \begin{align*}
         \widehat w_i:=a_i+\sum_{j\in J_i}a_j=0.
     \end{align*}
     Since $|S|\le C_0$, let $I:=\{1,\cdots,nb_2\}\setminus S$, then $N:=|I|\ge nb_2-C_0$. Let $w_i:=e_i+\sum_{j\in J_i}e_j\in H^2(X_n,\ZZ)$. It's obvious that $w_i^\RR$'s are linear independent, since
     \begin{align*}
         w_i\cdot e_k=-\delta_{ik},\quad \forall i,k\notin S.
     \end{align*}
\end{proof}

\begin{corollary}\label{cor:compact-support-line-bundles-independent}
    There exists $d_n\ge nb_2-C_0$ compact supported line bundles $(L_i,\tau_i)$ on $Y$ and smooth closed $2$-form $\alpha_i\in A^2_c\left(h^{-1}([0,n])\right)$ such that
    \begin{align*}
        c^2_1(L_i,\tau_i)=c_1(L_i,\tau_i)\cdot K_Y<0,\qquad [\alpha_i]=c_1(L_i,\tau_i)^\RR\in H^2_c(Y,\RR).
    \end{align*}
    Let $W_n:=\operatorname{span}_\RR\{c_1(L_i,\tau_i)\}\subseteq H^2_c(Y,\RR)$, then $\dim W_n=d_n$ and intersection form on $W_n$ is negative definite.
\end{corollary}
\begin{proof}
    Take smooth line bundles $L_i^X\to X_n$ such that $c_1(L_i^X)=w_i\in H^2(X_n,\ZZ)$, where $w_i$'s are defined in \Cref{prop:combination-trick}. Since $c_1(L_i^X|_Z)=i^*_\ZZ c_1(L_i^X)=i^*_\ZZ w_i=0\in H^2(Z,\ZZ)$, each $L^X_i|_Z\to Z$ is a trivial smooth line bundle. Let $\tau_i^Z$ be its frame.

    Let $V:=h^{-1}([0,n])\subseteq Y$ be the fundamental domain of $X_n$, and $\delta\in (0,1)$ such that $N:=p_n(C)\subseteq X_n$ is contained in a tubular neighborhood $U$ of $Z$, where the collar $C:=h^{-1}([0,\delta]\cup[n-\delta,n])\subseteq V$. Since $U$ is homotopy equivalent to $Z$, $L_i^X|_U$ is also trivial and the frame can be extended to $U$.
    
    Consider the diffeomorphism $p_n|_V:\operatorname{int}V\xrightarrow{\simeq} X_n\setminus Z$. Then $(L_i^X,\tau^Z_i)$ can be lifted to the smooth line bundle $L_i\to \operatorname{int} V$ and its frame $\tau_i\in C^\infty(\operatorname{int}C,L_i\setminus\{0\})$. Extend $(L_i,\tau_i)$ trivially outside $C$, then we get a compact supported line bundle $(L_i,\tau_i)$ on $Y$.
    Then \Cref{prop:combination-trick} and \Cref{prop:intersection-gluing} implies
    \begin{align*}
        c^2_1(L_i,\tau_i)=c_1(L_i,\tau_i)\cdot K_Y=w_i^2=w_i\cdot K_{X_n}<0,\qquad \dim W_n=d_n,
    \end{align*}
    and $c_1(L_i,\tau_i)\cdot c_1(L_j,\tau_j)=c_1(L_i^X)\cdot c_1(L_j^X)$ is negative definite since $X_n$ is also a Class VII surface.

    Finally, take a Hermitian metric on $L_i$ such that $|\tau_i|\equiv1$, and a unitary connection $\nabla_i$ such that $\nabla_i\tau_i=0$. Let $\alpha_i:=\frac{\ii}{2\pi}F_{\nabla_i}\in A^2(Y,\RR)$, then $\alpha_i$ is closed and $\supp\alpha_i\subseteq \inter V$. By the relative Chern--Weil theorem \Cref{prop:relative-chern-weil}, $[\alpha_i]=c_1(L_i,\tau_i)^\RR$.
\end{proof}

\subsection{Construct holomorphic structures on $L$}

A holomorphic structure on the smooth line bundle $L$
is an integrable $(0,1)$-semiconnection, i.e.,
$\bar\partial_L^2=0$.
We take a smooth $(0,1)$-semiconnection
$\bar\partial_0$ which is identified with the standard holomorphic structure outside a compact set $\db_0=\db$ on $\{|h|>H_0\}$,
then perturb it to an integrable one
$\bar\partial_L:=\bar\partial_0+\alpha$
for some $\alpha\in A^{0,1}(Y)$.
The integrability is equivalent to solve
\begin{align*}
    \db\alpha=-\kappa:=\db_0^2\in A^{0,2}(Y).
\end{align*}
We use the weighted index theory to show
such $\bar\partial$-equation always has a solution
with expected decay at infinity.

\begin{lemma}\label{lem:H20=0}
For any $R>0$,
\begin{align*}
H^{0,0}_{R,R}(\mathcal O_Y)&=\mathbb C,\qquad H^{2,0}_{R,R}(\mathcal O_Y)=0.
\end{align*}
\end{lemma}

\begin{proof}
By \Cref{thm:weighted-cohomology},
\begin{align*}
H^0_{R,R}(\mathcal O_Y)
&=
\left\{
f\in W^1_{R,R}(\mathcal O_Y):
\bar\partial f=0
\right\},\quad
H^{2,0}_{R,R}(\mathcal O_Y)
=
\left\{
u\in W^1_{R,R}(\Lambda^{2,0}Y):
\bar\partial u=0
\right\}
\end{align*}
are both finite-dimensional vector spaces.
Since $T$ is holomorphic and
$|\nabla^j(\phi_{R,R}\circ T-\phi_{R,R})|
\leq C_j$ for any $j\geq 0$,
$T^*$ is an invertible linear transformation
on both linear spaces.

If $H^{2,0}_{R,R}(\mathcal O_Y)\neq 0$,
then there exists an eigenvalue
$\lambda\in\CC^*$ and an eigenvector
$0\neq u\in W^1_{R,R}(\Lambda^{2,0}Y)$
satisfying
\begin{align*}
\bar\partial u=0,\qquad T^*u=\lambda u.
\end{align*}
By \Cref{prop:P-equivariant}, $u$ descends to a nontrivial
section of $H^0(X,K_X\otimes P_\lambda)$,
which contradicts with
$H^0(X,K_X\otimes P_\lambda)=0$.
Hence $H^{2,0}_{R,R}(\mathcal O_Y)=0$.

For any eigenvector $0\neq f\in H^0_{R,R}(\mathcal O_Y)$, $T^*f=\lambda f$ descends to a nontrivial
section of $H^0(X,P_\lambda)$. Since $H^0(X,P_\lambda)=0$ for any $\lambda\neq 1\in\mathbb C^*$, all of the eigenvalues of $T^*$ in
$H^0_{R,R}(\mathcal O_Y)$ are equal to $1$ and all the eigenvectors are constant. It's obvious that $\mathbb C\subseteq H^0_{R,R}(\mathcal O_Y)$,

If $T^*$ has a nontrivial Jordan block,
then there exists $f\in\Gamma(Y,\mathcal O_Y)$
such that
\begin{align*}
(T^*-I)f=c_0\in\mathbb C^*.
\end{align*}
$f\circ T-f=c_0$ implies $df$ is a
$T$-invariant holomorphic $1$-form.
Descending to $X$ and
$H^{1,0}(X)=0$ give $df=0$. It contradicts $c_0\neq 0$. Hence $T^*$ is diagonalizable and $H^0_{R,R}(\mathcal{O}_Y)=\ker (T^*-I)=\CC$.
\end{proof}

\begin{corollary}\label{cor:H02=0}
    For any $a,b\neq 0$,
    \begin{align*}
        H^{0,2}_{a,b}(\mathcal{O}_Y)=0.
    \end{align*}
\end{corollary}
\begin{proof}
    By the weighted Serre duality \Cref{thm:serre},
    \begin{align*}
        H^{0,2}_{a,b}(\mathcal O_Y)^*\simeq H^{2,0}_{-a,-b}(\mathcal{O}_Y)\subseteq H^{2,0}_{R,R}(\mathcal{O}_Y),
    \end{align*}
    where we take $R\ge \max\{-a,-b\}$. Then \Cref{lem:H20=0} proves the assertion.
\end{proof}

\begin{corollary}\label{cor:solve-db-equation}
    For any $\kappa\in C^\infty_c(\Lambda^{0,2}Y)$ and $R>0$, there exists $\alpha_R\in C^\infty(\Lambda^{0,1}Y)$ such that
    \begin{align*}
        \db\alpha_R=\kappa,\qquad |\nabla^j\alpha_R|\le C_je^{-R|h|},\quad\forall j\ge 0.
    \end{align*}
\end{corollary}
\begin{proof}
    Since $\dim_\CC Y=2$, $\db\kappa=0$. Since $\kappa\in C^\infty_c$, $\kappa\in W^k_{-R,-R}(\Lambda^{0,2}Y)$ for any $k\in\ZZ$. \Cref{thm:weighted-cohomology} gives the operator
    \begin{align*}
        Q:W^k_{-R,-R}(\Lambda^{0,2}Y)\longrightarrow W^{k+1}_{-R,-R}(\Lambda^{0,1}Y),\qquad I=P+\db Q+Q\db,
    \end{align*}
    where $P:W^k_{-R,-R}(\Lambda^{0,2}Y)\longrightarrow \mathcal{H}^{0,2}_{-R,-R}=0$ by \Cref{cor:H02=0}. Thus
    \begin{align*}
        \kappa=(P+\db Q+Q\db)\kappa=\db (Q\kappa)=:\db \alpha_R,
    \end{align*}
    where $\alpha_R:=Q\kappa\in \bigcap_{k\in\ZZ}W^k_{-R,-R}(\Lambda^{0,1}Y)$, i.e. $e^{R|h|}\alpha_R\in \bigcap_{k\in \ZZ}W^k(\{|h|>H_0\})$. The bounded geometry of $Y$ and Sobolev embedding gives $W^k(Y)\hookrightarrow C^{k-2}(Y)$, hence
    \begin{align*}
        \sup_{|h|>H_0} \left|\nabla^k \left(e^{R|h|}\alpha_R\right)\right|<\infty,\qquad \forall k\ge 0.
    \end{align*}
    By induction on $k$, we can prove $\nabla^k(e^{-ah})=e^{-ah}\cdot P_k(\nabla h,\cdots, \nabla^k h)$, where $P_k$ is a polynomial. Since $|\nabla^k h|\le C_k$ for any $k\ge 1$, $|\nabla^k(e^{-R|h|})|\le C_k e^{-R|h|}$ for any $k\ge 0$. Thus
    \begin{align*}
        |\nabla^k\alpha_R|=\left|\nabla^k \left(e^{-R|h|}\cdot e^{R|h|}\alpha_R\right)\right|\le C_k e^{-R|h|},\quad\forall k\ge 0.
    \end{align*}
\end{proof}

\begin{proposition}\label{prop:exist-holomorphic-structure}
    Let $(L,\tau)$ be a compact supported line bundle on $Y$. For any $R>0$, there exists a integrable holomorphic structure $\db_L$ on $L$ such that on $\{|h|>H_0\}$,
    \begin{align*}
        \db_L(f\otimes\tau)=\left(\db f+A_L\wedge f\right)\otimes \tau,\qquad |\nabla^j A_L|\le C_j e^{-R|h|},\quad\forall j\ge0.
    \end{align*}
    Consequently, $(L,\db_L,\tau)$ is asymptotically trivial.
\end{proposition}
\begin{proof}
    Since the space of $(0,1)$-connections is an affine space, take a smooth $(0,1)$-connection $\db_0$ on $L$ by partition of unity such that
    $\db_0(f\otimes\tau)=\db f\otimes\tau$ on $\{|h|> H_0\}$. Let $\kappa:=\db_0^2\in C^\infty(\Lambda^{0,2}Y\otimes\End L)\simeq C^\infty(\Lambda^{0,2}Y)$. Since $\db_0|_{\{|h|>H_0\}}=\db$, $\kappa|_{\{|h|>H_0\}}\equiv0$. Thus $\kappa\in C^\infty_c(\Lambda^{0,2}Y)$. By \Cref{cor:solve-db-equation}, there exists $\alpha\in C^\infty(\Lambda^{0,1}Y)\simeq C^\infty(\Lambda^{0,1}Y\otimes\End L)$ such that
    \begin{align*}
        \db\alpha=-\kappa,\qquad |\nabla^j\alpha|\le C_j e^{-R|h|}.
    \end{align*}

    Let $\db_L:=\db_0+\alpha$, then $\db_L$ is also a $(0,1)$-connection on $L$, and
    \begin{align*}
        \db_L^2=\db_0^2+\db\alpha+\alpha\wedge\alpha=\kappa+\db\alpha=0,
    \end{align*}
    i.e. $\db_L$ is integrable.
    
\end{proof}

\subsection{Existence of the global section}
We first prove a rigidity lemma which says any holomorphic section with exponential decay on the positive end $\{h>H\}$ must vanish. Note that such rigidity only holds for the positive end if we choose $\Delta h=c>0$.
\begin{lemma}\label{lem:rigidity-positive-end}
    Let $\mathcal{L}\to\{h>H_1\}$ be a holomorphic line bundle on the positive end for some $H_1\in\RR$. Let $h$ be a Hermitian metric on $\mathcal{L}$, and $s\in H^0(\mathcal{L})$ be its holomorphic section. If
    \begin{align*}
        |\ii\Lambda_\omega F_h|\le M,\qquad |s|_h\le Ce^{-a h},\qquad a> \frac{M}{c_h},
    \end{align*}
    where $\Delta h\equiv c_h>0$.
    
    Then there exists $H_2>H_1$ such that $s|_{\{h>H_2\}}\equiv0$. In particular, if $s$ is the restriction of a holomorphic section on $Y$, then $s\equiv0$ on $Y$.
\end{lemma}
\begin{proof}
    Assume $s\not\equiv0$. Let $D:=(s=0)$ be the induced effective divisor. Then the Poincare--Lelong formula gives
    \begin{align*}
        \ii\dd\db\log|s|_h=\pi[D]-\frac{\ii}{2}F_h
    \end{align*}
    in the current sense. Then 
    \begin{align*}
        \Delta\log|s|_h=2\ii\Lambda_\omega\dd\db\log|s|_h=2\pi\Lambda_\omega[D]-\ii\Lambda_\omega F_h,
    \end{align*}
    where for any $\phi\ge0\in C^\infty_c$,
    \begin{align*}
        \langle \Lambda_\omega[D],\phi\rangle:=\int_D \phi\; \omega\ge 0.
    \end{align*}
    Hence we have $\Delta\log|s|_h\ge -M$ in the distribution sense.

    Let $u:=\log|s|_h+(M/c_h)h$, then $\Delta u\ge 0$. Moreover,
    \begin{align*}
        u\le \log C-(a-\frac{M}{c_h})h\to -\infty,\qquad \text{as } h\to+\infty.
    \end{align*}
    Thus we can assume $u\le 0$ for $h\ge H_2>H_1$.
    Since
    \begin{align*}
        \Delta e^{-\eta h}=e^{-\eta h}\left(-\eta\Delta h+2\eta^2|\dd h|^2\right)=e^{-\eta h}\left(-\eta c_h+2\eta^2|\dd h|^2\right),
    \end{align*}
    we take $0<\eta<c_h\cdot(\sup_Y|d h|^2)^{-1}$, then $\Delta e^{-\eta h}\le 0$.

    For any $N>1$, since $u\to -\infty$, there exists $H>H_2$ such that $u|_{h=H}\le -N$. Define
    \begin{align*}
        u_N:=N\left(e^{-\eta(h-H_2)}-1\right).
    \end{align*}
    We have
    \begin{align*}
        \Delta u_N\le 0\le \Delta u,\qquad u_N|_{h=H_2}\equiv 0\ge u,\qquad u_N|_{h=H}>-N\ge u.
    \end{align*}
    By maximal principle, for any $y\in h^{-1}\left([H_2,H]\right)$,
    \begin{align*}
        u(y)\le u_N(y)=N\left(e^{-\eta(h-H_2)}-1\right).
    \end{align*}
    Let $N,H\to +\infty$, then $u\equiv -\infty$ on $\{h>H_2\}$, i.e. $s\equiv 0$.

    If $s$ is restriction of a holomorphic section on $Y$, since $Y$ is connected, then $s\equiv0$ on $Y$ by the identity theorem for holomorphic functions.
\end{proof}
\begin{remark}
    We don't say $s|_{\{h>H_1\}}\equiv0$ since we haven't proved the region $\{h>H_1\}$ is connected. In fact, we can prove such region is connected by the maximal principle for $\Delta h>0$. In addition, there exists an example that $h$ is a proper function on the standard Hopf surface satisfying $h\circ T=h+1$ and $\Delta h>0$, while $\{h<H\}$ is not connected.
\end{remark}

Since $K_Y=\pi^*K_X$, then $M_K:=\sup |\ii\Lambda_\omega F_{h_K}|<\infty$, where $h_K$ is the Hermitian metric on $K_Y$ induced by $\omega$. Let
\begin{align}\label{eqn:a0}
    a_0:=c_h^{-1}(M_K+1)+1.
\end{align}
\begin{proposition}\label{prop:h02=0}
    Let $a\ge a_0$ in \eqref{eqn:a0}, $b>0$ and $(\mathcal{L},\tau)$ be an asymptotically trivial line bundle. 
    Then
    \begin{align*}
        H^{0,2}_{a,b}(Y,\mathcal{L})=0.
    \end{align*}
\end{proposition}
\begin{proof}
    By weighted duality \Cref{thm:serre}, $H^{0,2}_{a,b}(Y,\mathcal{L})^*\simeq H^{2,0}_{-a,-b}(Y,\mathcal{L}^*)\simeq \mathcal{H}^{2,0}_{-a,-b}(Y,\mathcal{L}^*)$. For any $s\in \mathcal{H}^{2,0}_{-a,-b}(Y,\mathcal{L}^*)$, $s\in \bigcap_k W^k_{-a,-b}(\Lambda^{2,0}Y\otimes L^*)$ and $\db_{L^*}s=0$. The Sobolev embedding gives
    $|s|\le Ce^{-ah}$ for $h>0$.

    Consider the holomorphic line bundle $\mathcal{K}_Y\otimes \mathcal L^*$ and its Hermitian metric $h:=h_K\otimes h_L^*$. Since $(\mathcal{L},\tau)$ is asymptotically trivial, its curvature converges to zero at infinity. Then there exists $H_1>0$ such that $|\ii\Lambda_\omega F_h|\le M_K+1$ for $h>H_1$. $\db_{L^*}s=0$ means $s\in H^0(Y,\mathcal{K}_Y\otimes\mathcal{L}^*)$. Since $a\ge a_0>c_h^{-1}(M_K+1)$, \Cref{lem:rigidity-positive-end} gives $s\equiv0$.
    
\end{proof}

\begin{proposition}\label{prop:chi-OY}
    For any $a,b>0$, we have
    \begin{align*}
        H^{0,0}_{a,b}(Y,\OO_Y)=\CC,\qquad H^{0,1}_{a,b}(Y,\OO_Y)=0,\qquad H^{0,2}_{a,b}(Y,\OO_Y)=0.
    \end{align*}
    In particular,
    \begin{align*}
        \chi_{a,b}(\OO_Y)=1.
    \end{align*}
\end{proposition}
\begin{proof}
    By \Cref{lem:H20=0}, $H^{0,0}_{a,b}(Y,\OO_Y)\subseteq H^{0,0}_{R,R}(Y,\OO_Y)= \CC$ for $R\ge \max\{a,b\}$. It is also easy to check $\CC\subseteq H^{0,0}_{a,b}(Y,\OO_Y)$ since $a,b>0$. Hence $H^{0,0}_{a,b}(Y,\OO_Y)=\CC$. \Cref{cor:H02=0} gives $H^{0,2}_{a,b}(Y,\OO_Y)=0$. Thus it suffices to consider $H^{0,1}_{a,b}(Y,\OO_Y)$.

    For any $u\in \mathcal{H}^{0,1}_{a,b}(Y,\OO_Y)$, $u\in \bigcap_k W^k_{a,b}(\Lambda^{0,1}Y)$ and $\db u=0$. Take $\chi_+\in C^\infty(Y,\RR)$ such that $\chi_+|_{\{h\ge 1\}}\equiv 1$ and $\chi_+|_{\{h\le -1\}}\equiv 0$. Let $\chi_-:=1-\chi_+$, then $\chi_++\chi_-=1$. Consider
    \begin{align*}
        \kappa:=\db(\chi_+u)=\db\chi_+\wedge u\in C^\infty_c(\Lambda^{0,2}Y).
    \end{align*}
    Let $R:=a+b+1>0$. By \Cref{cor:solve-db-equation}, there exists $\alpha\in \bigcap_k W^k_{-R,-R}(\Lambda^{0,1}Y)$ such that $\db\alpha=\kappa$. Let
    \begin{align*}
        u_+:=\chi_+u-\alpha,\qquad u_-:=\chi_-u+\alpha.
    \end{align*}
    Then
    \begin{align*}
        u_++u_-=u,\qquad \db u_+=0,\qquad \db u_-=\db u-\db u_+=0.
    \end{align*}
    Since $u_+=u-\alpha$ on $\{h\ge 1\}$ and $u_+=-\alpha$, $u_+\in \bigcap_k W^k_{a,-a}(\Lambda^{0,1}Y)$. \Cref{prop:period-inverse} gives
    \begin{align*}
        Q_a:W^k_{a,-a}(\Lambda^{0,1}Y)\longrightarrow W^{k+1}_{a,-a}(\Lambda^{0,0}Y),\qquad \db Q_a+Q_a\db=\Id.
    \end{align*}
    Let $f_+:=Q_a u_+\in\bigcap_k W^k_{a,-a}(\Lambda^{0,0}Y)$, then
    \begin{align*}
        u_+=(\db Q_a+Q_a\db)u_+=\db f_+. 
    \end{align*}
    Similarly, $u_-\in \bigcap_k W^k_{-b,b}(\Lambda^{0,1}Y)$, $f_-:=Q_{-b}u_-\in\bigcap_k W^k_{-b,b}(\Lambda^{0,0}Y)$ and $u_-=\db f_-$.

    Let $f:=f_++f_-\in \bigcap_k W^k_{a,b}(\Lambda^{0,0}Y)$, then $u=\db f$, hence $u=0\in\mathcal{H}^{0,1}_{a,b}(Y,\OO_Y)$.
\end{proof}

\begin{corollary}\label{cor:exist-global-section}
    Let $a\ge a_0$ in \eqref{eqn:a0}, $b>0$ and $(\mathcal{L},\tau)$ be an asymptotically trivial line bundle satisfying $c_1^2(L,\tau)=c_1(L,\tau)\cdot K_Y$.
    Then
    \begin{align*}
        H^{0,0}_{a,b}(Y,\mathcal{L})\neq 0.
    \end{align*}
    In particular, there exists nontrivial global section $s\in H^0(Y,\mathcal{L})$.
\end{corollary}
\begin{proof}
    By the weighted index theorem \Cref{thm:weighted-index} and \Cref{prop:chi-OY},
    \begin{align*}
        \chi_{a,b}(\mathcal{L})=\chi_{a,b}(\OO_Y)=1.
    \end{align*}
    By \Cref{prop:h02=0}, $H^{0,2}_{a,b}(Y,\mathcal{L})=0$. Then
    \begin{align*}
        \dim H^{0,0}_{a,b}(Y,\mathcal{L})=1+\dim H^{0,1}_{a,b}(Y,\mathcal{L})\ge 1.
    \end{align*}
    Hence $H^{0,0}_{a,b}(Y,\mathcal{L})\neq0$.
\end{proof}

\subsection{Asymptotic behaviour of the section}
\begin{proposition}\label{prop:asymp-constant}
    Let $a,b>0$ and $R>\max\{a,b\}+1$. Let $(\mathcal{L},\tau)$ be an asymptotically trivial line bundle satisfying
    \begin{align}\label{eqn:R}
        \db_L(f\otimes\tau)=(\db f+A_L\wedge f)\otimes\tau,\qquad |\nabla^j A_L|\le C_j e^{-R|h|},\quad\forall j\ge 0.
    \end{align}
    Then for any $s\in H^{0,0}_{a,b}(Y,\mathcal{L})$, there exist constants $c_\pm\in \CC$ such that
    \begin{align*}
        s=\begin{cases}
            \left(c_++O(e^{-|h|})\right)\tau_+,& h\to+\infty,\\
            \left(c_-+O(e^{-|h|})\right)\tau_-,& h\to-\infty.
        \end{cases}
    \end{align*}
\end{proposition}
\begin{proof}
    Take a cutoff function $\chi_+$ such that $\chi_+|_{\{h\ge H_0+1\}}\equiv 1$ and $\chi_+|_{\{h\le H_0\}}\equiv 0$, where $\tau\in C^\infty(\{|h|>H_0\},L\setminus\{0\})$. Let $s=f_+\tau_+$ and $u_+:=\chi_+f_+\in C^\infty(Y,\CC)$. Since $\db_Ls=0$, $\db f_+=-A_L f_+$. Thus
    \begin{align*}
        \alpha_+:=\db u_+=\db(\chi_+f_+)=f_+\db\chi_+-\chi_+ A_L f_+,
    \end{align*}
    where $f_+\db\chi_+$ is compact supported. Since $|\nabla^j A_L|\le C_j e^{-R|h|}$ and $|\nabla^j f_+|\le C_j e^{ah}$, $R>a+1$ implies $\alpha_+\in \bigcap_k W^k_{-1,1}(\Lambda^{0,1}Y)$. Recall that \Cref{prop:period-inverse} gives
    \begin{align*}
        Q_{-1}:W^k_{-1,1}(\Lambda^{0,1}Y)\longrightarrow W^{k+1}_{-1,1}(\Lambda^{0,0}Y),\qquad \db Q_{-1}+Q_{-1}\db=\Id.
    \end{align*}
    Thus
    \begin{align*}
        \alpha_+=(\db Q_{-1}+Q_{-1}\db)\alpha_+=\db(Q_{-1}\alpha_+)=:\db v_+,
    \end{align*}
    where $v_+:=Q_{-1}\alpha_+\in \bigcap_k W^k_{-1,1}(\Lambda^{0,0}Y)$ satisfies $\db v_+=\alpha_+$. Then $\db(\chi_+f_+-v_+)=0$ and $\chi_+f_+-v_+\in \bigcap_k W^k_{a,1}(\Lambda^{0,0}Y)$. Hence $\chi_+f_+-v_+\in H^{0,0}_{a,1}(Y,\OO_Y)=\CC$. Then there exists a constant $c_+\in \CC$ such that $\chi_+f_+=c_++v_+$. Since $v_+\in \bigcap_k W^k_{-1,1}(\Lambda^{0,0}Y)$, $v_+=O(e^{-h})$ as $h\to +\infty$. We can prove the $h\to-\infty$ case by same arguments.
\end{proof}

\begin{proposition}\label{prop:c-=0}
    Let $a\ge a_0$ in \eqref{eqn:a0}, $b>0$ and $R>\max\{a,b\}+1$ in \eqref{eqn:R}. Let $(\mathcal{L},\tau)$ be an asymptotically trivial line bundle satisfying $c_1^2(L,\tau)=c_1(L,\tau)\cdot K_Y<0$.    
    
    Then for any $s\neq 0\in H^{0,0}_{a,b}(Y,\mathcal{L})$,
    \begin{align*}
        c_+\neq0\qquad c_-=0.
    \end{align*}
    Consequently, the map
    \begin{align*}
        c_+: H^{0,0}_{a,b}(Y,\mathcal{L})&\longrightarrow \CC,\\
        s&\longmapsto c_+(s)
    \end{align*}
    is isomorphism.

    Moreover, $D$ is noncompact.
\end{proposition}
\begin{proof}
    If $c_+=0$, then $s=O(e^{-|h|})\tau_+$ as $h\to+\infty$, hence $|s|\le Ce^{-h}$ for $h>0$. Since $(\mathcal{L},\tau)$ is asymptotically trivial, $|\ii\Lambda_\omega F_h|\to 0$ as $h\to+\infty$. Then there exists $H_1>0$ such that $|\ii\Lambda_\omega F_h|< c_h$ for $h>H_1$. Thus \Cref{lem:rigidity-positive-end} gives $s\equiv0$, which contradicts with $s\neq 0$. Therefore $c_+\neq 0$.

    By \Cref{cor:exist-global-section}, there exists $s\neq0\in H^{0,0}_{a,b}(Y,\mathcal{L})$. Then $c_+(s)\neq 0$. Since $c_+$ is linear on $s$, $c_+$ is surjective. Since $c_+=0$ implies $s\equiv0$, $c_+$ is also injective. Therefore $c_+$ is an isomorphism.

    If $c_-\neq0$, then $D=(s=0)$ is compact. Since $D$ is compact, $\pi_*D\subseteq X$ is an effective divisor by \Cref{prop:push-divisor}. Then \Cref{prop:compact-support-projection} and \eqref{eqn:curve-intersection} gives
    \begin{align*}
        c_1(L,\tau)\cdot K_Y=[D]\cdot \pi^*K_X=K_X\cdot \pi_*D\ge 0,
    \end{align*}
    which contradicts with $c_1(L,\tau)\cdot K_Y<0$.
\end{proof}

\section{The topology of the divisor}\label{sec:topology}
We have already constructed sufficiently many asymptotically trivial line bundles $(\mathcal{L},\tau)$ on $Y$ and proved each has  nontrivial global sections $s$ which induce divisors $D:=(s=0)$ on $Y$. \Cref{prop:c-=0} shows $D$ is noncompact and $\supp D\subseteq\{h\le H_D\}$. Since $D$ is noncompact, we cannot project $D$ to $X$ directly to get divisors on $X$. In this section, we will prove $D=D_1+D_2+\cdots$ is an infinite sum of irreducible components, and each $D_i\subseteq Y$ is a rational curve on $Y$. Actually, the compactness of $D_i$ is important, and the rationality is not necessary.

Let $B\subseteq D$ be a reduced irreducible component, and $\nu:\widetilde B\to B$ be its normalization. We divided the proof into three steps:
\begin{enumerate}
    \item We prove the topological genus of $\B$ is zero by showing there exists no $L^2$ holomorphic $1$-form on $\B$ (\Cref{cor:gB=0});
    \item We prove $\B$ is simply-connected by showing any simple closed curve bounds a disk, which is a compact surface with boundary of genus $0$ (\Cref{cor:simple-connected});
    \item We rule out the possibility of $\B\simeq \CC$ and $\mathbb D$, hence we have $\B\simeq \mathbb P^1$, i.e. $B$ is a rational curve (\Cref{cor:rational-curves}). 
\end{enumerate}
All of these three contradictions follow from the weighted index theory.
\subsection{Topological genus of the divisor}
Since $\nu:\B\to B$ is the normalization, $\B$ is a smooth connected Riemann surface.
\begin{definition}
    Define the \textbf{topological genus} $g(R)\in \ZZ_{\ge 0}\cup \{\infty\}$ of a connected Riemann surface $R$ (possibly noncompact) by
    \begin{align*}
        g(R):=\sup\{g(K):K\subseteq R \text{ compact connected subsurface with smooth boundary}\}.
    \end{align*}
\end{definition}

\begin{lemma}\label{lem:genus-1-form}
    Let $(R,\omega_R)$ be a connected Riemann surface with a Hermitian metric. If $g(R)>0$, then
    \begin{align*}
        H^0_{L^2}(R,\mathcal{K}_R):=\left\{\eta\in L^2(K_R):\text{ holomorphic }1\text{-form on }R\right\}\neq0.
    \end{align*}
\end{lemma}
\begin{proof}
    Since $g(R)>0$, there exists a compact connected subsurface $K\subseteq R$ with smooth boundary such that $g(K)>0$. By the classification of compact oriented surface, $K$ is diffeomorphic to a closed surface with genus $g(K)$ deleting finite disks. Hence there exist smooth embedding simple closed curve $\gamma_1,\gamma_2\subseteq K\subseteq R$ such that $\gamma_1\cap\gamma_2=\{p_0\}\subseteq R$.

    In the tubular neighborhood $N_i\simeq S^1\times (-1,1)\subseteq R$ of $\gamma_i$, let $\nu_i\in (-1,1)$ be its normal coordinate. Take a smooth function $\rho\in C^\infty_c((-1,1))$ such that $\int_{-1}^1\rho(\nu)d\nu=1$. Then
    \begin{align*}
        \alpha:=\rho(\nu_1)d\nu_1\in A^1_c(R,\RR),\quad \beta:=\rho(\nu_2)d\nu_2\in A^1_c(R,\RR),\quad d\alpha=d\beta=0,\quad \int_R \alpha\wedge\beta=1.
    \end{align*}

    Consider the Hilbert space
    \begin{align*}
        A^1_{L^2}(R,\RR):=\overline{\left\{\eta\in A^1(R,\RR):\eta\in L^2\right\}}^{L^2},
    \end{align*}
    and its closed subspace
    \begin{align*}
        V:=\overline{\{d\phi:\phi\in C^\infty_c(R,\RR)\}}^{{L^2}}\subseteq A^1_{L^2}(R,\RR).
    \end{align*}
    Let $P_V:A^1_{L^2}(R,\RR)\to V$ be the orthogonal projection. Then $u:=\alpha-P_V\alpha\in V^\perp$. Since $d\alpha=0$ and $P_V\alpha$ is the $L^2$-limit of $d\phi_i$, $du=0$ in the distribution sense. Since $u\in V^\perp$, i.e. $\langle u,d\phi\rangle_{L^2}=0$ for any $\phi\in C^\infty_c(R,\RR)$, $d^*u=0$ in the distribution sense. Hence $(d+d^*)u=0$ in the distribution sense. By the elliptic regularity, $u$ is a smooth harmonic $1$-form on $R$.

    For any $\phi\in C^\infty_c(R,\RR)$, since $d\beta=0$,
    \begin{align*}
        \int_R d\phi\wedge \beta=\int_R d(\phi\beta)=0.
    \end{align*}
    Since $\beta\in A^1_c(R,\RR)\subseteq A^1_{L^2}(R,\RR)$, $v\mapsto \int_R v\wedge \beta$ vanishes on $V$. Thus
    \begin{align*}
        \int_R u\wedge \beta=\int_R (\alpha-P_V\alpha)\wedge \beta=\int_R\alpha\wedge\beta=1\neq 0,
    \end{align*}
    hence $u\neq 0$.

    Define $\eta:=u+\ii*u$. In the local coordinate $z=x+\ii y$, $*dx=dy$ and $*dy=-dx$. Assume $u=Pdx+Qdy$, then
    \begin{align*}
        \eta=Pdx+Qdy+\ii(Pdy-Qdx)=(P-\ii Q)dz\in A^{1,0}(R).
    \end{align*}
    $du=d^*u=0$ implies $\dd_xQ=\dd_yP$ and $\dd_xP+\dd_y Q=0$, i.e. $P-\ii Q$ is holomorphic. $\|\eta\|^2_{L^2}=2\|u\|^2_{L^2}<\infty$ and $u\neq0$ gives
    \begin{align*}
        \eta\in H^0_{L^2}(R,\mathcal{K}_R)\neq 0.
    \end{align*}
\end{proof}
\begin{remark}\label{rem:conformal-invariant}
    Since $\dim_\CC R=1$, any two Hermitian metrics $\omega_R$ are conformal. The $L^2$ norm of $1$-form on real surface is conformally invariant: if $g=e^{2u}\widehat g$, then
    \begin{align*}
        |\eta|^2_g dV_g=e^{-2u}|\eta|^2_{\widehat g}e^{nu}dV_{\widehat g}=|\eta|^2_{\widehat g}dV_{\widehat g}.
    \end{align*}
    Hence the $L^2$ norm of $1$-form is independent on the choice of Hermitian metrics.
\end{remark}

Assume there exists $\eta\neq 0\in H^0_{L^2}(\B,\mathcal{K}_{\B})$. The normalization $\nu:\B\to B$ and the inclusion $i:B\hookrightarrow Y$ gives $f:=i\circ \nu:\B\to Y$. Then $J_\eta:=f_*\eta$ is a $(2,1)$-current on $Y$:
\begin{align*}
    J_\eta(\phi):=\int_R\eta\wedge f^*\phi,\qquad\forall\phi\in C^\infty_c(\Lambda^{0,1}Y).
\end{align*}
Moreover, $J_\eta$ is closed: for any $\phi\in C^\infty_c(Y)$,
\begin{align}\label{eqn:db-Ceta=0}
    \langle\db J_\eta,\phi\rangle=\pm \langle J_\eta,\db \phi\rangle=\pm \int_R\eta\wedge \db(f^*\phi)=\pm\int_R\db \eta\wedge f^*\phi=0.
\end{align}

Since $\supp D\subseteq \{h\le H_D\}$, $J_\eta=0$ on $\{h>H_D\}$.
If we can futher show some estimates on the current $J_\eta$ in the negative end $(h\to -\infty)$, then we can show $J_\eta\in W^{-4}_{-\beta,\beta}(\Lambda^{2,1}Y)$. Thus we can apply the weighted index theory in \Cref{sec:weighted-index-theory}.

For futher applications, we generalize this observation a little.
\begin{lemma}\label{lem:mass-area}
    Let $(\mathcal{F},\tau_F)$ be an asymptotically trivial line bundle on $Y$, and $\eta\in H^0(\B,\mathcal{K}_{\B}\otimes f^*\mathcal{F})$ be a $f^*\mathcal{F}$-valued holomorphic $1$-form. Define a $F$-valued $(2,1)$-current $J_\eta$ as follows:
    \begin{align*}
        \langle J_\eta,\phi\rangle:=\int_R \eta\wedge f^*\phi,\qquad \forall\phi\in C^\infty_c(\Lambda^{0,1}Y\otimes F^*).
    \end{align*}
    Then $\db_F J_\eta=0$. If $\eta\in L^2$, then  for any open subset $V\subseteq Y$,
    \begin{align*}
        \mathrm{Mass}(J_\eta;V)\le C\|\eta\|_{L^2} \operatorname{Area}(B\cap V)^{\frac12},
    \end{align*}
    where $\mathrm{Mass}(J;V):=\sup\left\{|\langle J,\phi\rangle|:\phi\in C^\infty_c(V,\Lambda^{0,1}V\otimes F^*), \sup_V|\phi|\le 1\right\}$. 
\end{lemma}
\begin{proof}
    By a similar computation to \eqref{eqn:db-Ceta=0}, $\db_F J_\eta=0$. Since $\sup_V\phi\le 1$, we have $|\eta\wedge f^*\phi|\le C|\eta|\cdot |df| dV_R$ pointwise. Thus for any $\phi\in C^\infty_c(V)$,
    \begin{align*}
        \langle J_\eta,\phi\rangle=\int_{f^{-1}(V)}\eta\wedge f^*\phi\le C\int_{f^{-1}(V)}|\eta|\cdot|df| dV_R\le C\|\eta\|_{L^2}\left(\int_{f^{-1}(V)}|df|^2 dV_R\right)^{\frac{1}{2}}.
    \end{align*}
    Let $\{e_1,e_2\}$ be a local orthonormal basis of $f^{-1}(V)$ satisfying $e_2=J_Be_1$. Since $f:\B\to Y$ is holomorphic, $J_Y df(e_1)=df(J_B e_1)=df(e_2)$. Thus
    \begin{align*}
        |df|^2=|df(e_1)|^2+|df(e_2)|^2=2|df(e_1)|^2,\quad Jf=|df(e_1)\wedge df(e_2)|=|df(e_1)|^2.
    \end{align*}
    Hence
    \begin{align}\label{eqn:energy-area-identity}
        \int_{f^{-1}(V)}|df|^2 dV_R=2\int_{f^{-1}(V)}Jf \; dV_R=2\int_{f^{-1}(V)}f^*\omega=2\operatorname{Area}(B\cap V),
    \end{align}
    which is called energy-area identity for holomorphic curves.
\end{proof}

\begin{lemma}\label{lem:mass-weighted-w-4}
    Let $(\mathcal{F},\tau_F)$ be an asymptotically trivial line bundle on $Y$, and $J$ be a zero-order $F$-valued $(2,1)$-current. Let $Y_l:=h^{-1}([-(l+1),-l])$ for $l\ge 0$.
    
    If there exist constants $C_J>0$ and $\mu_J>0$ such that
    \begin{align*}
        \supp J\subseteq\{h\le H_J\},\qquad \operatorname{Mass}(J;Y_l)\le C_J e^{\mu l}.
    \end{align*}
    Then for any $\beta>\mu$,
    \begin{align*}
        J\in W^{-4}_{-\beta,\beta}(\Lambda^{2,1}Y\otimes F).
    \end{align*}
\end{lemma}
\begin{proof}
    The bounded geometry of $Y$ and Sobolev embedding $(4>\frac{n}{p}=2)$ gives uniform $\|\phi\|_{C^0}\le C\|\phi\|_{W^4}$. For any $\phi\in C^\infty_c(Y\otimes F^*)$, $\|e^{\beta h}\phi\|_{W^4}(Y_l)\le C_\beta e^{-\beta l}\|\phi\|_{W^4}(Y_l)$. Thus
    \begin{align*}
        \langle e^{\beta h}J,\phi\rangle&=\langle J,e^{\beta h}\phi\rangle\le C_{J,H,\beta}\|\phi\|_{C^0}+\sum_{l=0}^\infty\operatorname{Mass}(J;Y_l)\|e^{\beta h}\phi\|_{C^0(Y_l)}\\
        &\le C_{J,H,\beta}\|\phi\|_{W^4}+C_{J,\beta}\sum_{l=0}^\infty e^{-(\beta-\mu) l}\|\phi\|_{W^4(Y_l)}\\
        &\le C_{J,H,\beta,\mu} \|\phi\|_{W^4(Y)}.
    \end{align*}
    So $e^{\beta h}J\in W^{-4}$, hence $J\in W^{-4}_{-\beta,\beta}$.
\end{proof}

\Cref{lem:mass-area} and \Cref{lem:mass-weighted-w-4} lead us to estimate the area of the divisor. An exponential estimate for $\operatorname{Area}(D\cap Y_l)$ is sufficient for us. We first analyze this locally. 

\begin{proposition}\label{prop:area-D-B1}
    Let $(\mathcal{L},\tau)$ be an asymptotically trivial line bundle, $s\neq0\in H^0(Y,\mathcal{L})$ and $D:=(s=0)\subseteq Y$. Assume $0<r_1<r_2<r_3$ and $r_3>3r_2$. Let $y\in Y$, $z_y:U_y\to \CC^2$ be a local coordinate with $z_y(y)=0$, $z_y(U_y)\supseteq B_{r_3}(0)$ and $C^{-1}\omega\le z_y^*\omega_{\CC^2}\le C\omega$. Denote $B_i(y):=z_y^{-1}(B_{r_i}(0))$. Assume $s=F_y e_y$ for a local holomorphic frame $e_y$ in $B_3(y)$ and
    \begin{align*}
        \log|F_y|\le C_F,\qquad \sup_{B_1(y)}\log|F_y|\ge -M.
    \end{align*}
    Then there exists constant $C=C(r_i,X,\omega)>0$ such that
    \begin{align*}
        \operatorname{Area}(D\cap B_1(y))\le C(C_F+M+1).
    \end{align*}
\end{proposition}
\begin{proof}
    Since $D=(s=0)$ and $s=F_y e_y$, $D\cap B_3(y)=\mathrm{div}(F_y)$. The Poincare--Lelong formula gives
    \begin{align*}
        [\mathrm{div}(F_y)]=\frac{\ii}{2\pi}\dd\db\log|F_y|^2
    \end{align*}
    in the current sense. Take a cutoff function $\chi\in C^\infty_c(B_2(y))$ such that $\chi|_{B_1(y)}\equiv 1$. Thus
    \begin{align*}
        \area(D\cap B_1(y))\le\int_{D\cap B_2(y)}\chi \omega=\frac{\ii}{\pi}\int_{B_2(y)}\log|F_y|\;\dd\db(\chi\omega)\le C\int_{B_2(y)}\big|\log|F_y|\big| dV.
    \end{align*}
    It suffices to estimate $L^1$ bound of $\log|F_y|$. Since $\log|F_y|\le C_F$, we need to estimate its lower bound. Note that $\Delta\log|F_y(z)|\ge 0$ since $F_y$ is holomorphic.

    Take $x\in B_1(y)$ such that $\log|F_y(x)|\ge  -M-1$. Let $v(z):=C_F-\log|F_y(z)|\ge 0$ and $\Delta v\le 0$. Since $r_3>3r_2$, $B_{r_2}(0)\subseteq B_{r_1+r_2}(x)\subseteq B_{r_3}(0)$. Thus the mean value inequality for the super harmonic function $v$ gives
    \begin{align*}
        \int_{B_{r_2}(0)}v\le \int_{B_{r_1+r_2}(x)}v\le \vol(B_{r_1+r_2}(x)) v(x)\le C(C_F+M+1).
    \end{align*}
    Since $\log|F_y|=C_F-v$, $\big|\log|F_y|\big|\le C_F+v$. Hence
    \begin{align*}
        \area(D\cap B_1(y))\le C\int_{B_2(y)}\big|\log|F_y|\big| dV\le C(C_F+M+1).
    \end{align*}
\end{proof}

Thus the local area estimate reduces to $\log|F_y|\le C_F$ and $\sup_{B_1(y)}\log|F_y|\ge -M$. The first one is easier, since \Cref{prop:c-=0} gives $s\to c_\pm\tau_\pm$ as $h\to\pm\infty$, thus $|s|_{h_L}\le C_s$. Then it suffices to estimate the local holomorphic frame $e_y$.

\begin{lemma}\label{lem:cauchy-green}
    Let $B_r:=\{z\in\CC:|z|<r\}$. Define the Cauchy--Green transform for $f\in L^1(B_r)$
    \begin{align*}
        Tf(z):=\frac{1}{2\pi\ii}\int_{B_r}\frac{f(\zeta)}{\zeta-z}d\zeta\wedge d\bar\zeta=\frac{1}{\pi}\int_{B_r}\frac{f(\zeta)}{z-\zeta}dA_\zeta.
    \end{align*}
    Then
    \begin{enumerate}
        \item $Tf\in L^1(B_r)$ and $\|Tf\|_{L^1}\le 4r\|f\|_{L^1}$.
        \item $\db_z(Tf)=f$ in the distribution sense.
        \item If $f\in L^\infty$, then $\|Tf\|_{L^\infty}\le 4r\|f\|_{L^\infty}$.
        \item If $f\in L^2$, then $Tf\in W^{1}$ and $\|Tf\|_{W^{1}}\le C_{r}\|f\|_{L^2}$.
        \item If $f\in C^\infty(U)$ for some $U\subseteq B_r$, then $Tf\in C^\infty(U)$.
    \end{enumerate}
\end{lemma}

\begin{proof}
Let $\widetilde f$ denote the extension of $f$ by zero outside $B_r$.

For (i) and (iii), note that
\begin{align*}
    \sup_{z\in B_r}
\frac{1}{\pi}\int_{B_r}\frac{dA_\zeta}{|z-\zeta|}
\le \frac1\pi\int_{B_{2r}}\frac{dA_\zeta}{|\zeta|}=4r.
\end{align*}
The $L^1$ estimate follows by Fubini's theorem, and the $L^\infty$ estimate follows directly.

For (ii), recall the distributional identity
\begin{align*}
    \db\left(\frac1{\pi z}\right)=\delta_0.
\end{align*}
Since $Tf=(\pi z)^{-1}*\widetilde f$,
we obtain $\bar\partial(Tf)=f$ in $B_r$.

For (iv), \cite[Theorem 4.3.10, eq.(4.21)]{Cauchy} gives $\|\dd_zTf\|_{L^2(B_r)}=\|S\widetilde f\|_{L^2(B_r)}\le \|S\widetilde f\|_{L^2(\CC)}=\|f\|_{L^2}$, where $S$ is Beurling transform.
Young' inequality gives
\begin{align*}
    \|Tf\|_{L^2(B_r)}=\left\|\frac{\mathbf 1_{B_{2r}}}{\pi z}*\widetilde{f}\right\|_{L^2(B_r)}\le \left\|\frac{\mathbf 1_{B_{2r}}}{\pi z}\right\|_{L^1}\cdot \|\widetilde f\|_{L^2}=4r\|f\|_{L^2}.
\end{align*}
Thus $\|Tf\|_{W^1}\le 4(r+1)\|f\|_{L^2}$.

Finally, (v) follows from the elliptic regularity: since $\db_z(Tf)=f$ and $f$ is smooth on $U$, so is $Tf$.
\end{proof}

\begin{proposition}\label{prop:db-u-AL}
 Let $(\mathcal{L},\tau)$ be an asymptotically trivial line bundle. For any $y\in Y$, $z_y:U_y\to \CC^2$ be a local coordinate with $z_y(y)=0$, $z_y(U_y)\supseteq P\Supset B_{r_3}(0^2)$ for some polydisk $P=B_r(0)\times B_r(0)$ and $C^{-1}\omega\le z_y^*\omega_{\CC^2}\le C\omega$. Denote $P_y:=z_y^{-1}(P)$ and $B_3(y):=z_y^{-1}(B_{r_3}(0))$.
 
 Then there exists constants $C_g=C_g(r,C)>0$ and $H_L=H_L(\mathcal{L},\tau)>0$ such that for any $P_y\subseteq \{h\le -H_L\}$, there exists a smooth function $u_y\in C^\infty(B_3(y))$ such that
 \begin{align*}
     \db u_y=A_L,\qquad \|u_y\|_{L^\infty(B_3(y))}\le C_g,
 \end{align*}
 where $\db_L=\db+A_L\wedge$. In particular, $e_y:=e^{-u_y}\tau_-$ is a holomorphic frame. 
\end{proposition}
\begin{proof}
    In the local coordinate, $A_L=a_1d\bar z_1+a_2d\bar z_2$. $\db_L^2=0$ implies $\db A_L=0$, i.e. $\db_1a_2=\db_2a_1$. Let $P=B_r(0)\times B_r(0)\supseteq P'=B_{r'}(0)\times B_{r'}(0)\supseteq B_{r_3}(0)$ for $r'<r$.
    
    Let $T_j$ be the Cauchy--Green operator for $z_j$ on $B_r(0)$:
    \begin{align*}
        T_1f:=T(f(-,z_2)),\quad T_2f:=T(f(z_1,-)),\quad \db_1(T_1f)=\db_2(T_2f)=f.
    \end{align*}
    \Cref{lem:cauchy-green} gives $\|T_jf\|_{L^\infty(P')}\le C\|f\|_{L^\infty(P)}$.

    Take $v:=T_1a_1\in C^\infty$, then $\db_1v=a_1$ and $\db_2v=a_2-b_2$, where $b_2:=a_2-\db_2v$. Note that
    \begin{align*}
        \db_1b_2=\db_1a_2-\db_1\db_2T_1a_1=\db_1a_2-\db_2(\db_1T_1a_1)=\db_1a_2-\db_2a_1=0,
    \end{align*}
    i.e. $b_2$ is holomorphic with respect to $z_1$. Let $u:=v+T_2b_2$, then
    \begin{align*}
        \db_1u=\db_1v+T_2(\db_1b_2)=a_1,\quad\db_2u=\db_2v+\db_2T_2b_2=a_2-b_2+b_2=a_2,
    \end{align*}
    i.e. $\db u=A_L$. Moreover,
    \begin{align*}
        \|u\|_{L^\infty}\le \|v\|_{L^\infty}+\|T_2b_2\|_{L^\infty}\le C(\|a_1\|_{L^\infty}+\|a_2\|_{L^\infty}+\|\db_2a_1\|_{L^\infty})\le C\|A_L\|_{C^1(P_y)}.
    \end{align*}
    Since $|\nabla^jA_L|\le C_je^{-\gamma|h|}$ for any $j\ge0$, there exists $H_L>0$ such that $\|A_L\|_{C^1(P_y)}\le 1$ for $P_y\subseteq \{h\le -H_L\}$. 
\end{proof}

For the estimate $\sup_{B_1(y)}\log|F_y|\ge -M$, which roughly says $|s|_{h_L}$ cannot uniformly decay too rapidly, we will use Hadamard's three circle theorem.
\begin{lemma}[Hadamard three-circle theorem]\label{lem:three-circle}
    Let $f\neq0$ be a holomorphic function on $\overline{B}_{r_3}(0)\subseteq \CC^2$, and $M_f(r):=\sup_{|z|<r}|f(z)|$. Then for any $0<r_1<r_2<r_3$,
    \begin{align*}
        \log M_f(r_2)\le \theta \log M_f(r_1)+(1-\theta)\log M_f(r_3),\quad\theta:=\frac{\log r_3-\log r_2}{\log r_3-\log r_1}\in (0,1).
    \end{align*}
\end{lemma}
\begin{proof}
    By the maximum principle for holomorphic functions, $M_f(r)=\sup_{|z|<r}|f(z)|=\sup_{|z|=r}|f(z)|$. The one dimensional version is the classical Hadamard's theorem. For any $\xi\in\CC^2$ with $|\xi|=1$, consider $f_\xi(z):=f(z\xi)\in\OO(\overline{B}_{r_3})$. The one dimensional version applies to $f_\xi$ gives
    \begin{align*}
        \log\sup_{|z|<r_2}|f(z\xi)|\le \theta\log M_f(r_1)+(1-\theta)\log M_f(r_3).
    \end{align*}
    Then $\log M_f(r_2)=\sup_{|\xi|=1}\log\sup_{|z|<r_2}|f(z\xi)|$ proves the assertion.
\end{proof}

\begin{proposition}\label{prop:area-ceAl}
    Let $(\mathcal{L},\tau)$ be an asymptotically trivial line bundle as in \Cref{prop:c-=0}, $s\neq0\in H^0_{a,b}(Y,\mathcal{L})$ and $D:=(s=0)$. Then there exists $A=A(X,\omega,h)>0$ independent on $(\mathcal{L},s)$ and $C_{g,s}=C(X,\omega,h,L,s)>0$ such that
    \begin{align*}
        \area(D\cap Y_l)\le C_{g,s}e^{Al},
    \end{align*}
    where $Y_l:=h^{-1}([-(l+1),-l])$ for $l\in \ZZ_{>0}$.
\end{proposition}
\begin{proof}
    \textbf{Step 1. Construct equivariant open cover by coordinate charts}

    Take finite many coordinate charts $\psi_\alpha:U_\alpha \to \Omega_\alpha\subseteq \CC^2$ of $X$ evenly covered by $\pi:Y\to X$ and compact subsets $K_\alpha\subseteq U_\alpha$ such that $\inter K_\alpha$ covers $X$. Since $\psi_\alpha(K_\alpha)\subseteq \Omega_\alpha$ is compact, there exists $R>0$ independent on $\alpha$, such that $\overline{B_R(\psi_\alpha(K_\alpha))}\subseteq\Omega_\alpha$. Since the charts are finite, there exists $C_g>0$ such that $C_g^{-1}\omega_X\le \psi_\alpha^*\omega_{\CC^2}\le C_g\omega_X$.

    For any $x\in X$, let $\alpha(x)$ be an assigned index such that $x\in K_{\alpha(x)}$. For any $y\in Y$ with $\pi(y)=x$, let $\widetilde U_y$ be the component of $\pi^{-1}(U_{\alpha(x)})$ which covers $y$. Then translating $\psi_{\alpha(x)}$ gives a coordinate $z_y:\widetilde U_y\to \CC^2$ satisfying
    \begin{align*}
        z_y(y)=0,\quad \overline{B_R(0)}\subseteq z_y(\widetilde U_y),\quad \widetilde U_{T^ky}=T^k\widetilde U_y,\quad z_{T^ky}\circ T^k=z_y,
    \end{align*}
    where the latter two properties follow from the fact that $z_y$ is constructed by lifting $\psi_{\alpha(x)}$ and $x=\pi(y)=\pi(T^ky)$.

    \textbf{Step 2. Construct connected chain of balls}

    Take $r_3:=\frac{1}{3}R$, $r_2:=\frac{1}{4}r_3$, $r_1:=\frac{1}{10}C_g^{-1}r_2$ and $\delta:=\frac{1}{10}C^{-\frac12}r_2$. Denote $B_i(y):=z_y^{-1}(B_{r_i}(0))$.  Then the polydisk $P:=\overline{B_{2r_3}(0_\CC)}\times \overline{B_{2r_3}(0_\CC)}\subseteq \CC^2$ satisfies
    \begin{align*}
        B_{r_3}(0)\subseteq P\subseteq B_R(0)\subseteq z_y(\widetilde U_y).
    \end{align*}
    
    For any $y,y'\in Y$ with $d_\omega(y,y')<\delta$, if $x\in \overline{B_1(y)}$, since $C_g^{-1}\omega_X\le \psi_\alpha^{-1}\omega_{\CC^2}\le C_g\omega_X$,
    \begin{align*}
        d_\omega(y',x)\le d_\omega(y',y)+d_\omega(y,x)\le \delta+\sqrt{C_g}r_1=\frac{1}{5}C^{-\frac12}r_2<C^{-\frac{1}{2}}r_2.
    \end{align*}
    Hence $x\in B_2(y')$.  Therefore we have
    \begin{align*}
        d_\omega(y,y')<\delta\implies \overline{B_1(y)}\subseteq B_2(y').
    \end{align*}

    Since $Y_0:=h^{-1}([-1,0])$ is compact, there exists $y_1,\cdots, y_{N_0}\in Y_0$ such that $Y_0\subseteq \bigcup_{j=1}^{N_0}B_1(y_j)$. Thus
    \begin{align*}
        Y_l=T^{-l}Y_0\subseteq \bigcup_{j=1}^{N_0}T^{-l}B_1(y_j)=\bigcup_{j=1}^{N_0}B_1(T^{-l}y_j).
    \end{align*}
    Fix $y\in Y_0$. Since $Y$ is connected, there exist finite many points $\{a_i\}_{i=0}^{N_1}$ and $\{b_{j,i}\}_{1\le j\le N_0}$ such that
    \begin{align*}
        &p=a_0,a_1,\cdots,a_{N_1}=T^{-1}p,\qquad d_\omega(a_i,a_{i+1})<\delta;\\
        &p=b_{j,0},b_{j,1},\cdots, b_{j,n_j}=y_j,\qquad d_\omega(b_{j,i},b_{j,i+1})<\delta,
    \end{align*}
    where we take $N_1\ge n_j$ for any $1\le j\le N_0$. Since $a_{N_1}=T^{-1}a_0$, we can connect the chain $a_0,\cdots,a_{N_1}$ and $T^{-1}a_0,T^{-1}a_1,\cdots,T^{-1}a_{N_1}$.
    Similarly, for any $N\in\ZZ$, $l\ge N$ and $j\in\{1,\cdots N_0\}$, we can take finite points
    \begin{align*}
        q_0=T^{-N}p, q_2,\cdots,q_m=T^{-l}y_j,\quad d_\omega(q_i,q_{i+1})<\delta,\quad m\le N_1(l-
        N+1),
    \end{align*}
    by connecting $T^{-i}a_0,\cdots,T^{-i}a_{N_1}$ for $i=N,\cdots,l-1$ and $T^{-l}b_{j,0},\cdots,T^{-l}b_{j,n_j}$.

    \textbf{Step 3. Apply local estimates on balls}
    
    By \Cref{prop:c-=0}, $s\to c_{\pm}$ as $h\to\pm\infty$, then $\sup|s|_{h_L}\le C_s$. By \Cref{prop:db-u-AL}, there exists $H_L=H_L(\mathcal{L,\tau})$ such that for any $P_y\subseteq \{h\le -H_L\}$, $e_y:=e^{-u_y}\tau_-$ is a local holomorphic frame with $\|u_y\|_{L^\infty(B_3(y))}\le C_g$. Assume $s=F_y e_y=F_ye^{-u_y}\tau_-$ in $B_3(y)$ for the holomorphic function $F_y\in \OO(B_3(y))$, then
    \begin{align*}
        \log|F_y|=\log|s|_{h_L}+\re u_y\le \log C_s+C_g=:C_{g,s}.
    \end{align*}

    For any $y,y'\in Y$ with $d_\omega(y,y')<\delta$, then $B_1(y)\subseteq B_2(y')$. Let $s=F_ye_y=F_{y'}e_{y'}$, then $F_ye^{-u_y}=F_{y'}e^{-u_{y'}}$, hence $F_{y'}=F_ye^{u_{y'}-u_y}$. If we have $\sup_{B_1(y)}\log|F_y|\ge -M$, then
    \begin{align*}
        \sup_{B_2(y')}\log|F_{y'}|\ge \sup_{B_1(y)}\log|F_{y'}|\ge -M-2C_g.
    \end{align*}
    On $B_1(y')\subseteq B_2(y')\subseteq B_3(y')$ apply the three-circle theorem \Cref{lem:three-circle},
    \begin{align*}
        -M-2C_g\le \theta\sup_{B_1(y')}\log|F_{y'}|+(1-\theta)C_{g,s}.
    \end{align*}
    Hence
    \begin{align*}
        d_\omega(y,y')<\delta,\ \sup_{B_1(y)}\log|F_y|\ge -M\implies \sup_{B_1(y')}\log|F_{y'}|\ge -\theta^{-1}M-C_{g,s}.
    \end{align*}

    Take a sufficiently large $N>0$ such that for any $l\ge N$ the chains $\{q_i\}$ connecting $T^{-N}p$ and $T^{-l}y_j$ constructed in Step 2 satisfy $P_{q_i}\subseteq \{h\le -H_L\}$. Since $s\neq 0$, $F_{q_0}|_{B_1(q_0)}\not\equiv 0$ by the identity theorem for holomorphic functions. Define
    \begin{align*}
        M_0:=\max\{0,-\sup_{B_1(q_0)}\log|F_{q_0}|\}<\infty.
    \end{align*}
    Thus $M_{i+1}\le \Theta M_i+C_{g,s}$, where $\Theta:=\theta^{-1}>1$. Hence
    \begin{align*}
        M_i\le \Theta^{i}M_0+C_{g,s}\frac{\Theta^i}{\Theta-1}.
    \end{align*}
    Since $T^{-l}y_j=q_m$ for $m\le N_1(l-N+1)$,
    \begin{align*}
        \sup_{B_1(T^{-l}y_j)}\log|F_{T^{-l}y_j}|\ge- M_m\ge -C_{g,s}\Theta^{N_1l}=-C_{g,s}e^{Al},
    \end{align*}
    where $A:=N_1\log\Theta>0$ is independent on $(\mathcal{L},s)$.

    \Cref{prop:area-D-B1} then gives $\area(D\cap B_1(T^{-l}y_j))\le C_{g,s}(1+e^{Al})\le C_{g,s}e^{Al}$. Thus
    \begin{align*}
        \area(D\cap Y_l)\le \sum_{j=1}^{N_0}\area(D\cap B_1(T^{-l}y_j))\le N_0 C_{g,s}e^{Al}\le C_{g,s}e^{Al},\quad l\ge N.
    \end{align*}
    Since $N<\infty$, $\area(D\cap Y_l)\le C_{g,s}'e^{Al}$ for any $l\ge 0$.
\end{proof}

\begin{corollary}\label{cor:L2-weighted}
    Let $(\mathcal{F},\tau_F)$ be an asymptotically trivial line bundle on $Y$. Assume $\eta\neq0\in H^0_{L^2}(\B,\mathcal{K}_{\B}\otimes f^*\mathcal{F})$.
    Then for any $\beta>\frac{A}{2}$,
    \begin{align*}
        J_\eta\in W^{-4}_{-\beta,\beta}(\Lambda^{2,1}Y\otimes F),\qquad \db_F J_\eta=0.
    \end{align*}
\end{corollary}
\begin{proof}
     By \Cref{prop:area-ceAl}, $\area(D\cap Y_l)\le C_{g,s}e^{Al}$. By \Cref{lem:mass-area}, $\db_F J_\eta=0$ and $\operatorname{Mass}(J_\eta;Y_l)\le C_{g,s}\|\eta\|_{L^2}e^{\frac{A}{2}l}$. Then \Cref{lem:mass-weighted-w-4} implies $J_\eta\in W^{-4}_{-\beta,\beta}(\Lambda^{2,1}Y\otimes F)$ for any $\beta>\frac{A}{2}$.
\end{proof}

\begin{proposition}\label{prop:H21beta-linear-independent}
    Let $(\mathcal{F},\tau_F)$ be an asymptotically trivial line bundle on $Y$, and $\beta>a_0$ in \eqref{eqn:a0}. Let $B_1,\cdots,B_m$ be pairwise distinct reduced irreducible divisors with each divisor $B_i\subseteq\{h\le H_i\}$ is bounded above. Let $f_i:\B_i\to B_i\hookrightarrow Y$ be the normalization map, and
    \begin{align*}
        \eta_i\neq0\in H^0(\B_i,\mathcal{K}_{\B_i}\otimes f_i^*\mathcal{F}).
    \end{align*}
    If $J_i:=(f_i)_*\eta_i\in W^{-4}_{-\beta,\beta}(\Lambda^{2,1}Y\otimes F)$, then
    \begin{align*}
        [J_1],\cdots,[J_m]\in H^1\big(W^{-3-q}_{-\beta,\beta}(\Lambda^{2,q}Y\otimes F),\db_F\big)\simeq H^{2,1}_{-\beta,\beta}(\mathcal{F})
    \end{align*}
    are linear independent.

    In particular, if $\mathcal{F}=\OO_Y$, then such $\eta$ cannot exist.
\end{proposition}
\begin{proof}
    Assume there exist $a_1,\cdots,a_m\in \CC$ not all zero and $\Psi\in W^{-3}_{-\beta,\beta}(\Lambda^{2,0}Y\otimes F)$ such that $J:=\sum a_jJ_j=\db_F\Psi$. Let $B:=\bigcup B_j$, then $\supp J\subseteq B\subseteq\{h\le H\}$. Thus on $\{h>H\}$, $\db_F\Psi=J=0$. By the proof of \Cref{prop:db-u-AL}, there exists $H'>H$ such that for any $h(y)>H'$, there exists $g_y\in C^\infty(B_{2r}(y))$ such that
    \begin{align*}
        \db g_y=A_F,\qquad \|g_y\|_{C^4(B_{2r}(y))}\le C_F\|A_F\|_{C^4(B_{4r}(y))}\le C_F.
    \end{align*}
    Then $e_y:=e^{-g_y}\tau_F$ is a local holomorphic frame of $\mathcal{K}_Y\otimes\mathcal{F}$ on $B_{2r}(y)$. Assume $\Psi=u_y e_y$, then $u_y$ is a holomorphic function on $B_{2r}(y)$ in the distribution sense. By Weyl lemma, $u_y$ is holomorphic and $\|u_y\|_{C^0(B_r(y))}\le C\|u_y\|_{W^{-3}(B_{2r}(y))}$. Thus
    \begin{align*}
        |\Psi(y)|\le C_F\|\Psi\|_{W^{-3}(B_{2r}(y))}\le C_{F}e^{-\beta h}\|e^{\beta h}\Psi\|_{W^{-3}}\le C_{F,\Psi}e^{-\beta h},\quad \forall y\in \{h>H'\}.
    \end{align*}
    Since $\beta>a_0$, \Cref{lem:rigidity-positive-end} for $\Psi\in H^0(\{h>H'\},\mathcal{K}_Y\otimes \mathcal{F})$ gives $\Psi\equiv0$ on $\{h>H''\}$ for some $H''>H'$.
    Note that $\db_F\Psi=J=0$ on $Y\setminus B$ and $Y\setminus B$ is connected since $\mathrm{codim}_\RR B=2$, $\Psi\equiv0$ on $Y\setminus B$, i.e. $\supp \Psi\subseteq B$.

    Assume $a_1\neq0$ without loss of generality. Since $B_i$'s are pairwise distinct and $B_i$'s are reduced irreducible, $B_1\cap (\cup_{j\ge2} B_j)$, $\mathrm{Sing}B_1$ and $(\eta_1=0)$ are discrete on $B_1$. Then there exists $y_0\in \mathrm{Reg}(B_1)\setminus \cup_{j\ge2}B_j$ and coordinate chart $y\in U:=U_z\times U_w\subseteq Y$ such that
    \begin{align*}
        B_1\cap U=\{w=0\},\quad B_j\cap U=\varnothing\; (j\ge2),\quad \eta_1|_U\text{ nowhere vanishing}.
    \end{align*}
    Take a holomorphic frame $e_F$ of $\mathcal{F}|_U$, then $\eta_1=a(z)dz\otimes e_F$ for $a\in \OO^*(U_z)$.

    We construct a test form to get the contradiction. Take
    \begin{align*}
        \chi\in C^\infty_c(U_z),\; \chi\ge0,\;\chi\not\equiv0,\qquad \psi\in C^\infty_c(U_w),\;\psi|_{|w|<\varepsilon}\equiv1.
    \end{align*}
    Define the test form
    \begin{align*}
        \phi(z,w):=\overline{a(z)}\chi(z)\psi(w)d\bar z\otimes e_F^*\in C^\infty_c(\Lambda^{0,1}Y\otimes F^*),
    \end{align*}
    then $\langle \db_F\Psi,\phi\rangle=\langle J,\phi\rangle=\sum_j\langle a_jJ_j,\phi\rangle$.

    On the one hand,
    \begin{align*}
        \langle\db_F\Psi,\phi\rangle=\langle\Psi,\db_{F^*}\phi\rangle=\left<\Psi,\overline{a(z)}\chi(z)\frac{\dd\psi}{\dd\bar w}d\bar w\wedge d\bar z\otimes e_F^*\right>.
    \end{align*}
    Since $\psi|_{|w|<\varepsilon}\equiv1$, $\frac{\dd\psi}{\dd\bar w}|_{|w|<\varepsilon}\equiv0$. Since $\supp\Psi|_U\subseteq B\cap U=(w=0)$, $\langle\db_F\Psi,\phi\rangle=0$.

    On the other hand,
    \begin{align*}
        \langle J,\phi\rangle=a_1\langle J_1,\phi\rangle=a_1\int_{U_z}|a(z)|^2\chi(z)dz\wedge d\bar z\neq 0.
    \end{align*}
    This leads to a contradiction. Thus $[J_i]$'s are linear independent.

    If $\mathcal{F}=\OO_Y$, \Cref{prop:single-weight-cohomology} gives $H^{2,1}_{-\beta,\beta}(Y,\OO_Y)=0$. Thus such $\eta$ cannot exist.
\end{proof}

\begin{corollary}\label{cor:gB=0}
    Let $(\mathcal{L},\tau)$ as in \Cref{prop:c-=0}. Let $s\neq 0\in H^0(Y,\mathcal{L})$, $D:=(s=0)$, and $B$ be a reduced irreducible component of $D$. $\B\to B$ is its normalization.

    Then the genus $g(\B)=0$.
\end{corollary}
\begin{proof}
    If $g(\B)>0$, then \Cref{lem:genus-1-form} gives $\eta\neq0\in H^0_{L^2}(\B,\mathcal{K}_{\B})$. \Cref{cor:L2-weighted} for $\mathcal{F}=\OO_Y$ implies $J_\eta\in W^{-4}_{-\beta,\beta}(\Lambda^{2,1}Y)$ for $\beta>\frac{A}{2}$. Take $\beta>\max\{\frac{A}{2},a_0\}$, then \Cref{prop:H21beta-linear-independent} leads to a contradiction. Therefore $g(\B)=0$.
\end{proof}

\subsection{Simply-connectness of the divisor}
\begin{lemma}\label{lem:separate}
    Let $R$ be a connected smooth Riemann surface. Then the followings are equivalent:
    \begin{enumerate}
        \item $g(R)=0$;
        \item Any smooth simple closed curve $\gamma\subseteq R$ separates $R$, i.e. $R\setminus\gamma$ has exactly two connected components.
    \end{enumerate}
\end{lemma}
\begin{proof}
    If there exists a compact connected subsurface with smooth boundary $K\subseteq R$ and $g(K)>0$, there exists smooth simple closed curve $\gamma\subseteq K$ which does not separate $K$, by the classification of compact surfaces. Then $\gamma\subseteq R$ also does not separate $R$. Hence (ii) implies (i).

    Assume $\gamma\subseteq R$ is a smooth simple closed curve which does not separate $R$. Since both $R$ and $S^1$ are orientable, the tubular neighborhood of $\gamma$ is trivial: $N\simeq S^1\times [-1,1]\subseteq R$. Take a segment $\gamma_{0}:=\{\theta_0\}\times [-1,1]\subseteq N$ transversal to $\gamma$. Since $\gamma$ does not separate $R$, there exists a path $\gamma_1\subseteq R\setminus N$ connecting $p_\pm:=(\theta_0,\pm1)$ ends of $\gamma_0$. Then we get a simple closed curve $\gamma'\subseteq R$ such that $\gamma$ and $\gamma'$ only intersect transversally at one point. Let $N,N'$ be the tubular neighborhood of $\gamma,\gamma'$, then $K:=\overline{N\cup N'}\subseteq R$ is a compact connected subsurface with smooth boundary which homeomorphic to a torus deleting a disk, hence $g(R)\ge g(K)=1$. Therefore (i) implies (ii).
\end{proof}
Thus $\B\setminus \gamma=R_+\sqcup R_-$ for any simple closed curve $\gamma$. If one of $R_\pm$ is precompact, i.e. $\overline{R_{\pm}}$ is compact, then $\overline{R_\pm}$ is a closed disk since $g(\B)=0$. This implies $\B$ is simply connected. We need to rule out the case that both $\overline{R_\pm}$ are not compact, e.g. $\CC^*\setminus\{|z|=1\}=\{0<|z|<1\}\sqcup \{|z|>1\}$. The idea is to still construct a holomorphic $1$-from $\eta$ on $\B$, and show the $(2,1)$-current $J_\eta:=f_*\eta$ leads to a contradiction.

\begin{lemma}\label{lem:Rpm-Omegaj}
    Assume there exists a smooth simple closed curve 
$\gamma\subseteq \B$ such that $\B\setminus \gamma=R_+\sqcup R_-$ and both $\overline{R_\pm}$ are not compact. Take an exhausion of $\B$ by connected relative compact open subsets with smooth boundary:
\begin{align*}
    \gamma\subseteq \Omega_1\subseteq \Omega_2\subseteq\cdots\subseteq \B,\qquad \bigcup_{j=1}^\infty\Omega_j=\B.
\end{align*}
$\dd\Omega_j$ decomposes as:
\begin{align*}
    \dd\Omega_j=\dd_-\Omega_j\sqcup \dd_+\Omega_j,\qquad \dd_\pm\Omega_j:=\dd\Omega_j\cap R_\pm.
\end{align*}

Then $\dd_+\Omega_j\neq\varnothing$ and $\dd_-\Omega_j\neq\varnothing$ for any $j\ge 1$.
\end{lemma}
\begin{proof}
    Assume $\dd_+\Omega_j=\varnothing$. Consider the open set $W:=\Omega_j\cap R_+\subseteq R_+$. Since $\Omega_j$ contains the tubular neighborhood of $\gamma$, $W$ is nonempty. Since
    \begin{align*}
        \overline{\Omega}_j\cap R_+=(\Omega_j\cup \dd\Omega_j)\cap R_+=W\cup \dd_+\Omega_j=W,
    \end{align*}
    $W$ is both open and closed in the connected space $R_+$. Thus $R_+=W$, i.e. $R_+\subseteq\Omega_j$. Then $\overline{R_+}\subseteq \overline{\Omega}_j$ is compact, this is a contradiction. Therefore $\dd_+\Omega_j\neq\varnothing$. Similarly, $\dd_-\Omega_j\neq \varnothing$.
\end{proof}

\begin{lemma}\label{lem:uj-tj-etaj}
    In the setting of \Cref{lem:Rpm-Omegaj}. Consider the Dirichlet problem
    \begin{align*}
        u_j\in C^\infty(\overline{\Omega_j}),\quad \Delta u_j=0 \text{ in }\Omega_j,\quad u_j|_{\dd_-\Omega_j}\equiv0,\quad u_j|_{\dd_+\Omega_j}\equiv1.
    \end{align*}
    Define 
    \begin{align*}
        t_j:=c_j^{-1}u_j:\overline{\Omega}_j\to [0,c_j^{-1}],\quad c_j:=\int_{\Omega_j}|du_j|^2 dA,\quad \eta_j:=dt_j+\ii*dt_j\in H^0(\Omega_j,\mathcal{K}_{\Omega_j}).
    \end{align*}
    Then
    \begin{enumerate}
        \item $\int_\gamma\eta_j\equiv \ii\neq0$, where the orientation of $\gamma$ is induced by $R_-$;
        \item For any regular value $t\in(0,c_j^{-1})$ of $t_j$, $t_j^{-1}(t)$ is a disjoint union of finite smooth closed curves $\Lambda$ with the orientation induced by $\{t_j<t\}$. Moreover,
        \begin{align*}
            \int_{\Lambda}*dt_j>0,\qquad \sum_{\Lambda\subseteq t_j^{-1}(t)}\int_\Lambda*dt_j=1.
        \end{align*}
    \end{enumerate}
\end{lemma}
\begin{proof}
    By the strong maximum principle, $0<u_j<1$ on $\Omega_j$, hence $c_j=\int_{\Omega_j}|du_j|^2>0$. In the local coordinate $z=x+\ii y$,
    \begin{align*}
        \eta_j=dt_j+\ii*dt_j=(\dd_xt_j-\ii\dd_y t_j)(dx+\ii dy)=2\dd_z t_j dz=2\dd t_j.
    \end{align*}
    Hence $\db\eta_j=2\db\dd t_j=0$, i.e. $\eta_j$ is a holomorphic $1$-from on $\Omega_j$.

    Since $d(u_j*du_j)=du_j\wedge*du_j+u_jd(*du_j)$, where $d(*du_j)=\pm*\Delta u_j=0$,
    \begin{align*}
        c_j=\int_{\Omega_j}du_j\wedge*du_j=\int_{\Omega_j}d(u_j*du_j)=\int_{\dd_-\Omega_j}0\cdot *du_j+\int_{\dd_+\Omega_j}1\cdot*du_j=\int_{\dd_+\Omega_j}*du_j.
    \end{align*}
    Since $\dd(\Omega_j\cap R_+)=\dd_+\Omega_j-\gamma$,
    \begin{align*}
        0=\int_{\Omega_j\cap R_+} d(*du_j)=\int_{\dd_+\Omega_j}*du_j-\int_{\gamma}*du_j.
    \end{align*}
    Hence
    \begin{align*}
        \int_\gamma\eta_j=\int_\gamma dt_j+\ii\int_\gamma*dt_j=0+\ii c_j^{-1}c_j=\ii.
    \end{align*}

    For any regular value $t\in(0,c_j^{-1})$, $t_j^{-1}(t)\subseteq\Omega_j$ is a smooth compact $1$-dimensional manifold, hence is a disjoint union of closed curves. On each component $\Lambda$, the unit outer normal vector of $\{t_j<t\}$ is $\mathbf n:=\nabla t_j/|\nabla t_j|$. Then the positive tangent vector is $\tau:=J\mathbf n$. Thus $*dt_j(\tau)=dt_j(\mathbf n)=|\nabla t_j|>0$. Hence
    \begin{align*}
        \int_\Lambda*dt_j=\int_\Lambda|\nabla t_j|ds>0.
    \end{align*}

    Finally, since $\dd(\Omega_j\cap\{t_j>t\})=\dd_+\Omega_j-\sum_{\Lambda\subseteq t_j^{-1}(t)}\Lambda$,
    \begin{align*}
        0=\int_{\Omega_j\cap\{t_j>t\}}d(*dt_j)=\int_{\dd_+\Omega_j}*dt_j-\sum_{\Lambda\subseteq t_j^{-1}(t)}\int_\Lambda *dt_j,
    \end{align*}
    thus
    \begin{align*}
        \sum_{\Lambda\subseteq t_j^{-1}(t)}\int_\Lambda *dt_j=\int_{\dd_+\Omega_j} *dt_j=1.
    \end{align*}
\end{proof}

Now we construct a sequence of holomorphic $1$-form $\eta_j$ on the exhaustion $\Omega_j$. We will take a limit to get a holomorphic $1$-form $\eta$ on the whole $\B$. To get such compactness, we need to consider the push-forward current $J_j:=f_*\eta_j$:
\begin{align*}
    \langle J_j,\phi\rangle:=\int_{\Omega_j}\eta_j\wedge f^*\phi,\qquad\forall \phi\in C^\infty_c(\Lambda^{0,1}Y).
\end{align*}

\begin{lemma}\label{lem:curve-energy}
    Let $z:U\subseteq Y\longrightarrow B_r(0)\subseteq \CC^2$ be a holomorphic local coordinate. Then there exists a constant $C=C(U,\omega)>0$ such that for any smooth closed curve $\gamma:\RR/L\ZZ\to Y$ and $\phi\in C^\infty_c(U,\Lambda^1Y)$,
    \begin{align*}
        \left|\int_\gamma\phi\right|\le CL \|\phi\|_{C^1(U)}\int_{\gamma^{-1}(U)}|\gamma'(t)|^2_{\omega}dt.
    \end{align*}
\end{lemma}
\begin{proof}
    Consider the case $\gamma\subseteq U$. In the local coordinate, since $B_r(0)$ is convex, consider the homotopy map:
    \begin{align*}
        H:[0,1]\times (\RR/L\ZZ)&\longrightarrow U,\quad H(\tau,t):=(1-\tau)\gamma(0)+\tau\gamma(t).
    \end{align*}
    Then $\dd_\tau H=\gamma(t)-\gamma(0)$, $\dd_t H=\tau\gamma'(t)$ and
    \begin{align*}
        |\dd_\tau H|_\omega\le C|\gamma(t)-\gamma(0)|_{\CC^2}\le C\operatorname{Leng}(\gamma).
    \end{align*}
    Note that $\dd\big([0,1]\times (\RR/L\ZZ)\big)=\{1\}\times (\RR/L\ZZ)-\{0\}\times (\RR/L\ZZ)$, and $H(0,t)\equiv \gamma(0)$,
    \begin{align*}
        \int_\gamma \phi&=\int_{\dd\big([0,1]\times (\RR/L\ZZ)\big)}H^*\phi=\int_{[0,1]\times (\RR/L\ZZ)}H^*(d\phi)\\
        &\le \|d\phi\|_{C^0}\int_0^1\int_0^L |\dd_\tau H|\cdot|\dd_tH| dtd\tau
        \le C\|d\phi\|_{C^0}\operatorname{Leng}(\gamma)\int_0^L|\gamma'(t)| dt\\
        &=C\|d\phi\|_{C^0}\left(\int_0^L|\gamma'(t)|dt\right)^2\le CL\|\phi\|_{C^1}\int_0^L|\gamma'|^2dt.
    \end{align*}

    If $\gamma\not\subseteq U$, then $\gamma^{-1}(U)$ is a finite disjoint union of open intervals $I=(a,b)$ with $\gamma(a),\gamma(b)\in \dd U$. In the real coordinate, write $\phi=a_idx^i$.
    Since $\phi\in C^\infty_c(U)$, $\phi|_{\dd U}=0$. Then for any $t\in I$,
    \begin{align*}
        |a_i(\gamma(t))|=|a_i(\gamma(t))-a_i(\gamma(a))|\le C\|\phi\|_{C^1}\int_I|\gamma'|dt.
    \end{align*}
    Thus
    \begin{align*}
        \left|\int_{\gamma(I)}\phi\right|=\left|\int_{I}\gamma^*\phi\right|\le \|\phi\circ \gamma\|_{C^0}\int_I|\gamma'|dt\le C\|\phi\|_{C^1}\left(\int_I|\gamma'|dt\right)^2\le CL\|\phi\|_{C^1}\int_I|\gamma'|^2dt.
    \end{align*}
    So we have
    \begin{align*}
        \left|\int_\gamma\phi\right|=\left|\int_{\gamma\cap U}\phi\right|= \left|\sum_I\int_{\gamma(I)}\phi\right|\le CL\|\phi\|_{C^1}\sum_I\int_I|\gamma'|^2dt=CL\|\phi\|_{C^1}\int_{\gamma^{-1}(U)}|\gamma'|^2dt.
    \end{align*}
\end{proof}
\begin{remark}
    Assume $|\gamma'|\equiv1$, then the trivial estimate is 
    \begin{align*}
        \left|\int_\gamma\phi\right|\le \|\phi\|_{C^0(U)}\int_{\gamma}1=\|\phi\|_{C^0(U)}L.
    \end{align*}
    The above lemma gives $\left|\int_\gamma\phi\right|\le C\|\phi\|_{C^1} L^2$. Thus the estimate of lemma is better if $\mathrm{Leng}(\gamma)<1$.
\end{remark}

\begin{proposition}\label{prop:J-phi-C1-area}
    Let $z:U\subseteq Y\longrightarrow B_r(0)\subseteq \CC^2$ be a holomorphic local coordinate. Then there exists a constant $C=C(U,\omega)>0$ such that for any $\phi\in C^\infty_c(U,\Lambda^{0,1}Y)$,
    \begin{align*}
        \left|\langle J_j,\phi\rangle\right|\le C\|\phi\|_{C^1(U)}\area(B\cap U).
    \end{align*}
\end{proposition}
\begin{proof}
    $\langle J_j,\phi\rangle:=\int_{\Omega_j}\eta_j\wedge f^*\phi$, where $\eta_j=2\dd t_j$. Since $f^*\phi$ is $(0,1)$-form on $\B$, $\db t_j\wedge f^*\phi=0$. Thus
    \begin{align*}
        \eta_j\wedge f^*\phi=2\dd t_j\wedge f^*\phi=2 dt_j\wedge f^*\phi.
    \end{align*}
    
    Note that the critical point set $\{dt_j=0\}$ is same as the zero set of holomorphic $1$-form $\eta_j$, thus is discrete. Let $\Omega_j^{\mathrm{reg}}:=\{z\in \Omega_j:dt_j(z)\neq 0\}\subseteq \Omega_j$, $\mathbf{n}:=\nabla t_j/|\nabla t_j|$ and $\tau:=J\mathbf n$. Then $dt_j(\mathbf{n})=|\nabla t_j|$ and the coarea formula gives
    \begin{align*}
        \langle J_j,\phi\rangle&=2\int_{\Omega_j^{\mathrm{reg}}}dt_j\wedge f^*\phi=2\int_{\Omega_j^{\mathrm{reg}}}f^*\phi(\tau) |\nabla t_j| dA=2\int_0^{c_j^{-1}}\left(\int_{\Omega_j^{\mathrm{reg}}\cap t_j^{-1}(t)}f^*\phi(\tau) \;d\mathcal{H}^1\right)dt\\
        &=2\int_0^{c_j^{-1}}\left(\int_{\Omega_j^{\mathrm{reg}}\cap t_j^{-1}(t)}f^*\phi\right)dt
        =2\int_0^{c_j^{-1}}\left(\sum_{\Lambda\subseteq t_j^{-1}(t)}\int_{\Lambda}f^*\phi\right)dt.
    \end{align*}

    Let $p_{j,\Lambda}:=\int_\Lambda *dt_j\in (0,1]$ in \Cref{lem:uj-tj-etaj}. Take the parameter $\theta\in \RR/p_{j,\Lambda}\ZZ$ of $\Lambda$ such that $d\theta=*dt_j$. Then \Cref{lem:curve-energy} for $f\circ \Lambda:\RR/p_{j,\Lambda}\ZZ\to Y$ and $p_{j,\Lambda}\le 1$ give
    \begin{align*}
        \left|\int_{\Lambda}f^*\phi\right|=\left|\int_{f\circ \Lambda}\phi\right|\le Cp_{j,\Lambda}\|\phi\|_{C^1(U)}\int_{\Lambda\cap f^{-1}(U)}|df(\dd_\theta)|^2d\theta\le C\|\phi\|_{C^1(U)}\int_{\Lambda\cap f^{-1}(U)}|df(\dd_\theta)|^2d\theta.
    \end{align*}
    Let $w:=t_j+\ii\theta$ be a coordinate near any point in $\Lambda$. Since $dw=dt_j+\ii *dt_j=\eta_j$ is holomorphic $1$-form, $w$ is holomorphic, hence $J \dd_t=\dd_\theta$. Thus
    \begin{align*}
        f^*\omega(\dd_t,\dd_\theta)=\omega\left(df(\dd_t),df(\dd_\theta)\right)=g(df(\dd_\theta),df(\dd_\theta))=|df(\dd_\theta)|^2,
    \end{align*}
    i.e. $f^*\omega=|df(\dd_\theta)|^2dt\wedge d\theta$. So we have
    \begin{align*}
        |\langle J_j,\phi\rangle|&\le 2\int_0^{c_j^{-1}}\left(\sum_{\Lambda\subseteq t_j^{-1}(t)}\left|\int_\Lambda f^*\phi\right|\right)dt\le C\|\phi\|_{C^1}\int_0^{c_j^{-1}}\left(\sum_{\Lambda\subseteq t_j^{-1}(t)}\int_{\Lambda\cap f^{-1}(U)}|df(\dd_\theta)|^2d\theta\right)dt\\
        &=C\|\phi\|_{C^1}\int_0^{c_j^{-1}}\int_{t_j^{-1}(t)\cap f^{-1}(U)}|df(\dd_\theta)|^2d\theta dt\\
        &=C\|\phi\|_{C^1}\int_{\Omega_j\cap f^{-1}(U)}f^*\omega\le C\|\phi\|_{C^1}\area(B\cap U).
    \end{align*}
\end{proof}

\begin{proposition}\label{prop:limit-eta}
    There exists a subsequence $\eta_{j_i}$ of $\eta_j$ which converges to a holomorphic $1$-form $\eta\neq 0\in H^0(\B,\mathcal{K}_{\B})$ uniformly on any compact subset.
\end{proposition}
\begin{proof}
    By the Montel normal family theorem and the diagonal argument, it suffices to prove for any $y\in \B$, there exists a neighborhood $V_y\subseteq \B$ such that
    \begin{align*}
        \sup_j\sup_{z\in V_y}|a_j(z)|<\infty,
    \end{align*}
    where $\eta_j=a_j(z)dz$ on $V_y$.

    If $p\in \B\setminus f^{-1}(\mathrm{Sing} B)$, $f(p)\in\mathrm{Reg}B$. Take local coordinate $U:=U_z\times U_w\subseteq \CC^2$ such that $U\cap B=(w=0)$. Take $U_z'=B_r(0) \subseteq U_z=B_{2r}(0)$ and
    \begin{align*}
        \rho=\rho(|z|)\in C^\infty_c(U_z'),\; \int_{U_z'} \rho(z)\frac{\ii}{2}dz\wedge d\bar z=1,\qquad \psi\in C^\infty_c(U_w),\; \psi|_{|w|<\varepsilon}\equiv1.
    \end{align*}
    For any $z_0\in U_z'$, define a test form
    \begin{align*}
        \phi_{z_0}(z,w):=\frac{\ii}{2}\rho(z-z_0)\psi(w)d\bar z\in C^\infty_c(U,\Lambda^{0,1}Y).
    \end{align*}
    Then the average formula for holomorphic functions gives
    \begin{align*}
        \langle J_j,\phi_{z_0}\rangle=\int_U a_j(z)\rho(z-z_0) \frac{\ii}{2}dz\wedge d\bar z=a_j(z_0).
    \end{align*}
    Since $\|\phi_{z_0}\|_{C^1}\le C$ is bounded uniformly for $z_0\in U'_z$, \Cref{prop:J-phi-C1-area} gives
    \begin{align*}
        |a_j(z_0)|=|\langle J_j,\phi_{z_0}\rangle|\le C\area(B\cap U).
    \end{align*}
    Thus
    \begin{align*}
        \sup_j\sup_{z\in U'_z}|a_j(z)|\le C\area(B\cap U)<\infty.
    \end{align*}

    If $p\in f^{-1}(\mathrm{Sing} B)$, since $f^{-1}(\mathrm{Sing}B)$ is discrete, we can take a neighborhood $V$ such that $V\setminus\{p\}\subseteq \B\setminus f^{-1}(\mathrm{Sing}B)$. Covering $\dd V$ by finite disks in above case gives $\sup_{\dd V}|a_j|\le C_{\dd V}$. Since $a_j$ is holomorphic,
    \begin{align*}
        \sup_{z\in V}|a_j(z)|=\sup_{z\in \dd V}|a_j(z)|\le C_{\dd V}<\infty.
    \end{align*}

    Finally, since $\eta_{j_i}$ converges to $\eta$ uniformly on any compact subset,
    \begin{align*}
        \int_\gamma \eta=\lim_{i\to\infty}\int_\gamma \eta_{j_i}=\ii\neq 0,
    \end{align*}
    hence $\eta\neq 0$.
\end{proof}

\begin{proposition}\label{prop:simplyconnected-J-weighted}
    Let $\eta\neq 0\in H^0(\B,\mathcal{K}_{\B})$  in \Cref{prop:limit-eta} and $\beta>A$ in \Cref{prop:area-ceAl}. Then the push-forward current satisfies
    \begin{align*}
        J:=f_*\eta\in W^{-4}_{-\beta,\beta}(\Lambda^{2,1}Y).
    \end{align*}
\end{proposition}
\begin{proof}
    Since $\eta_{j_i}\to \eta$ in any compact subset, $\langle J,\phi\rangle=\lim_{i
    \to \infty}\langle J_i,\phi\rangle$. Thus \Cref{prop:J-phi-C1-area} gives
    \begin{align*}
        |\langle J,\phi\rangle|\le C\|\phi\|_{C^1}\area(B\cap U),\qquad \forall \phi\in C^\infty_c(U,\Lambda^{0,1}Y)
    \end{align*}
    for local coordinates $U\subseteq Y$.

    Sobolev embedding gives $W^4\hookrightarrow C^1$ since $4>1+\frac{4}{2}=3$. Cover $Y_l$ by the local coordinates $U_{l,j}$, then $\|\phi\|_{C^1(U_{l,j})}\le C\|\phi\|_{W^4(U_{l,j}')}$ for $U_{l,j}\subseteq U_{l,j}'$. Take a partition of unity $\chi_{l,j}$ with respect to the cover, then $\langle e^{\beta h}J,\phi\rangle=\sum \langle J,\chi_{l,j}e^{\beta h}\phi\rangle$. Since $\supp J\subseteq\{h\le H\}$ and $\area(B\cap U_{l,j})\le C\area (B\cap Y_l)\le C_{g,s}e^{Al}$,
    \begin{align*}
        |\langle e^{\beta h}J,\phi\rangle|&\le C_{H,J,\beta}\|\phi\|_{W^4}+C\sum_{l,j}\area(B\cap U_{l,j})\|e^{\beta h}\phi\|_{C^1(U_{l,j})}\\
        &\le C_{H,J,\beta}\|\phi\|_{W^4}+C_{g,s}\sum_{l,j}e^{-(\beta-A)l}\|\phi\|_{C^1(U_{l,j})}\\
        &\le C_{H,J,\beta}\|\phi\|_{W^4}+C_{g,s}\sum_{l}e^{-(\beta-A)l}\sum_j\|\phi\|_{W^4(U'_{l,j})}\\
        &\le C\|\phi\|_{W^4}.
    \end{align*}
    Thus $e^{\beta h}J\in W^{-4}$, i.e. $J\in W^{-4}_{-\beta,\beta}(\Lambda^{2,1}Y)$.
\end{proof}

\begin{corollary}\label{cor:simple-connected}
    Let $(\mathcal{L},\tau)$ as in \Cref{prop:c-=0}. Let $s\neq 0\in H^0(Y,\mathcal{L})$, $D:=(s=0)$, and $B$ be a reduced irreducible component of $D$. $\B\to B$ is its normalization.
    
    Then $\B$ is simply connected.
\end{corollary}
\begin{proof}
    By \Cref{cor:gB=0}, $g(\B)=0$. By \Cref{lem:separate}, any smooth simple closed curve $\gamma\subseteq \B$ separates $\B$, i.e. $\B\setminus\gamma=R_+\sqcup R_-$. Assume both $\overline{R_\pm}$ are noncompact. Then \Cref{prop:simplyconnected-J-weighted} gives $J:=f_*\eta\neq 0\in W^{-4}_{-\beta,\beta}(\Lambda^{2,1}Y)$ for any $\beta>A$ and $\db J=0$. Take $\beta>\max\{A,a_0\}$, then \Cref{prop:H21beta-linear-independent} leads to a contradiction. Hence at least one of $\overline{R_\pm}$ is compact.

    Assume $\overline{R_+}$ is compact. Thus $\overline{R_+}\subseteq\B$ is a compact connected subsurface with smooth boundary $\dd\overline{R_+}=\gamma$. $g(\B)=0$ implies $g(\overline{R_+})=0$. Since $\dd\overline{R_+}=\gamma$ is connected, $\overline{R_+}$ is a closed disk. Thus $\gamma\subseteq \B$ is homotopic to a point. So $\B$ is simply connected.
\end{proof}

\subsection{Divisors are rational curves}
Since $\B$ is a simply connected Riemann surface, $\B$ must be biholomorphic to $\mathbb P^1$, $\CC$ or $\mathbb D$. Since
\begin{align*}
    dz\neq 0\in H^0_{L^2}(\mathbb D,\mathcal{K}_{\mathbb D}),
\end{align*}
\Cref{cor:gB=0} implies $\B\neq\mathbb D$. Thus it suffices to prove $\B\neq \CC$.

Assume $\B=\CC$, $f:\CC\to B\hookrightarrow Y$. We will again construct holomorphic $1$-forms $\eta$ on $\CC$ and show the push-forward current $J:=f_*\eta$ leads to a contradiction.

\begin{lemma}\label{lem:Bk}
    Let $B_k:=T^kB\subseteq Y$, $f_k:=T^k\circ f:\CC\longrightarrow B_k\hookrightarrow Y$. Then
    \begin{enumerate}
        \item $B_k$ are mutually distinct, $\area(B_k\cap Y_l)\le C_k e^{Al}$.
        \item For any $k\ge k_{D,B}$, $B_k\not\subseteq D$. In particular, $f_k^*s\not\equiv 0\in H^0(\CC,f_k^*\mathcal{L})$.
        \item $h(f_k(z))\to -\infty$ as $|z|\to \infty$.
    \end{enumerate}
\end{lemma}
\begin{proof}
    Since $B\subseteq D\subseteq \{h\le H_D\}$ is closed, $B\cap H^{-1}([c_0,H_D])$ is compact. Hence $h|_B$ attains the maximum
    \begin{align*}
        M_B:=\max_Bh\le H_D<\infty.
    \end{align*}
    Since $h\circ T=h+1$, $\max_{B_k}h=M_B+k$. Hence $B_k\neq B_l$ for any $k\neq l$. Since $\omega_Y=\pi^*\omega_X$ and \Cref{prop:area-ceAl},
    \begin{align*}
        \area(B_k\cap Y_l)=\area(T^kB\cap T^kY_{k+l})=\area(B\cap Y_{k+l})\le C_{g,s}e^{A(k+l)}\le C_ke^{Al}.
    \end{align*}
    This proves (i).

    For $k\ge k_{D,B}:=H_D-M_B+1$, $\max_{B_k}h=M_B+k>H_D\ge \max_{D}h$, thus $B_k\not\subseteq D$. Since $D=(s=0)$, there exists $p\in B_k$ such that $s(p)\neq 0$. Hence $f_k^*s\not\equiv0$. This proves (ii).

    (iii) follows from the properness of $f_k:\CC\to Y$ and $h|_{B_k}\le M_B+k<\infty$.
\end{proof}

Let $\eta_k:=(f_k^*s)^{\otimes2} dz\neq 0\in H^0(\CC,\mathcal{K}_\CC\otimes f_k^*\mathcal{L}^{\otimes 2})$. We will show $\eta_k\in L^2(\CC)$. Thus \Cref{cor:L2-weighted} and \Cref{prop:H21beta-linear-independent} contradict with $\dim H^{2,1}_{-\beta,\beta}(\mathcal L^{\otimes 2})<\infty$. So we need to estimate $f_k^*s$ at $|z|\to \infty$.

For any $k\ge k_{D,B}$, let $w:=z^{-1}$, $B_R^*:=\{w\in\CC:0<|w|<R\}$ and $B_R:=\{|w|<R\}$. By \Cref{lem:Bk} (iii), we can take $R>0$ such that $f_k(B_R^*)\subseteq\{h\le -H_0-2\}$, where $\tau_-\in C^\infty(\{h<-H_0\},L\setminus\{0\})$.

Let
\begin{align}\label{eqn:sigma-b}
    f_k^*s|_{B_R^*}=:\sigma(w)f_k^*\tau_-,\qquad  f_k^*A_L=:b(w)d\bar w\in A^{0,1}(B_R^*),\qquad \sigma,b\in C^\infty(B_R^*),
\end{align}
where $\db_L=\db+A_L$ on $\{h<-H_0\}$. Then
\begin{align}\label{eqn:db-sigma}
     \db_w\sigma(w)+b(w)\sigma(w)=0,\qquad \lim_{w\to0}\sigma(w)=0,
\end{align}
since $s\to c_-=0$ as $h\to-\infty$.

Note that
\begin{align}\label{eqn:etak-w}
    \eta_k=(f_k^*s)^{\otimes2}dz=-\frac{\sigma(w)^2}{w^2}dw\otimes f_k^*\tau_-^{\otimes2},
\end{align}
it suffices to prove $|\sigma(w)|\le C|w|$.

\begin{lemma}\label{lem:b-L2}
    Let $b(w)\in C^\infty(B_R^*)$ in \eqref{eqn:sigma-b}. Assume $\gamma>A+1$ for $|\nabla^j A_L|\le C_je^{-\gamma|h|}$.
    Then $b\in L^2(B_R)$ and
    \begin{align*}
        \int_{B_R^*}e^{\gamma h}|df_k|^2 dA_w<
        \infty.
    \end{align*}
\end{lemma}
\begin{proof}
    Since $b(w)d\bar w=f_k^*A_L$ and $|A_L|\le C e^{-\gamma|h|}=Ce^{\gamma h}$, $|b(w)|\le Ce^{\gamma h(f_k(w))}|df_k(w)|$. Thus
    \begin{align*}
        \|b\|^2_{L^2(B_R)}\le C\int_{B_R^*}e^{2\gamma h}|df_k|^2 dA_w=C\sum_{l=0}^{\infty}\int_{B_R^*\cap f_k^{-1}(Y_l)} e^{2\gamma h}|df_k|^2 dA_w.
    \end{align*}
    On $B_R^*\cap f_k^{-1}(Y_l)$, $e^{2\gamma h}\le e^{-2\gamma l}$. By the energy-area identity \eqref{eqn:energy-area-identity},
    \begin{align*}
        \int_{B_R^*\cap f_k^{-1}(Y_l)} e^{2\gamma h}|df_k|^2 dA_w\le 2e^{-2\gamma l}\int_{B_R^*\cap f_k^{-1}(Y_l)} f_k^*\omega \le 2e^{-2\gamma l}\area(B_k\cap Y_l)\le Ce^{-(2\gamma-A)l}.
    \end{align*}
    Then
    \begin{align*}
        \|b\|^2_{L^2(B_R)}\le C\sum_{l=0}^\infty e^{-(2\gamma-A)l}<\infty,\quad \int_{B_R^*}e^{\gamma h}|df_k|^2 dA_w\le C\sum_{l=0}^\infty e^{-(\gamma-A)l}<\infty.
    \end{align*}
    
\end{proof}

\begin{proposition}\label{prop:re-g}
     Assume $\gamma>A+1$ for $|\nabla^j A_L|\le C_je^{-\gamma|h|}$. Let $g(w):=Tb(w)\in W^{1}(B_R)\cap C^\infty(B_R^*)$ be the Cauchy--Green transform in \Cref{lem:cauchy-green}.

     Then
     \begin{align*}
         \sup_{w\in B_{R/4}^*}|\re g(w)|\le \frac{4}{\pi R^2}\|g\|_{L^1(B_R)}+C\int_{B_R^*}e^{\gamma h}|df_k|^2 dA_w<
        \infty.
     \end{align*}
\end{proposition}
\begin{proof}
    Let $u:=\re g\in W^1(B_R)\cap C^\infty(B_R^*)$. Fix $p\in B_{R/4}^*$. Then for any $r\in (0,\frac{R}{2}]$, $\overline{B_r(p)}\subseteq B_R$. Define
    \begin{align*}
        U_p(r):=\frac{1}{2\pi}\int_0^{2\pi} u(p+re^{\ii\theta})d\theta,\qquad r\in (0,\tfrac{R}{2}].
    \end{align*}
    We show that $u\in W^1(B_R)$ implies $U_p\in  C^0\left(0,\frac{R}{2}\right)$. For any $0<a<b\le \frac{R}{2}$,
    \begin{align*}
        \int_a^b|U_p(r)|^2dr&\le \frac{1}{2\pi}\int_a^b\int_0^{2\pi}|u(p+re^{\ii\theta})|^2d\theta dr\\
        &\le \frac{1}{2\pi a}\int_a^b\int_0^{2\pi}|u(p+re^{\ii\theta})|^2 rd\theta dr\\
        &\le \frac{1}{2\pi a}\|u\|^2_{L^2}.
    \end{align*}
    Since
    \begin{align*}
        U_p'(r)=\frac{1}{2\pi}\int_0^{2\pi}\nabla u(p+re^{\ii\theta})\cdot e_r(\theta) d\theta,
    \end{align*}
    where $e_r(\theta)=(\cos\theta,\sin\theta)$,
    \begin{align*}
        \int_a^b|U_p'(r)|^2dr\le \frac{1}{2\pi}\int_a^b\int_0^{2\pi}|\nabla u(p+re^{\ii\theta})|^2 d\theta dr\le \frac{1}{2\pi a}\|\nabla u\|^2_{L^2}.
    \end{align*}
    Hence $\|U_p\|^2_{W^1(a,b)}\le \frac{1}{2\pi a}\|u\|^2_{W^1}<\infty$. By Sobolev embedding $W^1(a,b)\subseteq C^0(a,b)$, $U_p\in C^0\left(0,\frac{R}{2}\right)$.
    Since $u\in C^\infty(B_R^*)$, we have $\lim_{r\to 0^+}U_p(r)=u(p)$.

    In the polar coordinate $z=p+re^{\ii\theta}$,
    \begin{align*}
        \db_w=\frac{1}{2}(\dd_x+\ii\dd_y)=\frac{1}{2}e^{\ii\theta}\left(\dd_r+\frac{\ii}{r}\dd_\theta\right).
    \end{align*}
    Thus $\db_w g=b$ gives $\dd_rg+\frac{\ii}{r}\dd_\theta g=2e^{-\ii\theta}b$. Taking the real part gives
    \begin{align*}
        \dd_r u=\dd_r\re g=\frac{1}{r}\dd_\theta\im g+2\re(e^{-\ii\theta}b).
    \end{align*}
    Hence for $r\neq |p|$,
    \begin{align*}
        U_p'(r)=\frac{1}{2\pi}\int_0^{2\pi}\dd_ru(p+re^{\ii\theta})d\theta=\frac{1}{\pi}\int_0^{2\pi}\re(e^{-\ii\theta}b)d\theta.
    \end{align*}
    Recall that $f_k^*A_L=bd\bar w$. Consider the Chern connection $\nabla_L$ of $(L,\db_L,h_L)$. Then $\nabla_L=d+B_L$ with respect to the frame $\tau_-$ satisfies $B_L=A_L-\overline{A_L}\in A^1(\{h<-H_0\},\ii\RR)$, hence $|\nabla^j B_L|\le C_j e^{-\gamma|h|}$. Thus $f_k^*B_L=bd\bar w-\bar bdw$. Along the circle $p+re^{\ii\theta}$, $dw=\ii re^{\ii\theta}d\theta$ and $d\bar w=-\ii re^{-\ii\theta}d\theta$. Hence 
    \begin{align*}
        f_k^*B_L(\dd_\theta)=-\ii re^{-\ii\theta}b+\ii re^{\ii\theta}\bar b=-2\ii r\re (e^{-\ii\theta}b).
    \end{align*}
    Thus if we define the smooth curve $\gamma_{p,r}:=f_k(p+re^{\ii\theta}):[0,2\pi]\longrightarrow Y$, then 
    \begin{align*}
        U_p'(r)=-\frac{1}{2\pi\ii r}\int_0^{2\pi}f_k^*B_L(\dd_\theta)d\theta=-\frac{1}{2\pi\ii r}\int_{\gamma_{p,r}} B_L.
    \end{align*}

    Take a local coordinate chart cover $\{U_j\}$ of $\{h<-H_0\}$ such that each $U_j$ satisfies the setting in \Cref{lem:curve-energy}. Take partition of unity $\chi_j$ corresponding to the cover $\{U_j\}$. Since $\chi_j B_L\in C^\infty_c(U_j)$ and $|\nabla^j B_L|\le C_je^{-\gamma |h|}$,
    \begin{align*}
        \left|\int_{\gamma_{p,r}}\chi_jB_L\right|\le Ce^{\gamma h(y_j)}\int_{\gamma_{p,r}^{-1}(U_j)}|\gamma'_{p,r}|^2 d\theta\le C\int_{\gamma_{p,r}^{-1}(U_j)}e^{\gamma h}|\gamma'_{p,r}|^2 d\theta.
    \end{align*}
    Therefore
    \begin{align*}
        |U_p'(r)|=\frac{1}{2\pi r}\left|\int_{\gamma_{p,r}}B_L\right|\le \frac{C}{r}\sum_j\int_{\gamma_{p,r}^{-1}(U_j)}e^{\gamma h}|\gamma'_{p,r}|^2 d\theta\le \frac{C}{r}\int_{0}^{2\pi}e^{\gamma h}|\gamma'_{p,r}|^2 d\theta.
    \end{align*}
    Note that $|\gamma'_{p,r}|^2=|df_k(p+re^{\ii\theta})(\dd_\theta)|^2=r^2|df_k|^2$, hence
    \begin{align*}
        |U_p'(r)|\le C\int_0^{2\pi} e^{\gamma h}|df_k|^2 rd\theta.
    \end{align*}
    Integration on $r$ gives
    \begin{align*}
        |u(p)-U_p(r)|\le \int_0^r|U_p'(s)|ds\le C\int_0^r\int_0^{2\pi} e^{\gamma h}|df_k|^2 sd\theta ds\le C\int_{B_R^*}e^{\gamma h}|df_k|^2 dA_w,
    \end{align*}
    i.e.
     \begin{align*}
         U_p(r)-C\int_{B_R^*}e^{\gamma h}|df_k|^2 dA_w\le u(p)\le U_p(r)+C\int_{B_R^*}e^{\gamma h}|df_k|^2 dA_w.
     \end{align*}
     Multiply both sides by $2r/r_0^2$ for $r_0:=\frac{R}{2}$ and integrate on $r\in (0,r_0)$. Since $\int_0^{r_0} \frac{2r}{r_0^2}dr=1$ and
     \begin{align*}
         2r_0^{-2}\int_0^{r_0}U_p(r)rdr=\frac{1}{\pi r_0^2}\int_0^{r_0}\int_0^{2\pi} u(p+re^{\ii\theta})rd\theta dr=\frac{1}{\pi r_0^2}\int_{B_{r_0}(p)}u dA,
     \end{align*}
     we have
     \begin{align*}
         |u(p)|\le \frac{1}{\pi r_0^2}\int_{B_{r_0}(p)}|u|dA+C\int_{B_R^*}e^{\gamma h}|df_k|^2 dA_w\le \frac{4}{\pi R^2}\|g\|_{L^1(B_R)}+C\int_{B_R^*}e^{\gamma h}|df_k|^2 dA_w.
     \end{align*}
\end{proof}
\begin{proposition}\label{prop:etak-L2}
    Assume $\gamma>A+1$ for $|\nabla^j A_L|\le C_je^{-\gamma|h|}$. For any $k\ge k_{D,B}$, let $\eta_k:=(f_k^*s)^{\otimes 2}dz$. Then
    \begin{align*}
        \eta_k\neq 0\in H^0_{L^2}(\CC,\mathcal{K}_\CC\otimes f_k^*\mathcal{L}^{\otimes 2}).
    \end{align*}
\end{proposition}
\begin{proof}
    Let $\sigma(w),b(w)\in C^\infty(B_R^*)$ as in \eqref{eqn:sigma-b}. \eqref{eqn:db-sigma} gives $\db_w \sigma(w)+b(w)\sigma(w)=0$. By \Cref{prop:re-g}, $g(w):=Tb(w)\in C^\infty(B_R^*)$ with $\sup_{B_{R/4}^*}|\re g|\le C_g$. By \Cref{lem:cauchy-green}, $\db_wg=b$. Let $H:=e^{g}\sigma\in C^\infty(B_R^*)$. Then
    \begin{align*}
        \db_wH=e^g(\db_w\sigma+b\sigma)=0,
    \end{align*}
    i.e. $H\in\OO(B_R^*)$. Since $|H|=e^{\re g}|\sigma|\le e^{C_g}|\sigma|$ on $B_{R/4}^*$ and $\sigma\to 0$ as $w\to 0$, we have $H\to 0$ as $w\to 0$. Define $H(0)=0$, then $H\in \OO(B_R)$, and there exists $Q\in \OO(B_R)$ such that $H(w)=wQ(w)$. Let $M_Q:=\max_{B_{R/2}}|Q|<\infty$. Then
    \begin{align*}
        |\sigma(w)|=e^{-\re g}|H(w)|\le e^{C_g}M_Q|w|\le C|w|,\qquad \forall w\in B_{R/2}.
    \end{align*}
    Thus \eqref{eqn:etak-w} gives
    \begin{align*}
        \int_{|z|>2/R}|\eta_k|^2 dA_z=\int_{0<|w|<R/2} \left|\frac{\sigma(w)^2}{w^2}\right|^2 dA_w\le C^4\pi\left(\frac{R}{2}\right)^2<\infty.
    \end{align*}
    Hence $\eta_k\in L^2$.
\end{proof}

\begin{corollary}\label{cor:rational-curves}
    Let $(\mathcal{L},\tau)$ as in \Cref{prop:c-=0} and $R>A+1$. Let $s\neq 0\in H^0(Y,\mathcal{L})$, $D:=(s=0)$, and $B$ be a reduced irreducible component of $D$. 
    
    Then $B$ is a rational curve.  
\end{corollary}
\begin{proof}
    By \Cref{cor:simple-connected}, $\B$ is biholomorphic to $\mathbb P^1$, $\CC$ or $\mathbb D$. Since $dz\in H^0_{L^2}(\mathbb D,\mathcal{K}_{\mathbb D})$, \Cref{cor:gB=0} gives $\B\neq \mathbb D$. Assume $\B=\CC$. \Cref{prop:etak-L2} shows $\eta_k\neq 0 \in H^0_{L^2}(\CC,\mathcal{K}_\CC\otimes f_k^*\mathcal{L}^{\otimes 2})$ for any $k\ge k_{D,B}$. \Cref{cor:L2-weighted} gives
    \begin{align*}
        J_k:=(f_k)_*\eta_k\in W^{-4}_{-\beta,\beta}(\Lambda^{2,1}Y\otimes L^{\otimes2}),\qquad \db_L J_k=0,
    \end{align*}
    \Cref{lem:Bk} shows that $B_k$'s are pairwise distinct. Then it contradicts with \Cref{prop:H21beta-linear-independent}, since $\dim H^{2,1}_{-\beta,\beta}(\mathcal{L}^{\otimes2})<\infty$.

    Thus $\B\simeq \mathbb P^1$, i.e. $B$ is a rational curve.
\end{proof}

\section{The proof of the main theorem}\label{sec:proof}

\begin{proposition}\label{prop6.1}
    For any $n\ge 1$, there exist $w_1,\cdots,w_{d_n}\in H^2_c(Y,\ZZ)$, asymptotically trivial line bundles $(\mathcal{L}_i,\tau_i)$ with $c_1(L_i,\tau_i)=w_i$ and smooth real closed $2$-forms $\alpha_i\in A^2_c\left(h^{-1}([0,n])\right)$ with $[\alpha_i]=w_i^\RR$ such that
    \begin{align*}
        d_n\ge nb_2(X)-C_0,\quad W_n:=\operatorname{span}_\RR\{w_1,\cdots,w_{d_n}\},\quad \dim W_n=d_n,\quad\exists s_i\neq 0\in H^0(Y,\mathcal{L}_i),
    \end{align*}
    and the intersection form is negative definite on $W_n$.
    
    Let $D_i:=(s_i=0)\subseteq Y$, then $D_i\subseteq\{h\le H_i\}$ is noncompact and each irreducible component is a rational curve.
\end{proposition}
\begin{proof}
    \Cref{cor:compact-support-line-bundles-independent} gives $\RR$-linear independent $w_1,\cdots,w_{d_n}$, closed $2$-forms $\alpha_i\in A^2_c\left(h^{-1}([0,n])\right)$ with $[\alpha_i]=w_i^\RR$ and compact supported line bundles $(L_i,\tau_i)$ such that
    \begin{align*}
        d_n\ge nb_2-C_0,\quad c_1(L_i,\tau_i)=w_i,\quad w_i^2=w_i\cdot K_Y<0,\quad \left(w_i\cdot w_j\right) \text{negative definite}.
    \end{align*}
    
    Take $a=b=a_0>0$ in \eqref{eqn:a0}, and $R_0:=\max\{a_0,A\}+2$, where $A$ is defined in \Cref{prop:area-ceAl}. \Cref{prop:exist-holomorphic-structure} gives a holomorphic structure $\db_{L_i}$ on $(L_i,\tau_i)$ for $R_0>0$, such that $(L_i,\db_{L_i},\tau_i)$ are asymptotically trivial line bundles. By \Cref{cor:exist-global-section}, there exists $s_i\neq0\in H^0(Y,\mathcal{L}_i)$. By \Cref{prop:c-=0}, $D_i\subseteq\{h\le H_i\}$ for some $H_i>0$ and $D_i$ is noncompact. Finally, \Cref{cor:rational-curves} shows each irreducible component $B$ of $D_i$ is a rational curve.
\end{proof}

\begin{lemma}\label{lem:B-lift-C}
    Let $B\subseteq X$ be a rational curve, and $\nu:\mathbb P^1\to B\subseteq X$ be its normalization.
    Then there exists a holomorphic map $\widetilde \nu:\mathbb P^1\to Y$ such that $\pi\circ\widetilde \nu=\nu$, and $C:=\widetilde\nu(\mathbb P^1)\subseteq Y$ is a rational curve on $Y$. 
    
    Moreover, for any reduced irreducible curve $C'\subseteq Y$ with $\pi(C')=B$, there exists a unique $k\in\ZZ$ such that $C'=T^kC$.
\end{lemma}
\begin{proof}
    Since $\mathbb P^1$ is simply connected, there exists a lift $\widetilde\nu:\mathbb P^1\to Y$ of the holomorphic map $\nu:\mathbb P^1\to X$ such that $\pi\circ \widetilde\nu=\nu$. Since $\pi$ is locally biholomorphic, $\widetilde \nu$ is also holomorphic. By Remmert's mapping theorem \cite[Theorem I.8.4]{BHPV}, $C:=\widetilde\nu(\mathbb P^1)$ is a reduced curve on $Y$. Since $\mathbb P^1$ is irreducible, $C$ is also irreducible.

    Since $\widetilde\nu^{-1}(y)\subseteq \nu^{-1}(\pi(y))$, $\widetilde\nu$ is finite. Since $\nu:\nu^{-1}(\mathrm{Reg}B)\subseteq\mathbb P^1\to \mathrm{Reg}B\subseteq B$ is biholomorphic, $\widetilde\nu:\nu^{-1}(\mathrm{Reg}B)\subseteq\mathbb P^1\to C_0:=\pi^{-1}(\mathrm{Reg}B)\cap C\subseteq C$ is biholomorphic. Since $\mathrm{Sing}B$ is finite, $C\setminus C_0=\widetilde\nu(\nu^{-1}(\mathrm{Sing}B))$ is also finite. Hence $\widetilde\nu:\mathbb P^1\to C$ is a finite bimeromorphic map, $\widetilde\nu$ is normalization. Thus $C$ is a rational curve.

    Let $C'\subseteq Y$ be a reduced irreducible curve with $\pi(C')=B$. Take $b\in \mathrm{Reg}B$ and $y\in C'\cap \pi^{-1}(b)$. Let $p:=\nu^{-1}(b)\in\mathbb P^1$. Since $\pi(\widetilde\nu(p))=\pi(y)=b$, there exists $k\in\ZZ$ such that $y=T^k\widetilde\nu(p)$, i.e. $y\in C'\cap T^kC$. Since $b$ is a regular point of $B$, there exists a neighborhood $V\subseteq Y$ of $y$ such that
    $\pi|_V:V\xrightarrow{\sim} \pi(V)$ is biholomorphic and $\pi^{-1}(B)\cap V=(w=0)$ in the local chart $V\simeq U_z\times U_w\subseteq\CC^2$.  Since both $C'$ and $T^kC$ are both $1$ dimensional analytic subset of $\pi^{-1}(B)$ passing $y$, $C'\cap V=\{(z,0)\in V:f_1(z,0)=\cdots=f_m(z,0)=0\}$ with $f_j\in\OO_V$. If there exists $f_j(z,0)\not\equiv0$, then $\dim_y C'=0\neq 1$. Hence $C'\cap V=\pi^{-1}(B)\cap V=T^kC\cap V$. Since $C'$ and $T^kC$ are irreducible, the identity theorem for analytic subsets gives $C'=T^kC$.

    Assume there exists $k,l\in\ZZ$ such that $T^kC=T^lC$. Take $b\in \mathrm{Reg}B$, $p_b:=\nu^{-1}(b)\in\mathbb P^1$ and $y_b:=\widetilde\nu(p_b)\in C$. For any $y\in C\cap\pi^{-1}(b)$, there exists $p\in\mathbb P^1$ such that $y=\widetilde\nu(p)$. Since $\nu(p)=\pi\circ\widetilde\nu(p)=\pi(y)=b$, $p=p_b$, i.e. $C\cap\pi^{-1}(b)=\{y_b\}$. Then 
    \begin{align*}
        \{T^ky_b\}=T^kC\cap \pi^{-1}(b)=T^lC\cap \pi^{-1}(b)=\{T^ly_b\}.
    \end{align*}
    Thus $T^ky_b=T^ly_b$. Since $T$ is free, we have $k=l$.
\end{proof}

\begin{proposition}\label{prop:qn}
    Assume all of rational curves on $X$ are $B_1,\cdots, B_r$. Let $C_1,\cdots,C_r\subseteq Y$ be their lift in \Cref{lem:B-lift-C}, and $V_n:=h^{-1}([0,n])\subseteq Y$ be the fundamental domain of $X_n$. Define
    \begin{align*}
        q_n:=\#\{C\subseteq Y:\text{reduced irreducible curve}, C\cap V_n\neq\varnothing, \pi(C)=B_j \text{ for some }j \}.
    \end{align*}
    Then there exists $C_0=C_0(h,C_j)>0$ independent on $n$ such that
    \begin{align*}
        q_n\le nr+C_0.
    \end{align*}
\end{proposition}
\begin{proof}
    Let $m_j:=\min_{C_j}h$ and $M_j:=\max_{C_j}h$.
    By \Cref{lem:B-lift-C}, any reduced irreducible curve $C$ with $\pi(C)=B_j$ must be $T^kC_j$. Since $C\cap V_n\neq\varnothing$,
    \begin{align*}
        m_j+k=\min_{T^kC_j}h\le \max_{V_n}h=n,\qquad M_j+k=\max_{T^kC_j}\ge \min_{V_n}h=0.
    \end{align*}
    Hence $-M_j\le k\le n-m_j$. Thus
    \begin{align*}
        q_n\le \sum_{j=1}^r(n-m_j+M_j+1)=nr+C_0,
    \end{align*}
    where $C_0:=\sum_{j=1}^r (M_j-m_j+1)$.
\end{proof}

\begin{proposition}\label{prop:nb2-dn-qn-nr}
    Let $W_n:=\operatorname{span}_\RR\{w_1,\cdots,w_{d_n}\}\subseteq H^2_c(Y,\RR)$ defined in \Cref{prop6.1}, and $C_1^{(n)},\cdots, C_{q_n}^{(n)}$ be reduced irreducible curves in \Cref{prop:qn}. Define
    \begin{align*}
        F_n:W_n&\longrightarrow \RR^{q_n}\\
        w&\longmapsto \big(w\cdot C_1^{(n)},\cdots , w\cdot C_{q_n}^{(n)}\big).
    \end{align*}
    Then $F_n$ is injective. Consequently,
    \begin{align*}
        nb_2(X)-C_0\le d_n\le q_n\le nr+C_0.
    \end{align*}
\end{proposition}
\begin{proof}
    Let $w=\sum_{i=1}^{d_n} t_i w_i\in \ker F_n$, i.e. $w\cdot C_j^{(n)}=0$ for any $1\le j\le q_n$. Let $\alpha:=\sum t_i\alpha_i\in A^2_c(V_n)$, then $[\alpha]=w$. For each $w_i$, \Cref{prop6.1} gives $(\mathcal{L}_i,\tau_i)$ with $c_1(L_i,\tau_i)=w_i$ and $s_i\neq 0\in H^0(Y,\mathcal{L}_i)$. Let $D_i:=(s_i=0)$ and $D_i=\sum_{B\subseteq D_i} m_{i,B}B$ such that each $B$ is a rational curve.

    Poincar\'{e}--Lelong formula gives the current identity
    \begin{align*}
        c_1(L_i,h_i)-[D_i]=\frac{\ii}{2\pi}\db\dd\log|s_i|_{h_i}^2.
    \end{align*}
    Then $\alpha\in A^2_c(V_n)$ and $d\alpha=0$ imply
    \begin{align*}
        w\cdot w_i=\int_Y \alpha\wedge c_1(L_i)=\int_{D_i}\alpha+\frac{\ii}{2\pi}\int_Y\alpha\wedge \db\dd\log|s_i|^2_{h_i}=\int_{D_i}\alpha=\sum_{B\subseteq D_i}m_{i,B}\int_B\alpha,
    \end{align*}
    where the summand is nontrivial only if $B\cap \supp\alpha\neq\varnothing$. Since $\supp\alpha\subseteq V_n$, $B\cap V_n\neq\varnothing$. Since $B$ is a rational curve, $\pi(B)\subseteq X$ is also a rational curve by Riemann--Hurwitz formula. Thus by \Cref{prop:qn}, $B=C_j^{(n)}$ for some $j$, hence
    \begin{align*}
        \int_B\alpha=\int_{C_j^{(n)}}\alpha=w\cdot C_j^{(n)}=0.
    \end{align*}
    Then $w\cdot w_i=0$ for any $1\le i\le d_n$. So $w^2=0$. Since the intersection form is negative definite on $W_n$, $w=0$, i.e. $F_n$ is injective.
\end{proof}

\begin{theorem}
    Any minimal Class VII surface $X$ with $b_2>0$ has exactly $b_2$ rational curves. Consequently, $X$ is a Kato surface and has a global spherical shell.
\end{theorem}
\begin{proof}
    By \Cref{prop:nb2-dn-qn-nr}, $nb_2(X)-C_0\le nr+C_0$ for any $n\ge 1$. Let $n\gg 1$, then $r\ge b_2(X)$. \Cref{prop:enoki} (iii) gives $r\le b_2(X)$, hence $r=b_2(X)$, i.e. $X$ has exactly $b_2(X)$ rational curves. By \Cref{prop:enoki}, $X$ has GSS and is a Kato surface.
\end{proof}

\appendix
\renewcommand{\thesection}{\Alph{section}}

\crefname{appendix}{Appendix}{Appendices}
\Crefname{appendix}{Appendix}{Appendices}
\crefalias{section}{appendix}

\section{Flat line bundles on Class VII surfaces}\label{sec:line-bundle}

Let $X$ be a minimal Class VII surface with $b_2>0$,
and $\pi:Y\to X$ be the infinite covering constructed in \Cref{lem:infinite-cover}, with
$\operatorname{Deck}(Y/X)=\langle T\rangle\cong\mathbb Z$.

We first construct a family of flat holomorphic line
bundles on $X$ for any $\lambda\in\mathbb C^*$.

\medskip

\noindent\textbf{Definition.}
For any $\lambda\in\mathbb C^*$, consider the trivial
holomorphic line bundle $Y\times\mathbb C\to Y$.
Define
\begin{align*}
T_\lambda:Y\times\mathbb C
&\longrightarrow Y\times\mathbb C,\\
(y,v)&\longmapsto(Ty,\lambda v).
\end{align*}
Then we have a $\langle T_\lambda\rangle\cong\mathbb Z$
action: $T_\lambda^k(y,v)=(T^ky,\lambda^{k}v)$.

Define $P_\lambda:=(Y\times\mathbb C)/\langle T_\lambda\rangle$ and
\begin{align*}
\pi_\lambda:P_\lambda
&\longrightarrow X,\\
[(y,v)]&\longmapsto\pi(y).
\end{align*}

\begin{lemma}\label{lem:c1P=0}
$\pi_\lambda:P_\lambda\to X$ is a holomorphic
line bundle on $X$ satisfying
$c_1(P_\lambda)=0\in H^2(X,\mathbb Z)$.
\end{lemma}

\begin{proof}
Take an open cover $\{U_\alpha\}$ of $X$ such that
each $U_\alpha$ is evenly covered by $\pi$, i.e.,
\begin{align*}
\pi^{-1}(U_\alpha)
=\bigsqcup_{k\in\mathbb Z}T^k(\widetilde U_\alpha),\qquad s_\alpha:U_\alpha\xrightarrow{\sim}
\widetilde U_\alpha\subseteq Y.
\end{align*}

Define the local trivialization
\begin{align*}
\Phi_\alpha^{-1}:U_\alpha\times\mathbb C
&\longrightarrow\pi_\lambda^{-1}(U_\alpha),\\
(x,v)&\longmapsto[(s_\alpha(x),v)].
\end{align*}

For $x\in U_\alpha\cap U_\beta$, since
$s_\alpha(x),s_\beta(x)\in\pi^{-1}(x)$,
there exists $k\in\mathbb Z$ such that
\begin{align*}
s_\beta(x)=T^k(s_\alpha(x)).
\end{align*}
Such $k$ is locally constant, so there exists
$k_{\alpha\beta}\in\mathbb Z$ such that
for all $x\in U_\alpha\cap U_\beta$,
\begin{align*}
s_\beta(x)=T^{k_{\alpha\beta}}(s_\alpha(x)).
\end{align*}
Then
\begin{align*}
\Phi_\beta^{-1}((x,v_\beta))
&=[(s_\beta(x),v_\beta)]=[(T^{k_{\alpha\beta}}s_\alpha(x),v_\beta)]=[(s_\alpha(x),\lambda^{-k_{\alpha\beta}}v_\beta)]=\Phi_\alpha^{-1}
((x,\lambda^{-k_{\alpha\beta}}v_\beta)).
\end{align*}

Thus the transition functions $(g_{\alpha\beta})$ are locally constant
\begin{align*}
g_{\alpha\beta}
=\lambda^{-k_{\alpha\beta}}
\in\mathbb C^*
\subseteq\mathcal O^*(U_\alpha\cap U_\beta).
\end{align*}
This implies $P_\lambda\to X$ is a flat
holomorphic line bundle.

Take $u\in\mathbb C$ such that $e^u=\lambda$.
Let
\begin{align*}
\psi(y):=e^{uh(y)}
\in C^\infty(Y,\mathbb C^*).
\end{align*}
Note that $\psi(Ty)=\lambda\psi(y)$.
This induces a well-defined nowhere vanishing
smooth section
\begin{align*}
s:X&\longrightarrow P_\lambda,\\
x=\pi(y)&\longmapsto[(y,\psi(y))].
\end{align*}
So $P_\lambda$ is topologically trivial, hence
$c_1(P_\lambda)=0\in H^2(X,\mathbb Z)$.
\end{proof}

By the construction, it is easy to see that sections of
$P_\lambda$ are equivalent to holomorphic functions on $Y$
satisfying a certain equivariant condition.

\begin{proposition}\label{prop:P-equivariant}
For any open subset $U\subseteq X$, let
\begin{align*}
\mathcal O_Y(\pi^{-1}(U))^\lambda
:=
\bigl\{
f\in\mathcal O_Y(\pi^{-1}(U)):
f(Ty)=\lambda f(y),\ 
\forall y\in\pi^{-1}(U)
\bigr\}.
\end{align*}
Then the map
\begin{align*}
\Gamma:
\mathcal O_Y(\pi^{-1}(U))^\lambda
&\xrightarrow{\sim} H^0(U,P_\lambda),\\
f&\longmapsto
\bigl(x=\pi(y)\longmapsto [(y,f(y))]\bigr)
\end{align*}
is a linear isomorphism.

Moreover, for any $p,q\in\{0,1,2\}$, the space of equivariant differential forms
\begin{align*}
A^{p,q}(Y)^\lambda
:=
\bigl\{
\widetilde\omega\in A^{p,q}(Y):
T^*\widetilde\omega=\lambda\widetilde\omega
\bigr\}
\end{align*}
is isomorphic to $A^{p,q}(X,P_\lambda)$.
The isomorphism commutes with $\bar\partial$.
\end{proposition}

\begin{proof}
It's easy to check $\Gamma$ is well-defined.
Let
\begin{align*}
\Psi:Y\times\mathbb C
&\longrightarrow
\pi^*P_\lambda
=
\bigl\{
(y,p)\in Y\times P_\lambda:
\pi(y)=\pi_\lambda(p)
\bigr\},\\
(y,v)&\longmapsto (y,[(y,v)]).
\end{align*}
The fiber of $\pi^*P_\lambda$ at $y\in Y$ is
$\pi_\lambda^{-1}(\pi(y))$.
The map
\begin{align*}
\Psi|_y:
\{y\}\times\mathbb C
\longrightarrow
\{y\}\times\pi_\lambda^{-1}(\pi(y))
\end{align*}
is bijective, so $\Psi$ is an isomorphism between holomorphic bundles on $Y$.

For any $s\in H^0(U,P_\lambda)$,
$\pi^*s\in H^0(\pi^{-1}(U),\pi^*P_\lambda)$.
Through $\Psi^{-1}$, we get a holomorphic
function $f\in\mathcal O_Y(\pi^{-1}(U))$
such that
\begin{align*}
s(\pi(y))=[(y,f(y))],
\qquad \forall y\in\pi^{-1}(U).
\end{align*}

Then we have
\begin{align*}
[(y,f(y))]
&=s(\pi(y))=s(\pi(Ty))=[(Ty,f(Ty))]=[(y,\lambda^{-1}f(Ty))].
\end{align*}
So $f(Ty)=\lambda f(y)$,
$f\in\mathcal O_Y(\pi^{-1}(U))^\lambda$,
and $\Gamma f=s$.
Hence $\Gamma$ is an isomorphism.

Since
\begin{align*}
\pi^*(\Lambda^{p,q}X\otimes P_\lambda)
&=
\pi^*\Lambda^{p,q}X\otimes\pi^*P_\lambda\stackrel{\Psi^{-1}}{\simeq}
\Lambda^{p,q}Y\otimes\mathcal O_Y=\Lambda^{p,q}Y,
\end{align*}
we have a correspondence between
$\omega\in A^{p,q}(X,P_\lambda)$ and
$\widetilde\omega\in A^{p,q}(Y)^\lambda$
by a similar construction.
Since the transition functions of $P_\lambda$ are constant,
$\bar\partial_{P_\lambda}$ and $\bar\partial$
coincide in each trivialization.
Thus $\bar\partial_{P_\lambda}\omega$
corresponds to $\bar\partial\widetilde\omega$.
\end{proof}

Next we will compute the cohomology related to these flat line bundles. They are crucial in the weighted index theory.

\begin{proposition}\label{prop:P-cohomology}
    Assume $X$ is not Enoki surface. Then for any $\lambda\neq 1\in \CC^*$ and $q\in \{0,1,2\}$, we have
    \begin{align*}
        H^q(X,P_\lambda)=0,\qquad H^q(X,\mathcal K_X\otimes P_\lambda)=0.
    \end{align*}
    For $\lambda=1$, i.e. $P_\lambda=\mathcal{O}_X$,
    \begin{align*}
        H^0(X,\mathcal{O}_X)=H^1(X,\mathcal{O}_X)=\CC,\quad H^2(X,\OO_X)=0,\quad H^q(X,\mathcal{K}_X)=H^{2-q}(X,\OO_X)^*.
    \end{align*}
\end{proposition}
\begin{proof}
    The cohomology of case $\lambda=1$ follows from the Hodge numbers \eqref{eqn:hodge-number} and Serre duality. Now we assume $\lambda\neq 1$. Since the Serre duality gives
    \begin{align*}
        h^q(X,\mathcal{K}_X\otimes P_\lambda)=h^{2-q}(X,P_\lambda^*)=h^{2-q}(X,P_{\lambda^{-1}}),
    \end{align*}
    it suffices to compute $H^q(X,P_\lambda)$.

    If there exists $s\neq 0\in H^0(X,P_\lambda)$. Let $D:=(s=0)$ be the induced effective divisor. By \Cref{lem:c1P=0}, $c_1(P_\lambda)=0$, hence $D^2=0$. By \Cref{prop:enoki} and $X$ is not Enoki, $D=0$, i.e. $s$ is nowhere vanishing. Thus $P_\lambda\simeq \OO_X$. By \Cref{prop:P-equivariant}, $s$ corresponds to a nowhere vanishing holomorphic function $f\in\OO_Y^*$ satisfying $f(Ty)=\lambda f(y)$. Define the holomorphic $1$-form $\eta:=f^{-1}df\in H^0(Y,\Omega_Y^1)$, then $\eta$ satisfies
    \begin{align*}
        T^*\eta=\frac{d(f\circ T)}{f\circ T}=\frac{\lambda df}{\lambda f}=\eta,
    \end{align*}
    i.e. $\eta$ is $T$-invariant, hence descends to a holomorphic $1$-form on $X$. However, $h^{1,0}(X)=0$ implies $\eta=0$, hence $f$ is constant. This contradicts $f(Ty)=\lambda f(y)$ and $f\neq 0$. So $H^0(X,P_\lambda)=0$.

    $H^2(X,P_\lambda)=H^0(X,\mathcal{K}_X\otimes P_{\lambda^{-1}})^*$. If there exists $s\neq 0\in H^0(X,\mathcal{K}_X\otimes P_\lambda)$, again let $D:=(s=0)$ be the induced effective divisor. In this case, the cohomology class of $D$ is
    \begin{align*}
        c_1^\RR(D)=c_1^\RR(K_X\otimes P_\lambda)=c_1^\RR(K_X)\in H^2(X,\RR).
    \end{align*}
    However,
    \begin{align*}
        K_X\cdot D=c_1^\RR(K_X)^2=-b_2<0,
    \end{align*}
    which contradicts \eqref{eqn:curve-intersection} $K_X\cdot D\ge 0$ for any effective divisor $D$. Hence $H^2(X,P_\lambda)=0$.

    Finally, apply the Hirzebruch--Riemann-Roch,
    \begin{align*}
        \chi(X,P_\lambda)=\chi(X,\OO_X)+\frac{1}{2}c_1(P_\lambda)\cdot \left(c_1(P_\lambda)+c_1(X)\right)=0.
    \end{align*}
    Then we have $H^1(X,P_\lambda)=0$.
\end{proof}

Actually, we can show all topological trivial holomorphic line bundles $\mathrm{Pic}^0(X):=\ker(c_1:\mathrm{Pic}(X)\to H^2(X,\ZZ))$ are exactly $\{P_\lambda:\lambda\in \CC^*\}$. This fact is not used in this notes, only for author's interest.

The standard short exact sequence $0\to \ZZ\xrightarrow{\iota}\OO_X\xrightarrow{\exp}\OO_X^*\to 0$ induces the long exact sequence
\begin{align*}
    H^0(X,\OO_X)\xrightarrow{\exp} H^0(X,\OO_X^*)\xrightarrow{0} H^1(X,\ZZ)\xrightarrow{\iota_*} H^1(X,\OO_X)\xrightarrow{\exp_*} H^1(X,\OO_X^*)\xrightarrow{c_1} H^2(X,\ZZ),
\end{align*}
where $H^0(X,\OO_X)=\CC\xrightarrow{\exp}H^0(X,\OO_X^*)=\CC^*$ is surjective and $H^1(X,\OO_X^*)=\mathrm{Pic}(X)$. Hence
\begin{align*}
    \mathrm{Pic}^0(X)=\ker c_1=\mathrm{Im} \exp_*\simeq \frac{H^1(X,\OO_X)}{\iota_*H^1(X,\ZZ)},
\end{align*}
where $H^1(X,\OO_X)=\CC$ and $H^1(X,\ZZ)=\ZZ$. Thus $\mathrm{Pic}^0(X)\simeq \CC/\ZZ\simeq \CC^*$.

\begin{proposition}
    The map
    \begin{align*}
        \Phi:\CC^*&\longrightarrow \mathrm{Pic}^0(X)\\
        \lambda&\longmapsto [P_\lambda]
    \end{align*}
    is isomorphism.
\end{proposition}
\begin{proof}
    By \Cref{lem:c1P=0}, $c_1(P_\lambda)=0$, hence $[P_\lambda]\in \mathrm{Pic}^0(X)$. In the proof of \Cref{lem:c1P=0}, the transition functions of $P_\lambda$ are $\lambda^{-k_{\alpha\beta}}$. Since the transition functions of $P_{\lambda_1\lambda_2}$ and $P_{\lambda_1}\otimes P_{\lambda_2}$ are both $(\lambda_1\lambda_2)^{-k_{\alpha\beta}}$, $P_{\lambda_1}\otimes P_{\lambda_2}\simeq P_{\lambda_1\lambda_2}$. So $\Phi$ is a homomorphism.

    For any $\lambda\neq 1$, \Cref{prop:P-cohomology} shows that $P_\lambda\not\simeq \OO_X=P_1$ if $X$ is not Enoki. In fact, by the proof of \Cref{prop:P-cohomology}, $P_\lambda\simeq \OO_X$ implies $\lambda=1$ for any Class VII surfaces. Hence $\Phi$ is injective.

    In the proof of \Cref{lem:c1P=0}, the closed $1$-cocycle $\{k_{\alpha\beta}\}\in Z^1(\{U_\alpha\},\ZZ)$ satisfying $s_\beta=T^{k_{\alpha\beta}}s_\alpha$ exactly represents the generator $a\in H^1(X,\ZZ)$ which induces the covering $Y\to X$. For any $[\mathcal{L}]\in \mathrm{Pic}^0(X)=\mathrm{Im}\exp_*$, there exists $w\in \CC\simeq H^1(X,\OO_X)$ such that $[\mathcal{L}]=\exp_*(w\cdot \iota_*a)$. The cocycle $\{2\pi\ii w k_{\alpha\beta}\}\in Z^1(\{U_\alpha\},\OO_X)$ represents $w\cdot \iota_*a$, hence $[\mathcal{L}]$ is represented by the cocycle
    \begin{align*}
        g_{\alpha\beta}=\exp(2\pi\ii w k_{\alpha\beta})=(e^{-2\pi\ii w})^{-k_{\alpha\beta}}=:\lambda^{-k_{\alpha\beta}}\in Z^1(\{U_\alpha\},\OO_X^*),
    \end{align*}
    where $\lambda:=\exp(-2\pi\ii w)\in \CC^*$. This is  exactly the transition function of $P_{\lambda}$, hence $\mathcal{L}\simeq P_\lambda$. So $\Phi$ is also surjective, hence is isomorphism.
\end{proof}

\section{Compact supported cohomology and relative Chern class}\label{sec:relative-Chern}
Since $Y$ is noncompact, in this section we give a rigorous definition of the relative Chern class of compact supported line bundles $(L,\tau)$ (\Cref{def:compact-support-line-bundle}) and prove its properties for readers who are not familiar with algebraic topology on noncompact spaces. In fact, we can also avoid introducing these concepts and say everything in compact subsets, but it makes the statement of theorems more complicated.

The relative Chern class $c_1(L,\tau)$ lives in compact supported cohomology $H^2_c(Y,\ZZ)$.
\begin{definition}\label{def:compact-support-cohom}
    The \textbf{compact supported cohomology} is defined by the direct limit
    \begin{align*}
        H^2_c(Y, \mathbb{Z}) := \varinjlim_{K \subseteq Y \text{ compact}} H^2\big(Y, Y \setminus \operatorname{int}(K); \mathbb{Z}\big).
    \end{align*}
    For any compact subset $K\subseteq Y$, define the natural map
    \begin{align*}
        \iota_K:H^2\big(Y, Y \setminus \operatorname{int}(K); \mathbb{Z}\big)\longrightarrow H^2_c(Y,\ZZ).
    \end{align*}
    The inclusion map $i_K:(Y,\varnothing)\hookrightarrow (Y,Y \setminus \operatorname{int}(K))$ induces $i_K^*:H^2(Y,Y \setminus \operatorname{int}(K);\ZZ)\longrightarrow H^2(Y,\ZZ)$, further induces the \textbf{forgetful map}
    \begin{align*}
        j:H^2_c(Y,\ZZ)\longrightarrow H^2(Y,\ZZ)
    \end{align*}
    satisfying $j\circ \iota_K=i_K^*$.
\end{definition}
\begin{definition}\label{def:intersection-pairing}
    We define the intersection pairing on $Y$
    \begin{align*}
        H^2_c(Y,\ZZ)\times H^2(Y,\ZZ)&\xrightarrow{\;\cup\;}H^4_c(Y,\ZZ)\simeq \ZZ,\qquad \alpha\cdot \beta:=\int_Y \alpha\cup \beta,\\
        H^2_c(Y,\ZZ)\times H^2_c(Y,\ZZ)&\xrightarrow{\;\cup\;}H^4_c(Y,\ZZ)\simeq \ZZ,\qquad \alpha\cdot \beta:=\int_Y \alpha\cup j(\beta).
    \end{align*}
\end{definition}

Take a regular value $N>H_0+1$ of $h$, where $\tau_\pm\in C^\infty(\{\pm h>H_0\},L\setminus\{0\})$. Let $K:=h^{-1}([-N,N])\subseteq Y$ be a compact smooth manifold with boundary, and let
\begin{align*}
    A_\infty^{K}:=Y \setminus \operatorname{int}(K)=\{|h|\ge N\}.
\end{align*}

Define the contracted space
\begin{align*}
    \widehat Y_{K}:=Y/ A_{\infty}^K=\operatorname{int}(K)\sqcup \{p_\infty\}
\end{align*}
be the compact topological space which contracts $A_\infty^K$ to a point $p_\infty$.

\begin{lemma}\label{lem:isomorphism-PhiK}
    Take the quotient map
    \begin{align*}
        q_K^{\mathrm{pair}}:(Y,A_\infty^K)\longrightarrow (\widehat Y_K, \{p_\infty\}),\qquad q_K:Y\longrightarrow \widehat Y_K,
    \end{align*}
    and the inclusion map $j_{\widehat Y_K}:(\widehat Y_K,\varnothing)\hookrightarrow (\yk,\{p_\infty\})$.

    Then we have group isomorphisms
    \begin{align*}
        j_{\widehat{Y}_K}^* : H^2(\widehat{Y}_K, \{p_\infty\}; \mathbb{Z}) &\stackrel{\sim}{\longrightarrow} H^2(\widehat{Y}_K, \mathbb{Z}),\\
        (q_K^{\mathrm{pair}})^* : H^2(\widehat{Y}_K, \{p_\infty\}; \mathbb{Z}) &\stackrel{\sim}{\longrightarrow} H^2(Y, A_\infty; \mathbb{Z}).
    \end{align*}
    Moreover, the isomorphism $\Phi_K := (q_K^{\mathrm{pair}})^* \circ (j_{\widehat{Y}_K}^*)^{-1} : H^2(\widehat{Y}_K, \mathbb{Z}) \stackrel{\sim}{\longrightarrow} H^2(Y, A_\infty^K; \mathbb{Z})$ and the inclusion map $i_K:(Y,\varnothing)\hookrightarrow(Y,A_\infty^K)$ satisfy
    \begin{align*}
        i_K^*\circ \Phi_K=q_K^*: H^2(\widehat{Y}_K, \mathbb{Z}) \longrightarrow H^2(Y, \mathbb{Z}).
    \end{align*}
\end{lemma}
\begin{proof}
    Consider the long exact sequence of singular cohomology of the pair $(\yk,\{p_\infty\})$
    \begin{align*}
        H^1(\{p_\infty\}, \mathbb{Z}) \longrightarrow H^2(\widehat{Y}_K, \{p_\infty\}; \mathbb{Z}) \xrightarrow{\;j_{\widehat{Y}_K}^*\;} H^2(\widehat{Y}_K, \mathbb{Z}) \longrightarrow H^2(\{p_\infty\}, \mathbb{Z}).
    \end{align*}
    Since $H^i(\{p_\infty\},\ZZ)=0$ for $i\ge 1$, $j_{\yk}^*$ is isomorphism.

    Since $\dd A_\infty^K=h^{-1}(\{-N,N\})$ is a smooth compact submanifold of $Y$, it has a open tubular neighborhood. Thus $(Y,A_\infty^K)$ is a good pair. By \cite[Proposition 2.22]{Hatcher}, the quotient map
    \begin{align*}
        q_K^{\mathrm{pair}}:(Y,A_\infty^K)\longrightarrow(Y/A_\infty^K,A_\infty^K/A_\infty^K)=(\yk,\{p_\infty\})
    \end{align*}
    induces isomorphisms of cohomology.

    $j_{\yk}\circ q_K:(Y,\varnothing)\longrightarrow (\yk,\{p_\infty\})$ is pointwise same as $q_K^{\mathrm{pair}}\circ i_K$. Hence
    \begin{align*}
        q_K^*\circ j_{\yk}^*=i_K^*\circ (q_K^{\mathrm{pair}})^*,\qquad q_K^*=i_K^*\circ (q_K^{\mathrm{pair}})^*\circ(j_{\yk}^*)^{-1}=i_K^*\circ \Phi_K.
    \end{align*}
\end{proof}

\begin{definition}\label{def:construct-widehat-LK}
    Let $(L,\tau)$ be a compact supported line bundle, where $\tau\in C^\infty(A_\infty^K,L\setminus\{0\})$. We define an equivalence relation $\sim_\tau$ on the total space of $L$: 
    
    For $y_1,y_2\in Y$ and $v_1\in L_{y_1}, v_2\in L_{y_2}$, $(y_1,v_1)\sim_\tau(y_2,v_2)$ if and only if either $(y_1,v_1)=(y_2,v_2)$ or
    \begin{align*}
        y_1,y_2\in A_\infty^K,\ \exists \lambda\in\CC, v_1=\lambda\tau(y_1), v_2=\lambda\tau(y_2).
    \end{align*}
    
   Define the quotient space and the continuous projection
   \begin{align*}
       \widehat L_K:=L/\sim_\tau,\qquad \widehat \pi_K:\widehat L_K\longrightarrow \yk
   \end{align*}
   induced by the projection $L\longrightarrow Y\xrightarrow{\;q_K\;}\yk$.
\end{definition}
\begin{lemma}\label{lem:widehatLK}
    $\widehat \pi_K:\widehat L_K\longrightarrow \yk$ is a continuous complex line bundle on a compact Hausdorff space, and we have a canonical isomophism
    \begin{align*}
        \Theta_\tau:L\xrightarrow{\;\simeq\;} q_K^*\widehat L_K.
    \end{align*}
\end{lemma}
\begin{proof}
    Let $\widehat p_K:L\longrightarrow \widehat L_K$ be the quotient map. On the open subset $\yk\setminus\{p_\infty\}=\operatorname{int}K$, both $q_K|_{\inter K}:\inter K\subseteq Y\longrightarrow \inter K\subseteq \yk$ and $\widehat p_K|_{L|_{\inter K}}:L|_{\inter K}\longrightarrow \widehat L_K|_{\inter K}$ are identity maps, hence $\widehat L_K|_{\inter K}$ is locally trivial. On the open neighborhood $\widehat V:=q_K(V)=V/A_\infty^K\subseteq\yk$ of $p_\infty$, where $V:=\{|h|>N-1\}\subseteq Y$, we have a trivialization
    \begin{align*}
        \widehat\Psi_\tau:\widehat V\times \CC&\longrightarrow\widehat L_K|_{\widehat V}=L|_V/\sim_\tau,\\
        ([y],\lambda)&\longmapsto [(y,\lambda\tau_y)].
    \end{align*}
    Hence $\widehat L_K\longrightarrow \yk$ is a topological complex line bundle.

    For any $y\in Y$, $\widehat p_K:L_y\longrightarrow \widehat L_K|_{q_K(y)}=(q_K^*\widehat L_K)_y$ is a complex line isomorphism. Then $\widehat p_K$ induces an isomorphism
    \begin{align*}
        \Theta_\tau:L\xrightarrow{\;\simeq\;}q_K^*\widehat L_K.
    \end{align*}
\end{proof}

Since $\widehat L_K$ is a continuous complex line bundle on a compact CW complex, it has Chern class $c_1(\widehat L_K)\in H^2(\yk,\ZZ)$.
\begin{definition}\label{def:relative-c1}
    Let $(L,\tau)$ be a compact supported line bundle on $Y$. We define
    \begin{align*}
        c_1(L,\tau;K):=\Phi_K\big(c_1(\widehat L_K)\big)\in H^2(Y,A_\infty^K;\ZZ).
    \end{align*}
    Define the \textbf{relative Chern class}
    \begin{align*}
        c_1(L,\tau):=\iota_K\big(c_1(L,\tau;K)\big)\in H^2_c(Y,\ZZ).
    \end{align*}
\end{definition}
\begin{remark}
    The relative Chern class is independent on the choice of the compact set $K$. If we choose another compact set $K'\supseteq K$, and $A_\infty':=Y\setminus \inter K'\subseteq A_\infty$. Since we use the same frame $\tau$, the contraction map
    \begin{align*}
        r:\widehat Y_{K'}:=Y/A_\infty'\longrightarrow Y/A_\infty=\yk
    \end{align*}
    satisfies $\widehat L_{K'}=r^*\widehat L_K$. Thus $c_1(\widehat L_{K'})=r^*c_1(\widehat L_K)$. Let $i:(Y,A_\infty')\hookrightarrow (Y,A_\infty)$ be the inclusion map, then $c_1(L,\tau;K')=i^*c_1(L,\tau;K)$. Therefore they give the same element in the direct limit:
    \begin{align*}
        \iota_K c_1(L,\tau;K)=\iota_{K'}c_1(L,\tau;K')=c_1(L,\tau).
    \end{align*}
\end{remark}
\begin{proposition}\label{prop:relative-c1-and-c1}
    The forgetful map $j:H^2_c(Y,\ZZ)\longrightarrow H^2(Y,\ZZ)$ gives
    \begin{align*}
        j\big(c_1(L, \tau)\big) = c_1(L).
    \end{align*}
\end{proposition}
\begin{proof}
    By $j\circ \iota_K=i_K^*$ (\Cref{def:compact-support-cohom}), $i_K^*\circ\Phi_K=q_K^*$ (\Cref{lem:isomorphism-PhiK}) and  $q_K^*\widehat L_K\simeq L$ (\Cref{lem:widehatLK}),
    \begin{align*}
j\big(c_1(L, \tau)\big) &= j\circ\iota_K\circ\Phi_K\circ c_1(\widehat{L}_K)=i_K^* \circ \Phi_K\circ c_1(\widehat{L}_K)= q_K^*\circ c_1(\widehat{L}_K)=c_1(L).
\end{align*}
\end{proof}
In this note, we mainly concern on the relation between compact supported line bundles and line bundles on the compact manifold $X_n:=Y/\langle T^n\rangle$.

Let
\begin{align*}
    V:=h^{-1}([0,n]),\quad K:=h^{-1}([\delta,n-\delta]),\quad A_\infty:=Y\setminus \operatorname{int}K,
\end{align*}
where $n\in \ZZ_{>0}$ and $\delta\in (0,1)$. Let $(L,\tau)$ be a compact supported line bundle, where $\tau\in C^\infty(A_\infty,L\setminus\{0\})$. Gluing the boundaries $h^{-1}(0)\sqcup h^{-1}(n)$ gives the smooth compact manifold $X_n$ and a smooth line bundle $L_n\to X_n$. 
\begin{proposition}\label{prop:intersection-gluing}
    There exists a canonical homomorphism
    \begin{align*}
        \psi_n:H^2(Y,A_\infty;\ZZ)\longrightarrow H^2(X_n,\ZZ)
    \end{align*}
    such that
    \begin{align*}
        \psi_n\big( c_1(L,\tau;K)\big)=c_1(L_n).
    \end{align*}
    
    If $(L_1,\tau_1)$ and $(L_2,\tau_2)$ are compact supported line bundles satisfying $\tau_i\in C^\infty(A_\infty,L_i\setminus\{0\})$,  $L_n^{(1)},L_n^{(2)}\to X_n$ are the induced line bundles, then
    \begin{align*}
        c_1(L_i,\tau_i)\cdot c_1(L_j,\tau_j)=c_1(L_n^{(i)})\cdot c_1(L_n^{(j)}),\qquad c_1(L_i,\tau_i) \cdot K_Y=c_1(L_i^{(i)})\cdot K_{X_n}.
    \end{align*}
\end{proposition}
\begin{proof}
    Let $C:=\overline{V\setminus K}=h^{-1}([0,\delta]\cup [n-\delta,n])$ and $p_n:Y\to X_n$. By excision,
    \begin{align*}
        H^2(Y,A_\infty;\ZZ)\simeq H^2(V,C;\ZZ)\simeq H^2(X_n,p_n(C);\ZZ).
    \end{align*}
    Composing with the forgetful map gives the homomorphism
    \begin{align*}
        \psi_n:H^2(Y,A_\infty;\ZZ)\longrightarrow H^2(X_n,\ZZ).
    \end{align*}
    Let $\widehat Y_K:=Y/A_\infty$ and $\widehat X_n:=X_n/p_n(C)$. Then
    \begin{align*}
       \widehat p_n: \widehat Y_K=Y/A_\infty=V/C\xrightarrow{\simeq} X_n/p_n(C)=\widehat X_n.
    \end{align*}
    Let $\widehat L_K\to \yk$ and $\widehat L_n\to \widehat X_n$ be induced topological line bundles by $L$ and $L_n$ as \Cref{def:construct-widehat-LK}. By construction, $\widehat p_n^*\widehat L_n=\widehat L_K$.
    By \Cref{prop:relative-c1-and-c1} for $L_n\to X_n$,
    \begin{align*}
        \psi_n\big( c_1(L,\tau;K)\big)=\psi_n\circ\Psi_K\circ c_1(\widehat L_K)=\psi_n\circ\Psi_K\circ \widehat p_n^*\circ c_1(\widehat L_n)=c_1(L_n).
    \end{align*}

    Let $e_i:=c_1(L_i,\tau_i;K)\in H^2(Y,A_\infty;\ZZ)$. Let $k^*:H^2(Y,A_\infty;\ZZ)\xrightarrow{\simeq} H^2(V,C;\ZZ)$ and $\Theta:H^2(Y,A_\infty;\ZZ)\xrightarrow{\simeq} H^2(X_n,p_n(C);\ZZ)$ be the excision isomorphism. Then
    \begin{align*}
        c_1(L_i,\tau_i)\cdot c_1(L_j,\tau_j)&=\int_{(Y,A_\infty)} e_i\cup j(e_j)\\
        &=\int_{(V,C)}k^*e_i\cup (p_n|_V)^*c_1(L_n^{(j)})\\
        &=\int_{(X_n,p_n(C))}\Theta (e_i)\cup c_1(L_n^{(j)})\\
        &=\int_{X_n} \psi_n(e_i)\cup c_1(L_n^{(j)})\\
        &=\int_{X_n} c_1(L_n^{(i)})\cup c_1(L_n^{(j)}),
    \end{align*}
    where the integration means $H^4(Y,A_\infty;\ZZ)\to H^4_c(Y,\ZZ)\xrightarrow{\simeq} \ZZ$. Similarly, since $K_Y\simeq \pi^*K_X\simeq p_n^* K_{X_n}$, we also have
    \begin{align*}
        c_1(L_i,\tau_i)\cdot K_Y=\int_{X_n} c_1(L_n^{(i)})\cup c_1(K_{X_n})=c_1(L_n^{(i)})\cdot K_{X_n}.
    \end{align*}
\end{proof}

\begin{proposition}[Relative Chern--Weil formula]\label{prop:relative-chern-weil}
    Let $(L,\tau)$ be a compact supported line bundle, $h_L$ be a Hermitian metric on $L$ such that $|\tau|_{h_L}\equiv1$, and $\nabla_L$ be a unitary connection such that $\nabla_L\tau\equiv0$. Then
    \begin{align*}
        \left[\frac{\ii}{2\pi}F_{\nabla_L}\right]=c_1(L,\tau)^\RR\in H^2_c(Y,\RR),
    \end{align*}
    under the identification $H^2_c(Y,\RR)\simeq H^2_c(Y,\RR)_{\mathrm{dR}}$.
\end{proposition}
\begin{proof}
    Let $\alpha:=\frac{\ii}{2\pi}F_{\nabla_L}\in A^2(Y,\RR)$. Since $\nabla_L\tau\equiv0$ on $A_\infty^K$, $F|_{A_\infty^K}\equiv0$, i.e. $\alpha\in A^2_c(Y)$, $\supp \alpha\subseteq K$ and $d\alpha=0$. Thus $[\alpha]\in H^2_c(Y,\RR)_{\mathrm{dR}}$.

    Let $K_\pm$ be copies of $K$, and $M:=K_+\cup_{\dd K}K_-$, then $M$ is a closed manifold. Since $L$ is trivial near $\dd K$ by the frame $\tau$, we can define the smooth line bundle $\widetilde L:=L|_{K_+}\cup_\tau (K_-\times \CC)$ on $M$, which equals to $L$ on $K_+$, is trivial on $K_-$, and glued by $\tau$ near $\dd K$. Since $|\tau|_{h_L}\equiv 1$ and $\nabla_L\tau\equiv0$, we can take a Hermitian metric $\widetilde h$ and unitary connection $\widetilde\nabla$ on $\widetilde L$ by gluing $h_L$ and $\nabla_L$ on $K_+$ and the trivial one on the trivial line bundle $K_-\times\CC$. Let $\widetilde\alpha:=\frac{\ii}{2\pi}F_{\widetilde \nabla}\in A^2(M,\RR)$, then by the Chern--Weil formula on the closed manifold
    \begin{align*}
        \widetilde\alpha|_{K_+}=\alpha,\qquad \widetilde\alpha|_{K_-}=0,\qquad [\widetilde\alpha]=c_1(\widetilde L)^\RR\in H^2(M,\RR).
    \end{align*}
    Note that
    \begin{align*}
        \yk\simeq Y/A_\infty^K\simeq K/\dd K\simeq M/K_-.
    \end{align*}
    Let $q_M:M\to \yk$ be the projection, then $\widetilde L\simeq q_M^*\widehat L_K$ by a similar argument of \Cref{lem:widehatLK}. Similar to \Cref{lem:isomorphism-PhiK}, we have isomorphism
    \begin{align*}
        (q_M^{\mathrm{pair}})^*:H^2(\yk,\{p_\infty\};\ZZ)\xrightarrow{\simeq} H^2(M,K_-;\ZZ).
    \end{align*}
    Let $\beta:=(q_M^{\mathrm{pair}})^*(j_K^*)^{-1}c_1(\widehat L_K)\in H^2(M,K_-;\ZZ)$, then it corresponds to $c_1(L,\tau;K)\in H^2(Y,A_\infty^K;\ZZ)$ under the excision isomorphism $H^2(M,K_-;\ZZ)\simeq H^2(Y,A_\infty^K;\ZZ)$. Let $j_M^*:H^2(M,K_-;\ZZ)\to H^2(M,\ZZ)$, then
    \begin{align*}
        j_M^*\beta=q_M^*c_1(\widehat L_K)=c_1(\widetilde L).
    \end{align*}
    Let $[\widetilde\alpha]_{\mathrm{rel}}\in H^2(M,K_-;\RR)_{\mathrm{dR}}$ since $\widetilde\alpha|_{K_-}=0$. Then
    \begin{align*}
        j_M^*[\widetilde\alpha]_{\mathrm{rel}}=[\widetilde\alpha]=c_1(\widetilde L)^\RR=j_M^*\beta,
    \end{align*}
    and $[\widetilde\alpha]_{\mathrm{rel}}$ and $\beta$ correspond to $[\alpha]_{\mathrm{rel}}\in H^2(Y,A_\infty^K;\RR)_{\mathrm{dR}}$ and $c_1(L,\tau;K)^\RR$ respectively under the isomorphism $H^2(M,K_-;\RR)\simeq H^2(Y,A_\infty^K;\RR)$. 

    Thus it suffices to show $j_M^*$ is injective. Consider the long exact sequence
    \begin{align*}
        H^1(M,\RR)\xrightarrow{i_-^*}H^1(K_-,\RR)\xrightarrow{\delta}H^2(M,K_-;\RR)\xrightarrow{j_M^*}H^2(M,\RR).
    \end{align*}
    Note that we have a continuous folding map
    \begin{align*}
        r:M\longrightarrow K_-,\quad r|_{K_+}:K_+\xrightarrow{\simeq} K_-,\quad r|_{K_-}=\Id_{K_-}.
    \end{align*}
    Since $r\circ i_-=\Id_{K_-}$, $i_-^*$ is surjective. Thus $\delta=0$. Then $j_M^*$ is injective. So $j_M^*[\widetilde\alpha]_{\mathrm{rel}}=j_M^*\beta$ implies $[\widetilde\alpha]_{\mathrm{rel}}=\beta$, hence $[\alpha]_{\mathrm{rel}}=c_1(L,\tau;K)^\RR$ and
    $[\alpha]=c_1(L,\tau)^\RR$.
\end{proof}

Let $(\mathcal{L},\tau)$ be a compact supported line bundle equipped with a holomorphic structure. Here we don't need the holomorphic structure is asymptotically trivial. Let $s$ be a nontrivial global section, then $D:=(s=0)\subseteq Y$ is an effective divisor. If $D$ is compact, then it induces $[D]\in H_2(Y,\ZZ)$; if $D$ is noncompact, then it only induces a class $[D]\in H_2^{\mathrm{BM}}(Y,\ZZ)$ in the Borel--Moore homology. 
\begin{definition}
    Let $D=\sum m_jD_j$ be an effective divisor on $Y$ with compact support, and $D_j$ are reduced irreducible compact curves. Let $\nu_j:\widetilde D_j\to D_j\subseteq Y$ be normalization, and $\widetilde D_j$ is compact Riemann surface. Define its induced homology
    \begin{align*}
        [D]:=\sum m_j(\nu_j)_*[\widetilde D_j]\in H_2(Y,\ZZ).
    \end{align*}
    For any $a\in H^2(Y,\ZZ)$, define the pairing
    \begin{align*}
        D\cdot a:=\int_Y\operatorname{PD}_c([D])\cup a
    \end{align*}
    by the Poincare duality $\operatorname{PD}_c:H_2(Y,\ZZ)\xrightarrow{\simeq}H^2_c(Y,\ZZ)$.
\end{definition}

\begin{proposition}\label{prop:push-divisor}
    For any compact reduced irreducible curve $D\subseteq Y$, $C:=\pi(D)\subseteq X$ is also a reduced irreducible curve. Let $\widetilde D\to D$ and $\widetilde C\to C$ be their normalization, then $\pi|_D$ induces a holomorphic map $f:\widetilde D\to\widetilde C$ between compact Riemann surfaces of degree $d_D\ge 1$. For any compact effective divisor $D=\sum_{j=1}^r m_j D_j$ on $Y$, define the push-forward divisor
    \begin{align*}
        \pi_*D:=\sum_{j=1}^r m_j d_{D_j} C_j.
    \end{align*}

    Then $\pi_*D$ is an effective divisor on $X$, and satisfies the projection formula
    \begin{align*}
        D\cdot \pi^*F=\pi_*D\cdot F
    \end{align*}
    for any smooth line bundle $F$ on $X$.
\end{proposition}
\begin{proof}
    By summation, it suffices to consider $D$ is reduced and irreducible. Since $D$ is compact, $\pi|_D$ is proper. By Remmert's mapping theorem \cite[Theorem I.8.4]{BHPV}, $C:=\pi(D)$ is a reduced curve in $X$. Since $D$ is irreducible, $C$ is also irreducible. The holomorphic map $f:\widetilde D\to \widetilde C$ induced by $\pi|_D:D\to C$ follows from the property of normalization \cite[p. 32]{BHPV}. Since $f_*[\widetilde D]=d[\widetilde C]$, $\pi_*[D]=d[C]=[dC]$ by definition. Since $d\ge1$, $\pi_*D=d C$ is effective and $\pi_*[D]=[\pi_*D]\in H_2(X,\ZZ)$. Finally, by the naturality of the cap product \cite[p. 241]{Hatcher},
    \begin{align*}
        [D]\cdot \pi^*F=\langle [D],\pi^*c_1(F)\rangle=\langle\pi_*[D],c_1(F)\rangle=\langle[\pi_*D],c_1(F)\rangle=\pi_*D\cdot F.
    \end{align*}
\end{proof}

Thus we want to compute $\mathrm{PD}_c([D])$. We may expect $\mathrm{PD}_c([D])=c_1(L,\tau)$. However, in general we don't have such identity unless we additionally assume $s$ is homotopic to the frame $\tau$ as $|h|\to\infty$. Fortunately, we can prove even if such identity fails, the difference doesn't affect the projection formula, i.e. $\left(\mathrm{PD}_c([D])-c_1(L,\tau)\right)\cdot \pi^*F=0$. Precisely, we have the following proposition:

\begin{proposition}
\label{prop:compact-support-projection}
 Let $(\mathcal{L},\tau)$ be a compact supported line bundle equipped with a holomorphic structure, $s\neq 0\in H^0(Y,\mathcal{L})$ and $D:=(s=0)$.

 If $D$ is compact, then for any smooth line bundle $F$ on $X$,
\begin{align*}
    c_1(L,\tau)\cdot \pi^* F=\pi_*D\cdot F.
\end{align*}
\end{proposition}

\begin{proof}
Let $\widetilde Z:=h^{-1}(0)$ and $Z:=\pi(\widetilde Z)\subseteq X$. Let $i:Z\hookrightarrow X$ be the inclusion. By \Cref{lem:zero-torsion}, $i^*_\RR:H^2(X,\RR)\longrightarrow H^2(Z,\RR)$ is zero map. Thus $i_\RR^*c_1(F)^\RR=0$. Take a smooth closed $2$-form $b_0$ representing $c_1(F)^\RR$. Let $N$ be a tubular neighborhood of $Z$, then $[b_0|_N]=0\in H^2(N,\RR)\simeq H^2(Z,\RR)$. Thus there exists a smooth $1$-form $a_0\in A^1(N)$ such that $b_0|_N=da_0$. Take a smooth $a\in A^1(X)$ such that $a|_N=a_0$ after possibly shrinking $N$. Let $b:=b_0-da$, then
\begin{align*}
    b\in A^2(X,\RR),\qquad db=0,\qquad [b]=c_1(F)^\RR,\qquad b|_N=0.
\end{align*}
Take a sufficiently large integer $N$, $K:=h^{-1}([-N,N])$ and $A_\infty:=Y\setminus\inter K$ such that $\tau\in C^\infty(A_\infty^K)$ and $D\subseteq\inter K$. Since $\pi(\dd K)=Z$, we have $\pi^*b=0$ near $\partial K$.

Since $s$ is nowhere vanishing on $A_\infty^K$, $s|_{A_\infty^K}$ is also a frame. We can also consider $c_1(L,s|_{A_\infty^K})$. For the frame $\tau$ and $s|_{A_\infty^K}$, take Hermitian metrics $h_\tau,h_s$ and unitary connections $\nabla_\tau,\nabla_s$ such that the frame is unitary and parallel. Let
\begin{align*}
    \alpha_\tau:=\frac{\ii}{2\pi}F_{\nabla_\tau},
    \quad
    \alpha_s:=\frac{\ii}{2\pi}F_{\nabla_s},\quad \alpha\in A^2_c(Y,\RR),\quad \supp \alpha\subseteq \inter K.
\end{align*}

By the relative Chern--Weil formula \Cref{prop:relative-chern-weil}, $[\alpha_\tau]_c=c_1(L,\tau)^\RR$ and $[\alpha_s]_c=c_1(L,s|_{A_\infty^K})^\RR$. By the ordinary Chern--Weil formula, $[\alpha_\tau]=[\alpha_s]=c_1(L)^\RR$ in $H^2(Y,\RR)$. Hence $\alpha_\tau-\alpha_s=d\eta$ for some $\eta\in A^1(Y,\RR)$.

Since $db=0$,
\begin{align*}
    \int_Y(\alpha_\tau-\alpha_s)\wedge\pi^*b
    &=\int_K d\eta\wedge\pi^*b=\int_K d(\eta\wedge\pi^*b)=\int_{\dd K}\eta\wedge\pi^*b=0.
\end{align*}

The Poincar\'e--Lelong formula gives the current identity
\begin{align*}
    [D]_{\mathrm{cur}}=\alpha_s+\frac{\ii}{2\pi}\dd\db\log|s|^2_{h_s}.
\end{align*}
Since $|s|\equiv 1$ on $A_\infty^K$, $\supp\left(\db\log|s|^2_{h_s}\right)\subseteq K$.
Since $d(\pi^*b)=0$,
\begin{align*}
    \langle \dd\db\log|s|^2_{h_s},\pi^*b\rangle=\langle \db\log|s|^2_{h_s},\dd\pi^*b\rangle=0.
\end{align*}
Thus
\begin{align*}
    c_1(L,\tau)\cdot\pi^*F
    &=\int_Y\alpha_\tau\wedge\pi^*b=\int_Y\alpha_s\wedge\pi^*b=\langle[D]_{\mathrm{cur}},\pi^*b\rangle=\sum_j m_j\int_{\mathrm{Reg}D_j}\pi^*b\\
    &=\sum_jm_j\int_{\widetilde D_j}
      \nu_j^*\pi^*b=\sum_jm_j\langle[\widetilde D_j],\nu_j^*c_1(\pi^*F)\rangle=\sum_jm_j\langle(\nu_j)_*[\widetilde D_j],c_1(\pi^*F)\rangle\\
      &=[D]\cdot\pi^*F.
\end{align*}
Then the assertion follows from \Cref{prop:push-divisor}.
\end{proof}

\begin{remark}
    If $D$ is compact and $s\to c_\pm$ as $h\to\pm\infty$ for some $c_\pm\in \CC^*$, then $s$ is homotopic to $\tau$ on $\{|h|>H_0\}$. In such case, we can prove $\mathrm{PD}_c([D])=c_1(L,\tau)\in H^2_c(Y,\ZZ)$.
\end{remark}

\bibliographystyle{amsalpha}
\bibliography{ref}
\end{document}